\documentclass{article}

\usepackage{arxiv}
\renewcommand{\today}{December 8, 2026}

\usepackage[utf8]{inputenc}
\usepackage[T1]{fontenc}

\usepackage{amsfonts}
\usepackage{amsmath}
\usepackage{amssymb}

\usepackage{url}
\usepackage{booktabs}
\usepackage{multirow}
\usepackage{colortbl}

\usepackage{nicefrac}
\usepackage{microtype}
\usepackage{lipsum}
\usepackage{graphicx}

\usepackage{float}
\usepackage{subfig}

\usepackage[style=numeric-comp,hyperref,backend=biber,sorting=none,maxnames=5,minnames=1]{biblatex}

\usepackage{hyperref}
\usepackage{cleveref}

\crefname{equation}{Eq.}{Eqs.}
\Crefname{equation}{Eq.}{Eqs.}
\crefname{figure}{Fig.}{Figs.}
\Crefname{figure}{Fig.}{Figs.}
\crefname{table}{Table}{Tables}
\Crefname{table}{Table}{Tables}
\crefname{section}{Section}{Sections}
\Crefname{section}{Section}{Sections}
\crefname{appendix}{Appendix}{Appendices}
\Crefname{appendix}{Appendix}{Appendices}

\usepackage[acronym,nomain]{glossaries-extra}
\setabbreviationstyle[acronym]{long-short}
\renewcommand*{\glsxtrfullsep}[1]{~}
\makeglossaries
\glsdisablehyper
\newacronym{lbm}{LBM}{lattice Boltzmann method}
\newacronym{lb}{LB}{lattice Boltzmann}
\newacronym{hpc}{HPC}{high-performance computing}
\newacronym{gpu}{GPU}{graphics processing unit}
\newacronym{cpu}{CPU}{central processing unit}
\newacronym{fem}{FEM}{finite element method}
\newacronym{fe}{FE}{finite element}
\newacronym{fd}{FD}{finite difference}
\newacronym{cfd}{CFD}{computational fluid dynamics}
\newacronym{pde}{PDE}{partial differential equation}
\newacronym{mrt}{MRT}{multiple relaxation times}
\newacronym{bgk}{BGK}{Bhatnagar--Gross--Krook}
\newacronym{mlups}{MLUPS}{million lattice updates per second}
\newacronym{mms}{MMS}{method of manufactured solutions}
\newacronym{ms}{MS}{manufactured solution}
\newacronym{eoc}{EOC}{experimental order of convergence}
\newacronym{fsi}{FSI}{fluid-structure~interaction}
\newacronym{cfl}{CFL}{Courant--Friedrichs--Lewy}
\newacronym{svk}{SVK}{St.~Venant--Kirchhoff}
\newacronym{nh}{NH}{neo-Hooke}
\newacronym{lnh}{LNH}{log-neo-Hooke}
\newacronym{le}{LE}{linear elasticity}
\newacronym{s1pk}{S1PK}{first Piola--Kirchhoff stress}
\newacronym{s2pk}{S2PK}{second Piola--Kirchhoff stress}

\newcommand{\vect}[1]{\boldsymbol{#1}}
\newcommand{\tensor}[1]{\boldsymbol{#1}}

\newcommand{\dt}{\triangle t}
\newcommand{\dx}{\triangle x}

\newcommand{\fluxs}{\varepsilon_{s}}
\newcommand{\fluxd}{\varepsilon_{d}}
\newcommand{\fluxsh}{\varepsilon_{\mathrm{sh}}}

\newcommand{\BO}{\textsc{MP-L}}
\newcommand{\FE}{\textsc{MP-N}}
\newcommand{\FA}{\textsc{MC-L}}
\newcommand{\MU}{\textsc{MC-N}}

\NewDocumentCommand{\todo}{ o m }{{\Large \textbf{\textcolor{red}{#2\IfValueT{#1}{ - Assignee: #1}}}}}

\title{A Comparative Study of Lattice Boltzmann Methods for Elastodynamics}

\author{
  Florian Kaiser\textsuperscript{1,2,}\thanks{Corresponding author: \texttt{flo.kaiser@kit.edu}},\hspace{1.5em}
  Oliver Boolakee\textsuperscript{3},\hspace{1.5em}
  Henning M\"uller\textsuperscript{4}, \\[0.8ex]
  \bfseries
  Ralf M\"uller\textsuperscript{4},\hspace{1.5em}
  Mathias J.~Krause\textsuperscript{1,2,5},\hspace{1.5em}
  Fedor Bukreev\textsuperscript{1,2} \\[2.2ex]
  \normalfont\footnotesize\itshape
  \begin{tabular}{@{}r@{\hspace{0.4em}}l@{}}
    \textsuperscript{1} & Lattice Boltzmann Research Group (LBRG), Karlsruhe Institute of Technology, Karlsruhe, Germany \\
    \textsuperscript{2} & Institute of Mechanical Process Engineering and Mechanics (MVM), Karlsruhe Institute of Technology, Karlsruhe, Germany \\
    \textsuperscript{3} & Computational Mechanics Group, Department of Mechanical and Process Engineering, ETH Z\"urich, Z\"urich, Switzerland \\
    \textsuperscript{4} & Institute for Mechanics, Technical University of Darmstadt, Darmstadt, Germany \\
    \textsuperscript{5} & Institute for Applied and Numerical Mathematics (IANM), Karlsruhe Institute of Technology, Karlsruhe, Germany
  \end{tabular}
}

\begin{document}
\maketitle

\begin{abstract}
Lattice Boltzmann methods are well established in computational fluid dynamics, where explicit time stepping and local update rules allow efficient implementations on parallel hardware such as graphics processing units.
This makes the lattice Boltzmann method attractive for elastodynamics, which requires time-resolved solutions.
Four lattice Boltzmann methods for elastodynamics have recently been proposed, a moment-chain and a multi-population scheme for linear and for nonlinear elasticity each.
A systematic side-by-side comparison using identical test cases to identify the specific limitations of each scheme is lacking.
Addressing this gap is the primary aim of this study.
As a secondary goal, we make these models publicly available in a single open-source framework to facilitate benchmarking and practical applications.
We reformulate the four schemes in a consistent notation and validate and analyse them using identical test cases.
For the first time, the schemes are assessed jointly using manufactured solutions for plane strain in the small-strain limit, on periodic domains and on domains with Dirichlet, Neumann, and mixed boundary conditions.
We identify errors in some bulk schemes and the boundary treatment and outline which models can be applied under which conditions.
Furthermore, we propose modifications that yield second-order consistency for the moment-chain schemes at $\tau = 0.5$, provided that instabilities remain below the discretisation error.
We also demonstrate that the Neumann boundary treatment of the nonlinear schemes is inherently unstable, caused by the linear extrapolation of the tangential deformation gradient to the wall.
Whenever stable, all schemes achieve comparable accuracy.
Ultimately, alongside the bulk instability of the moment-chain schemes for $\nu \neq 0.25$, boundary treatment remains the primary factor limiting their use in nonlinear elastodynamics.
\end{abstract}

\section{Introduction}
In engineering practice, structural components are predominantly designed on the basis of quasi-static analyses, in which the maximum stresses under the expected loads are determined with the finite element method~\cite{Hughes2000}.
Inertia is neglected in such analyses, which is justified as long as the loads change slowly compared to the time that elastic waves need to traverse the structure.
Once the loading is transient, this assumption no longer holds: stress waves propagate through the structure, and their reflection and superposition can produce stresses well above the quasi-static estimate~\cite{Faust2023PAMM}.
Capturing such effects requires a time-resolved, elastodynamic description of the structure.
Problems of \gls{fsi}, ranging from cardiovascular flows and heart valves~\cite{Peskin2002,Bazilevs2008,Kamensky2015} and phonation~\cite{Kummerlaender2025VocalFold} over aeroelasticity and vortex-induced vibrations~\cite{Dowell2001,Williamson2004,Bazilevs2011} to deformable particles in suspension~\cite{Krueger2011} and established benchmarks~\cite{TurekHron2006}, are inherently dynamic and therefore require an efficient, time-resolved structural solver.

Originating from lattice gas automata~\cite{McNamara1988}, the \gls{lbm} has matured over the past three decades into an established method of computational fluid dynamics~\cite{Chen1998,Succi2001,Aidun2010,Krueger2017}.
Instead of discretising the Navier--Stokes equations directly, it evolves discrete particle distribution functions on a regular lattice by an explicit collide-and-stream algorithm.
The collision is local to each lattice node, and streaming involves only nearest neighbours.
This locality makes the method well suited to massively parallel hardware, and current implementations run efficiently on large \gls{cpu} clusters and \glspl{gpu}~\cite{OpenLBPaper2021,Bauer2021,Latt2021}.
Today, the \gls{lbm} is used for a wide range of applications, including turbulent, multiphase, porous-media and particulate flows~\cite{Aidun2010,Krueger2017}.

The \gls{lbm} has been applied to \gls{fsi}, typically by coupling an \gls{lbm} flow solver to a finite element structural solver~\cite{Kollmannsberger2009,Krueger2011,DeRosis2014}.
Such couplings combine two fundamentally different discretisations: forces and displacements have to be transferred between a regular lattice and a structural mesh, and the two solvers differ in their data structures and parallelisation strategies.
Solving the structure with an \gls{lbm} as well would allow both subproblems to be treated on the same type of lattice, with the same data structures and the same parallelisation strategy, so that the structural solver integrates naturally with efficient lattice Boltzmann flow solvers~\cite{Kummerlaender2026Efficient}.
It would also open the way towards monolithic lattice Boltzmann formulations of \gls{fsi}.
Motivated by these prospects, \glspl{lbm} for solid mechanics, and for elastodynamics in particular, have attracted increasing attention~\cite{Marconi2003,OBrien2012,Murthy2018,Escande2020,Faust2024DirichletElastodynamics,Boolakee2025LatticeConditions,Mueller2025ExtendingElastodynamics,feng2026totallagrangian,FengChu2026curved}.

Early \glspl{lbm} for solids~\cite{Marconi2003,OBrien2012} laid the groundwork for simulating elastic media, but were restricted in scope, for instance to Poisson solids.
For (quasi-)static linear elasticity, pseudo-time relaxation schemes compute the equilibrium deformation as the steady state of an auxiliary evolution.
Starting from standard lattices~\cite{Yin2016}, these schemes have been extended to Dirichlet and Neumann boundary conditions on arbitrarily shaped domains~\cite{Boolakee2023AProblems,Boolakee2023DirichletDomains} and to poroelasticity~\cite{Lunowa2026}.
Since the present work focuses on elastodynamics, static schemes are not considered further.

For elastodynamics, two classes of schemes have emerged.
The first class originates from~\cite{Murthy2018} and rewrites the time-dependent Navier--Cauchy equation as a moment chain.
Whereas~\cite{Murthy2018} used unconventional lattices that are difficult to combine with non-periodic boundary conditions, \cite{Escande2020} formulated the scheme on the standard D2Q9 lattice.
Local Dirichlet and Neumann boundary rules were proposed in~\cite{Faust2024DirichletElastodynamics}, which enable engineering applications in which components transfer forces across their boundaries.
The approach has been applied to crack propagation~\cite{Schlueter2018,Mueller2023crack}, its stability has been improved by a two-relaxation-time collision~\cite{Mueller2024TRT}, and it has recently been extended to geometrically and constitutively nonlinear elastodynamics~\cite{Mueller2025ExtendingElastodynamics}.

The second class starts from an equivalent first-order hyperbolic system and uses vector-valued populations, an approach known from kinetic schemes for hyperbolic conservation laws~\cite{Bouchut1999,AregbaDriollet2000,Dubois2014,Graille2014}.
It was first applied to linear elastodynamics in~\cite{Boolakee2025LatticeConditions}, with proven second-order consistency and stability for arbitrary material parameters under a \gls{cfl}-like condition.
The approach was carried over to finite-strain hyperelasticity in a total Lagrangian formulation~\cite{feng2026totallagrangian} and extended to curved boundaries~\cite{FengChu2026curved}.

Although both classes describe the same physics, they originate from different theoretical starting points, are parametrised by different material constants (Lam\'e parameters, wave speeds or nondimensional moduli), and have been verified on disjoint sets of test cases.
A systematic comparison on a common mathematical foundation, with identical grids, identical boundary conditions and a single software environment, is therefore lacking.
In particular, to the best of our knowledge, moment-chain schemes have not yet been verified with \glspl{ms} to determine their \gls{eoc}.
Moreover,~\cite{Faust2024DirichletElastodynamics} indicated that moment-chain schemes with non-periodic boundary conditions might reach second-order grid convergence, but observed only first-order convergence in their numerical experiments.
Finally, transferring the schemes to engineering applications requires an analysis of their stability and of how it relates to the design principles of each scheme.

The aim of the present work is to compare recent \glspl{lbm} for elastodynamics on equal terms and to assess their applicability to engineering problems.
To the best of the authors' knowledge, this is the first comparison of moment-chain and multi-population schemes on identical grids, boundary conditions and error measures.
To this end, we consider four schemes, namely a moment-chain and a multi-population scheme for linear elasticity and for hyperelasticity (nonlinear elasticity), respectively, and present them in a common mathematical formulation that highlights the similarities and differences of their design.
All schemes are expressed in terms of Young's modulus~$E$ and Poisson's ratio~$\nu$ under the plane strain assumption, so that they can be parametrised directly with the material data commonly used in engineering practice.
For the moment-chain schemes, we propose modifications that yield second-order consistency in the dissipation-free limit $\tau = 0.5$.
We verify all schemes with linear or nonlinear \glspl{ms} of small amplitude on periodic domains and with Dirichlet, Neumann and mixed boundary conditions.
Since practical use requires stability over the range of material parameters encountered in engineering, we determine for each scheme the range of Poisson's ratios in which its runs remain bounded.
Finally, we examine the Neumann boundary treatment of the nonlinear schemes by means of a homogeneous test problem with a vanishing exact solution.

To enable a reliable comparison, all schemes are implemented in the open-source framework \texttt{OpenLB}~\cite{OpenLBPaper2021,OpenLB19}, which runs on \glspl{cpu} and \glspl{gpu} without changes to the model code~\cite{Kummerlaender2023}.
The common code base ensures the same geometry, unit conversion, manufactured-solution data and error evaluation for all schemes.
Making the schemes publicly available in \texttt{OpenLB} also enables future comparisons and makes the present results reproducible.
Beyond the comparison, implementing \glspl{lbm} for solid mechanics in a framework that already provides efficient fluid solvers~\cite{Kummerlaender2026Efficient} is a step towards monolithic lattice Boltzmann simulations of \gls{fsi} within a single code.
It also makes optimisation methods available for solid mechanics, as recently demonstrated in~\cite{Grafen2026}.

The paper is organised as follows.
\Cref{sec:structural_mechanics} summarises the governing equations of linear and nonlinear elastodynamics under the plane strain assumption.
\Cref{sec:LBM_linear} introduces the \glspl{lbm} for linear elasticity and \cref{sec:LBM_nonlinear} those for hyperelasticity, both in a common notation and parametrised by $E$ and $\nu$.
In \cref{sec:results}, we verify the schemes with \glspl{ms}, determine the range of Poisson's ratios with bounded runs and examine the Neumann boundary treatment of the nonlinear schemes with a homogeneous test problem.
\Cref{sec:conclusion} summarises the findings, states the limitations of the study and gives recommendations on the applicability of the schemes.

\section{Balance Laws and Constitutive Models in Elastodynamics}
\label{sec:structural_mechanics}

Unlike fluids, solid materials possess a physical memory of their initial, undeformed reference state.
Because internal stresses in a solid arise as a direct consequence of the deformation relative to this initial configuration, solid mechanics is most naturally cast in a total Lagrangian formulation~\cite{Holzapfel2000, Bonet2008}.
In this description, all kinematic and kinetic quantities are evaluated with respect to the fixed reference configuration $\Omega_0$.

Let $\vect{X}$ denote the material coordinates in the reference configuration and $\vect{x}$ the spatial coordinates in the current, deformed configuration $\Omega$.
The displacement vector is defined as $\vect{d} = \vect{x} - \vect{X}$. The mapping between the configurations is characterised by the deformation gradient tensor $\tensor{F}$, given by
\begin{equation}
    \tensor{F} = \frac{\partial \vect{x}}{\partial \vect{X}} = \tensor{I} + \nabla_{\vect{X}} \vect{d} = \tensor{I} + \tensor{H},
    \label{eq:def_F}
\end{equation}
where $\tensor{I}$ is the second-order identity tensor and $\nabla_{\vect{X}} \vect{d} = \tensor{H} $ is the displacement gradient tensor.
The velocity and the rate of the deformation gradient follow as
\begin{equation}
    \vect{v} = \frac{\partial \vect{d}}{\partial t}, \qquad
    \dot{\tensor{F}} = \frac{\partial \tensor{F}}{\partial t} = \nabla_{\vect{X}} \vect{v},
    \label{eq:def_v}
\end{equation}
where all time derivatives are taken at a fixed material point $\vect{X}$.
In the total Lagrangian description, the partial time derivative therefore coincides with the material time derivative.

The Cauchy stress $\tensor{\sigma}$ and the \gls{s1pk} $\tensor{P}$ describe the same resultant force on a surface element, $\tensor{\sigma}\,\mathrm{d}\vect{a} = \tensor{P}\,\mathrm{d}\vect{A}$, where $\mathrm{d}\vect{a}$ and $\mathrm{d}\vect{A}$ denote the oriented area elements in the current and reference configuration.
Together with Nanson's formula $\mathrm{d}\vect{a} = J\,\tensor{F}^{-T}\mathrm{d}\vect{A}$~\cite{Holzapfel2000}, this yields the Piola transformation
\begin{equation}
    \tensor{P} = J \tensor{\sigma} \tensor{F}^{-T},
    \label{eq:piola}
\end{equation}
where $J = \det(\tensor{F})$ is the Jacobian determinant representing the volume change.
The symmetric \gls{s2pk} $\tensor{S} = \tensor{F}^{-1} \tensor{P}$ expresses forces and areas entirely in the material frame.

In elastodynamics, thermal effects are neglected and the material is ideally elastic, so no energy is dissipated.
In the reference configuration, the balances of mass, momentum and energy read~\cite{Holzapfel2000, Bonet2008}
\begin{align}
    \frac{\partial \rho_0}{\partial t} &= 0, \label{eq:mass_balance}\\
    \frac{\partial (\rho_0 \vect{v})}{\partial t} &= \nabla_{\vect{X}} \cdot \tensor{P} + \rho_0 \vect{b}, \label{eq:momentum_balance}\\
    \frac{\partial}{\partial t} \left( \frac{1}{2} \rho_0 \vect{v} \cdot \vect{v} + \Psi \right) &= \nabla_{\vect{X}} \cdot \left( \tensor{P}^T \vect{v} \right) + \rho_0 \vect{b} \cdot \vect{v}, \label{eq:energy_balance}
\end{align}
where $\vect{b}$ is the external body force per unit mass and $\Psi$ is the strain energy per unit reference volume.

Because all quantities refer to the fixed reference configuration, the mass balance~\cref{eq:mass_balance} is trivial, and the reference density~$\rho_0$ does not change in time.
The current density follows directly from the deformation as $\rho = \rho_0 / J$.
The energy balance is not an independent equation either.
For the hyperelastic materials considered here, $\tensor{P} = \partial \Psi / \partial \tensor{F}$, and \cref{eq:energy_balance} follows from \cref{eq:momentum_balance}.
The only equation that has to be solved is therefore the momentum balance, which, together with $\vect{v} = \partial \vect{d} / \partial t$, describes the propagation of elastic waves through the solid~\cite{Achenbach1973}.

To complete the initial boundary value problem, conditions must be prescribed on the boundary $\partial\Omega_0$ of the reference configuration.
The boundary is split into two disjoint parts, $\partial\Omega_0 = \Gamma_0^{D} \cup \Gamma_0^{N}$ with $\Gamma_0^{D} \cap \Gamma_0^{N} = \emptyset$, on which either the kinematics or the kinetics are prescribed:
\begin{align}
    \vect{v} &= \vect{v}^D && \text{on } \Gamma_0^{D}, \label{eq:bc_dirichlet}\\
    \tensor{P}\vect{n} &= \vect{T}^N && \text{on } \Gamma_0^{N}, \label{eq:bc_neumann}
\end{align}
where $\vect{n}$ is the outward unit normal in the reference configuration, and the superscripts $D$ and $N$ denote data prescribed on the Dirichlet and Neumann boundary, respectively.
The Dirichlet condition~\cref{eq:bc_dirichlet} prescribes the velocity, which, via $\vect{v} = \partial \vect{d}/\partial t$, is equivalent to prescribing the displacement $\vect{d}^D$ up to its initial value.
The Neumann condition~\cref{eq:bc_neumann} prescribes the nominal traction $\vect{T}^N$, i.e.\ the force per unit reference area.
It describes the same force as the true (Cauchy) traction $\vect{t}$ acting on the deformed
surface, i.e.\ $\vect{T}^{N}\mathrm{d}A = \vect{t}\,\mathrm{d}a$, so that the two tractions differ only by the area ratio $\mathrm{d}a/\mathrm{d}A$ given by Nanson's formula.
The system is closed by the initial conditions $\vect{d}(\vect{X},0) = \vect{d}_0(\vect{X})$ and $\vect{v}(\vect{X},0) = \vect{v}_0(\vect{X})$ in $\Omega_0$.

Integrating the energy balance~\cref{eq:energy_balance} over $\Omega_0$ and applying the divergence theorem shows that the total energy changes only through the work done by body forces and boundary tractions,
\begin{equation}
    \frac{\mathrm{d}}{\mathrm{d}t} \int_{\Omega_0} \left( \frac{1}{2} \rho_0 \vect{v} \cdot \vect{v} + \Psi \right) \mathrm{d}V
    = \int_{\Omega_0} \rho_0 \vect{b} \cdot \vect{v} \,\mathrm{d}V
    + \int_{\partial\Omega_0} \left(\tensor{P}\vect{n}\right) \cdot \vect{v} \,\mathrm{d}A.
    \label{eq:energy_global}
\end{equation}
For fixed walls ($\vect{v}^D = \vect{0}$) and traction-free surfaces ($\vect{T}^N = \vect{0}$), the boundary integral in~\cref{eq:energy_global} vanishes.

The system is closed by a constitutive law that links the stress to the strain.
Four material models are considered: \gls{le}, the \gls{svk} model, the \gls{nh} model and the \gls{lnh} model.
\Gls{le} applies only to infinitesimal deformations, $\tensor{F} \approx \tensor{I}$, for which all stress measures coincide ($\tensor{P} \approx \tensor{\sigma}$), and is formulated with the infinitesimal strain tensor,
\begin{equation}
    \tensor{P}_{LE} = \lambda \operatorname{tr}(\tensor{\varepsilon})\tensor{I} + 2\mu \tensor{\varepsilon}, \text{ with } \tensor{\varepsilon}~=~\frac{1}{2}\left(\nabla_{\vect{X}} \vect{d} + (\nabla_{\vect{X}} \vect{d})^T\right).
    \label{eq:P_LE}
\end{equation}
The \gls{svk} model is a hyperelastic extension of \gls{le} that accounts for large rotations but is restricted to small-to-moderate strains~\cite{Holzapfel2000}.
It relates the \gls{s2pk} linearly to the Green--Lagrange strain tensor $\tensor{E} = \frac{1}{2}(\tensor{F}^T\tensor{F} - \tensor{I})$, so that the \gls{s1pk} reads
\begin{equation}
    \tensor{P}_{SVK} = \tensor{F} \tensor{S} = \tensor{F} \left( \lambda \operatorname{tr}(\tensor{E})\tensor{I} + 2\mu \tensor{E} \right).
    \label{eq:P_SVK}
\end{equation}
The \gls{nh} model is a fully nonlinear hyperelastic model for finite deformations, often used for rubber-like materials~\cite{Ogden1984}.
A standard compressible formulation combines the \gls{nh} term with a quadratic volumetric penalty~\cite{Pence2015}, with the strain-energy density $\Psi_{NH} = \frac{\mu}{2}\left(\operatorname{tr}(\tensor{F}^T\tensor{F}) - 2\right) - \mu \ln(J) + \frac{\lambda}{2}(J-1)^2$, which gives
\begin{equation}
    \tensor{P}_{NH} = \frac{\partial \Psi_{NH}}{\partial \tensor{F}} = \mu \left( \tensor{F} - \tensor{F}^{-T} \right) + \lambda J (J-1) \tensor{F}^{-T}.
    \label{eq:P_NH}
\end{equation}
The \gls{lnh} model governs the volumetric response by a logarithmic function of $J$~\cite{Bonet2008}.
Its strain-energy density $\Psi_{LNH} = \frac{\mu}{2}\left(\operatorname{tr}(\tensor{F}^T\tensor{F}) - 2\right) - \mu \ln(J) + \frac{\lambda}{2}\left(\ln J\right)^2$ grows without bound under extreme compression ($J \to 0^+$) and extreme expansion ($J \to \infty$), which prevents non-physical inversion of material elements, and yields
\begin{equation}
    \tensor{P}_{LNH} = \frac{\partial \Psi_{LNH}}{\partial \tensor{F}} = \mu \left( \tensor{F} - \tensor{F}^{-T} \right) + \lambda \ln(J) \tensor{F}^{-T}.
    \label{eq:P_LNH}
\end{equation}
In all four models, $\lambda$ and $\mu$ are the Lam\'e parameters~\cite{Timoshenko1970, sadd2020}, which follow from Young's modulus $E$ and Poisson's ratio $\nu$ (\cref{app:material_conversion}).

\section{Lattice Boltzmann Methods for Linear Elastodynamics}
\label{sec:LBM_linear}

The two formulations of this section describe the propagation of small-amplitude waves in an isotropic, linear elastic solid, but start from different ends of the lattice Boltzmann design space.
The original moment-chain approach~\cite{Murthy2018, Escande2020} employs a single scalar distribution function on a standard D2Q9 lattice, whose zeroth, first and second moments carry the density, the momentum density and a stress tensor, respectively.
The part of the material law that deviates from a Poisson-type response is supplied through a \gls{fd} source term.
Corresponding Dirichlet- and Neumann-type boundary conditions for this scheme were developed in~\cite{Faust2024DirichletElastodynamics} and serve as the reference in this study.
The second approach~\cite{Boolakee2025LatticeConditions} instead recasts the elastodynamic equations as a first-order hyperbolic system and discretises it with a multi-population \gls{lbm}, in which each population is a vector holding one scalar component per equation of the system.
This design choice affects the admissible material parameters, the order of consistency, the stability and, most notably, the treatment of boundary conditions.
\Cref{tab:elastodyn_overview} summarises the key properties of both formulations as originally published.
In the following, the scheme of~\cite{Faust2024DirichletElastodynamics} is referred to as \FA~and that of~\cite{Boolakee2025LatticeConditions} as \BO.

The original publications parametrise the four schemes by different relaxation parameters.
To compare them on equal terms, $\tau$ denotes throughout this work the dimensionless \gls{bgk} relaxation time of every scheme, measured in units of the time step, so that the relaxation rate is $\omega = 1/\tau$.
In the notation of \cite{Faust2024DirichletElastodynamics,Mueller2025ExtendingElastodynamics}, which use a dimensional relaxation time $\bar{\tau}$, this means $\tau = \bar{\tau}/\dt$.
Their choice $\bar{\tau} = 0.55\,\dt$ corresponds to $\tau = 0.55$.
For all four schemes, $\tau = 0.5$ is the dissipation-free limit, and the leading-order numerical dissipation is proportional to $(\tau - 0.5)\,\dt$.
Under acoustic scaling and for fixed $\tau > 0.5$, it is therefore a first-order error.

\begin{table}[htbp]
  \centering
  \caption{Properties of the moment-chain scheme \FA~\cite{Faust2024DirichletElastodynamics} and the multi-population scheme \BO~\cite{Boolakee2025LatticeConditions} for linear elastodynamics, as originally published.}
  \label{tab:elastodyn_overview}
  \renewcommand{\arraystretch}{1.4}
  \begin{tabular}{@{}lll@{}}
    \toprule
      & \textbf{\FA} & \textbf{\BO} \\
    \midrule
    \textbf{Target equation} & Navier--Cauchy equation & Cauchy momentum balance with linear elastic law \\
    \textbf{Lattice Boltzmann form} & moment chain in $(\rho, \vect{j}, \tensor{\Pi})$ & first-order hyperbolic system in $\vect{U}\in\mathbb R^5$ \\
    \textbf{Populations} & scalar $\bar f_i$ & vector-valued $\vect{f}_{i}\in\mathbb R^5$ \\
    \textbf{Stencil} & D2Q9 & D2Q4$^5$ \\
    \textbf{Collision} & \gls{bgk}, $\tau = 0.55$ (damped) & \gls{bgk}, $\tau = 0.5$ (dissipation-free) \\
    \textbf{Material parameters} & restricted (close to $\lambda=\mu$) & arbitrary $K,\mu>0$ \\
    \textbf{Stability} & finite-time only (empirical) & proven, \gls{cfl}-like condition \\
    \textbf{Bulk consistency} & 2nd order (Crank-Nicolson) & 2nd order (asymptotic expansion) \\
    \textbf{Dirichlet BC} & modified bounce-back, 1st order & mixed (anti-)bounce-back, 2nd order \\
    \textbf{Neumann BC} & modified anti-bounce-back, 1st order & mixed (anti-)bounce-back, 2nd order~\cite{BoolakeeDiss2025} \\
    \textbf{Geometry} & non-lattice-conforming & grid-aligned \\
    \textbf{Observed convergence} & 1st order (vs.\ finite element reference) & 2nd order (\glspl{ms}) \\
    \bottomrule
  \end{tabular}
\end{table}

\subsection{Moment-Chain LBM by Faust et al.~(2024)}
\label{sec:Faust2024}

The moment-chain formulation~\cite{Faust2024DirichletElastodynamics} starts from the Navier--Cauchy equation
\begin{equation}
  \rho_0\, \partial_t^2 d_\alpha
  = (\lambda+\mu)\, \partial_\alpha \partial_\beta d_\beta
  + \mu\, \partial_\beta \partial_\beta d_\alpha
  + \rho_0 b_\alpha .
  \label{eq:faust_lame_navier}
\end{equation}
The first term on the right-hand side acts on the dilatation $\partial_\beta d_\beta$ and thus governs the volumetric response, whereas the second term is a vector Laplacian associated with shear.
Together, they constitute the divergence of the Cauchy stress
\begin{equation}
  \sigma_{\alpha\beta} = \lambda\, \partial_\gamma d_\gamma\, \delta_{\alpha\beta} + \mu \left( \partial_\alpha d_\beta + \partial_\beta d_\alpha \right)
  \label{eq:faust_sigma}
\end{equation}
of an isotropic linear elastic material.

In contrast to~\cite{Murthy2018}, \cite{Faust2024DirichletElastodynamics} formulate the problem in the reference configuration, i.e.\ $\partial_t$ is the material time derivative and $\partial_\alpha$ the derivative with respect to~$\vect{X}$. In the small-strain limit, this is a matter of interpretation, but it avoids convective terms and prepares the extension to finite strains (\cref{sec:Mueller2025}).

The \gls{lbm} acts as a solver for chains of conservation laws.
Following~\cite{Murthy2018},~\cref{eq:faust_lame_navier} is rewritten as
\begin{equation}
  \begin{aligned}
    \partial_t \rho + \partial_\alpha j_\alpha &= 0, \\
    \partial_t j_\alpha + \partial_\beta \Pi_{\alpha\beta}
      &= \rho_0 b_\alpha + \frac{\mu-\lambda}{\rho_0}\, \partial_\alpha \rho, \\
    \partial_t \Pi_{\alpha\beta} + \partial_\gamma Q_{\alpha\beta\gamma} &= 0,
    \qquad
    Q_{\alpha\beta\gamma} = \frac{\mu}{\rho_0}
      \left( j_\alpha \delta_{\beta\gamma} + j_\beta\delta_{\alpha\gamma}
      + j_\gamma \delta_{\alpha\beta}\right),
  \end{aligned}
  \label{eq:faust_moment_chain}
\end{equation}
with the linearised current density $\rho = \rho_0 (1 - \partial_\alpha d_\alpha)$, the linear momentum density $j_\alpha = \rho_0\, \partial_t d_\alpha$ and the Poisson stress
\begin{equation}
  \Pi_{\alpha\beta}
  = -\mu \left( \partial_\beta d_\alpha + \partial_\alpha d_\beta
     + \partial_\gamma d_\gamma \delta_{\alpha\beta}\right)
  = -\sigma_{\alpha\beta} + (\lambda-\mu)\partial_\gamma d_\gamma
     \delta_{\alpha\beta}.
  \label{eq:faust_poisson_stress}
\end{equation}
The variable $\rho$ is not a physical density but a scalar carrier of the dilatational strain, which allows the volumetric part of the material law to enter the momentum balance through $\partial_\alpha\rho$ without computing $\vect{d}$.
The tensor $\tensor{\Pi}$ equals the negated Cauchy stress~\cref{eq:faust_sigma} only for a Poisson solid ($\lambda=\mu$).
The mismatch $(\lambda-\mu)\,\partial_\gamma d_\gamma\, \delta_{\alpha\beta}$ is what the source term in the second equation of~\cref{eq:faust_moment_chain} compensates.
The displacement itself does not appear in the chain and is recovered, if required, by time integration of $\vect{v}$.

The lattice speed is tied to the shear wave speed by the standard D2Q9 isotropy condition
\begin{equation}
  c_\mu = c_s = \frac{1}{\sqrt 3}\,\frac{\dx}{\dt},
  \label{eq:faust_lattice_speed}
\end{equation}
so that once $\dx$ is chosen, $\dt$ is fixed.

A single scalar distribution function must encode all variables of~\cref{eq:faust_moment_chain}: a scalar ($\rho$), a vector ($\vect{j}$) and a symmetric second-order tensor ($\tensor{\Pi}$, with three independent components in 2D), i.e.\ six independent moments up to second order.
The equilibrium distribution proposed in~\cite{Murthy2018},
\begin{equation}
  f_i^{\mathrm{eq}} = w_i \left[ \rho + \frac{1}{c_s^2} c_{i\alpha} j_\alpha
  + \frac{1}{2 c_s^4} \left(\Pi_{\alpha\beta} - \rho c_s^2\delta_{\alpha\beta}\right)
    \left(c_{i\alpha} c_{i\beta} - c_s^2 \delta_{\alpha\beta}\right)\right],
  \label{eq:faust_feq}
\end{equation}
reproduces these moments exactly,
\begin{equation}
  \sum_i f_i^{\mathrm{eq}} = \rho, \qquad
  \sum_i c_{i\alpha} f_i^{\mathrm{eq}} = j_\alpha, \qquad
  \sum_i c_{i\alpha} c_{i\beta} f_i^{\mathrm{eq}} = \Pi_{\alpha\beta},
  \label{eq:faust_feq_moments}
\end{equation}
where the second-order moment in~\cref{eq:faust_feq_moments} relies on the fourth-order isotropy of the D2Q9 lattice.
The remaining three of the nine D2Q9 moments are of higher order and are not constrained by the equilibrium.
The D2Q9 lattice is the smallest standard square lattice in 2D with this property~\cite{Krueger2017}.
Moreover, the evolution of $\tensor{\Pi}$ is governed by the third-order moment $\tensor{Q}$, which is not a free design quantity but fixed by the lattice.
As shown in~\cite{Faust2024DirichletElastodynamics}, the isotropy defect of the D2Q9 lattice yields $Q_{AAA} = 3 c_s^2 j_A = 3\mu j_A/\rho_0$, instead of the value $(\lambda+2\mu) j_A/\rho_0$ that a direct evolution equation for the Cauchy stress would require.
For this reason, the Cauchy stress cannot be a moment of the distribution function, and the detour via the Poisson stress and the \gls{fd} source term becomes necessary.

The restriction on the admissible material parameters follows directly from the above.
The lattice kinetics reproduce only the Poisson-solid part of the material law ($\lambda=\mu$, i.e.\ $\nu = 0.25$ in plane strain), because the shear wave speed is locked to the lattice through~\cref{eq:faust_lattice_speed} and the third-order moment is fixed by the stencil.
The deviation from the Poisson solid enters exclusively through the source term
\begin{equation}
  S^{\mathrm{FD}}_\alpha = \rho_0 b_\alpha
  + \frac{\mu-\lambda}{\rho_0}\, \partial^{\mathrm{FD}}_\alpha \rho ,
  \label{eq:faust_source}
\end{equation}
in which the gradient of $\rho$ is evaluated by a (second-order) central \gls{fd}.
This term is a non-local correction that is not covered by the lattice Boltzmann stability mechanism.
The von Neumann analysis in~\cite{Escande2020} shows that the resulting scheme is stable only for the special parameter combination in which the correction vanishes, and~\cite{Faust2024DirichletElastodynamics} confirm that instabilities grow more rapidly the further $\lambda$ deviates from $\mu$.
For this reason, \cite{Faust2024DirichletElastodynamics} use $\tau = 0.55$, which reduces the bulk scheme to first order.
Whether this damping stabilises the modified bulk scheme of the present work is analysed in \cref{app:vonNeumann}.
As a consequence, only finite-time simulations are possible, and incompressible or nearly incompressible materials ($\nu \to 0.5$, $\lambda \gg \mu$) cannot be simulated at all.

The central contribution of~\cite{Faust2024DirichletElastodynamics} is a pair of local, bounce-back-type boundary rules for arbitrarily valued Dirichlet and Neumann conditions.
The boundary $\partial\Omega_0$ is assumed to lie half a lattice link away from the boundary lattice sites, $\vect{x}_{\mathrm{bd}} = \vect{x} + \frac{1}{2} c_i \dt$, and every missing incoming population $\bar f_{\bar\imath}$ is reconstructed from the post-collision population $\bar f^{*}_i$ that would leave the domain in the opposite direction.
Both rules are shown in the appendix of~\cite{Faust2024DirichletElastodynamics} to be first-order consistent with the target boundary values at $\vect{x}_{\mathrm{bd}}$.

Dirichlet conditions prescribe the velocity $\vect{v}^D$ on $\Gamma_0^{D}$ and are imposed through the momentum density $\vect{j}^D = \rho_0\, \vect{v}^D$, since the displacement itself is not available in the algorithm.
If a displacement $\vect{d}^D$ is prescribed instead, $\vect{v}^D = \partial_t \vect{d}^D$ is used.
The missing populations are then given by the modified bounce-back rule
\begin{equation}
  \bar f_{\bar\imath}(\vect{x}, t+\dt) = \bar f^{*}_i(\vect{x}, t) - \frac{2}{c_s^2}\, w_i\, c_{i\alpha}\, j^D_{\alpha},
  \label{eq:FAU_dirichlet}
\end{equation}
where $\bar\imath$ denotes the direction opposite to $i$, i.e.\ $\vect{c}_{\bar\imath} = -\vect{c}_i$.
For fixed walls ($\vect{v}^D = \vect{0}$), \cref{eq:FAU_dirichlet} reduces to the classical bounce-back.
A Taylor expansion shows that~\cref{eq:FAU_dirichlet} enforces $c_{i\alpha}\, j_\alpha(\vect{x}^D, t) = c_{i\alpha}\, j^D_\alpha + \mathcal O(\dt)$ at the boundary point $\vect{x}^D = \vect{x} + \frac{1}{2}\vect{c}_i \dt$.
Each link therefore fixes only the projection of $\vect{j}$ onto $\vect{c}_i$, so at least two links in linearly independent directions must cross the boundary to determine both components of $\vect{j}$.
The neglected $\mathcal O(\dt)$ terms are identified explicitly, and the authors note that a second-order rule would have to cancel them.

Neumann conditions prescribe the traction $\vect{T}^N$ on $\Gamma_0^{N}$.
In the linear setting, $\tensor{P} \approx \tensor{\sigma}$, so the condition reads $\tensor{\sigma}^N \vect{n} = \vect{T}^N$.
They are more involved for two reasons: the traction fixes only two of the three independent components of the symmetric Cauchy stress, and the algorithm works with $\tensor{\Pi}$ rather than $\tensor{\sigma}$.
The procedure has four steps.
First, the equations are rotated into a boundary-aligned frame with unit normal $\vect{n}$ and unit tangent $\vect{s}$, where $\sigma^N_{nn} = \vect{n} \cdot \vect{T}^N$ and $\sigma^N_{ns} = \vect{s} \cdot \vect{T}^N$.
Second, the undetermined tangential component $\sigma^N_{ss}$ and the boundary density $\rho^N$ are obtained by linear extrapolation along the lattice link to $\vect{x}^N = \vect{x} + \frac{1}{2}\vect{c}_i \dt$, $\phi^N = \frac{1}{2} \left(3 \phi(\vect{x}, t) - \phi(\vect{x} - \vect{c}_i \dt, t) \right) + \mathcal O(\dt^2)$.
Third, the stress is rotated back and converted to the Poisson stress $\tensor{\Pi}^N$ via~\cref{eq:faust_poisson_stress}, using $\partial_\gamma d_\gamma = -\delta\rho^N / \rho_0$ with the density deviation $\delta\rho^N = \rho^N - \rho_0$.
Finally, the modified anti-bounce-back rule
\begin{equation}
  \bar f_{\bar\imath}(\vect{x}, t + \dt) =
  -\bar f^{*}_i(\vect{x}, t)
  + 2 w_i \left[ \rho^N + \frac{1}{2c_s^4} \left(\Pi^N_{\alpha\beta} - \rho^N c_s^2\delta_{\alpha\beta}\right)
    \left(c_{i\alpha}c_{i\beta} - c_s^2\delta_{\alpha\beta}\right)\right].
  \label{eq:FAU_neumann}
\end{equation}
is applied.
For this rule to determine all three components of $\tensor{\Pi}$, the dyads $\vect{c}_i \otimes \vect{c}_i$ of the links crossing the boundary must span the space of symmetric tensors.
On a D2Q9 lattice this requires cut links in at least three non-parallel directions, which is not the case, e.g., at convex corners or along parts of a circular hole.
The second and third steps make the rule non-local, since one interior neighbour is required, and once more introduce a dependence on the Lam\'e parameters $\lambda$ and $\mu$ through the stress conversion.

The rules are simple, local up to one neighbour, and applicable at first order to non-lattice-conforming boundaries, as demonstrated for a plate with a circular hole and for a suddenly loaded stationary crack, where the mode-I stress intensity factor agrees well with Freund's analytical solution.
The price is (a) a first-order convergence of the displacement error observed in the plate tension benchmark against an \gls{fe}~reference, and (b) under- or over-determinacy at sites where the number of cut links does not match the number of boundary equations.
Instabilities are observed to originate at corners with Neumann boundaries, but whether they stem from the boundary rules or from the bulk scheme could not be separated.

The bulk scheme of \cite{Faust2024DirichletElastodynamics} is formally second-order consistent for $\tau = 0.5$.
We argue that the first-order convergence observed in \cite{Faust2024DirichletElastodynamics} can be attributed to four causes, whose individual contributions were not tested separately in the present work.
First, the relaxation time $\tau = 0.55$ introduces numerical dissipation proportional to $(\tau - 0.5)\,\dt$.
Second, the boundary rules \cref{eq:FAU_dirichlet,eq:FAU_neumann} discard $\mathcal{O}(\dt)$ terms proportional to $\tau - 0.5$ and evaluate the boundary data at the time level $t$ instead of $t + \dt/2$.
Third, the finite-difference gradient in the source~\cref{eq:faust_source} uses missing or low-order data next to the boundary.
Fourth, the displacement is post-processed with the first-order rule $d^{n+1}_\alpha = d^n_\alpha + \dt\, j^{n+1}_\alpha/\rho_0$.
In the present work, the scheme is run at $\tau = 0.5$, all boundary data are evaluated at $(\boldsymbol{x}_w, t + \dt/2)$, the gradient is computed with an isotropic stencil and second-order extrapolation at the boundary, the undetermined Neumann quantities are obtained by second-order extrapolation with a half-step shift, and the displacement is integrated with the trapezoidal rule.
In addition, the $(\tau - 0.5)$-dependent terms are added to the boundary rules.
These terms vanish identically for $\tau = 0.5$, so that the boundary rules of \cite{Faust2024DirichletElastodynamics} remain unchanged in the dissipation-free limit and are corrected only for $\tau > 0.5$ (\cref{sec:Faust2024_extension}).
For $\tau > 0.5$, however, the bulk remains first order because of the numerical dissipation.
Second-order consistency is therefore restored only for $\tau = 0.5$, where the bulk scheme is linearly unstable for $\lambda \neq \mu$ (\cref{app:vonNeumann}), so that second-order convergence can be observed only before this instability becomes visible (\cref{sec:results_bulk}).

\subsection{Multi-Population LBM by Boolakee et al.~(2025)}
\label{sec:Boolakee2025}

The scheme of~\cite{Boolakee2025LatticeConditions} starts from the momentum balance of a linear elastic continuum,
\begin{equation}
  \rho_0\, \partial_t^2 d_\alpha = \partial_\beta \sigma_{\alpha\beta} + \rho_0 b_\alpha
  \quad\text{in } \Omega_0 \times (0,t_f).
  \label{eq:boolakee_pde}
\end{equation}
In contrast to~\cref{eq:faust_lame_navier}, the isotropic material law is not parametrised by the Lam\'e parameters but by two wave speeds,
\begin{equation}
  \sigma_{\alpha\beta}
  = \rho_0 c_K^2\, \partial_\gamma d_\gamma\, \delta_{\alpha\beta}
  + \rho_0 c_\mu^2 \left( \partial_\alpha d_\beta + \partial_\beta d_\alpha
    - \partial_\gamma d_\gamma\, \delta_{\alpha\beta} \right),
  \label{eq:boolakee_material}
\end{equation}
namely the shear speed $c_\mu$ and a bulk-type speed $c_K$ whose definition depends on the setting (see~\cref{app:material_conversion}).
The first term on the right-hand side is the volumetric stress, the second, which is trace-free in two dimensions, the deviatoric stress.
This is the same physics as~\cref{eq:faust_lame_navier}, but the split into volumetric and deviatoric parts, rather than into $\lambda$ and $\mu$ terms, is what later yields a symmetric hyperbolic system.
Since $\rho_0$ is constant, \cite{Boolakee2025LatticeConditions} divide~\cref{eq:boolakee_pde} by it and work with the density-scaled stress $\sigma_{\alpha\beta}/\rho_0$ throughout.
Here, $\tensor{\sigma}$ always denotes the Cauchy stress itself and $\rho_0$ is kept explicit.
The formulation is geometrically linear, so that material and spatial coordinates coincide and the scheme is implicitly Lagrangian.

Instead of a moment chain, \cref{eq:boolakee_pde} is converted into an equivalent first-order system by introducing the velocity $v_\alpha = \partial_t d_\alpha$ and three scaled strain fluxes
\begin{equation}
  \fluxs = -c_K\, \partial_\gamma d_\gamma, \qquad
  \fluxd = -c_\mu \left( \partial_x d_x - \partial_y d_y \right), \qquad
  \fluxsh = -c_\mu \left( \partial_x d_y + \partial_y d_x \right),
  \label{eq:boolakee_fluxes}
\end{equation}
denoted by $j$ in~\cite{Boolakee2025LatticeConditions}.
The symbol $\varepsilon$ is used here to avoid confusion with the momentum density $\vect{j}$.
In terms of these, the Cauchy stress~\cref{eq:boolakee_material} reads
\begin{equation}
  \sigma_{xx} = -\rho_0 \left( c_K \fluxs + c_\mu \fluxd \right), \qquad
  \sigma_{yy} = -\rho_0 \left( c_K \fluxs - c_\mu \fluxd \right), \qquad
  \sigma_{xy} = \sigma_{yx} = -\rho_0\, c_\mu \fluxsh,
  \label{eq:boolakee_stress_recovery}
\end{equation}
so that~\cref{eq:boolakee_pde}, together with the time derivatives of~\cref{eq:boolakee_fluxes}, yields
\begin{equation}
  \begin{aligned}
    \partial_t v_x + \partial_x \left( c_K \fluxs + c_\mu \fluxd \right) + \partial_y \left( c_\mu \fluxsh \right) &= b_x, \\
    \partial_t v_y + \partial_x \left( c_\mu \fluxsh \right) + \partial_y \left( c_K \fluxs - c_\mu \fluxd \right) &= b_y, \\
    \partial_t \fluxs + c_K\, \partial_\gamma v_\gamma &= 0, \\
    \partial_t \fluxd + c_\mu \left( \partial_x v_x - \partial_y v_y \right) &= 0, \\
    \partial_t \fluxsh + c_\mu \left( \partial_x v_y + \partial_y v_x \right) &= 0.
  \end{aligned}
  \label{eq:boolakee_system}
\end{equation}
Compactly, $\partial_t \vect{U} + \partial_\alpha \vect{\Phi}_\alpha(\vect{U}) = \vect{B}$ with
$\vect{U} = \begin{bmatrix} v_x & v_y & \fluxs & \fluxd & \fluxsh \end{bmatrix}^T$,
$\vect{B} = \begin{bmatrix} b_x & b_y & 0 & 0 & 0 \end{bmatrix}^T$
and linear fluxes $\vect{\Phi}_\alpha = \tensor{A}_\alpha \vect{U}$, $\alpha \in \{x,y\}$.
The scaling of $\fluxs$, $\fluxd$ and $\fluxsh$ with the wave speeds is chosen such that $\tensor{A}_x$ and $\tensor{A}_y$ are symmetric, which makes the stability proof straightforward.

The five components of $\vect{U}$ play the role of the six moments $(\rho, j_\alpha, \Pi_{\alpha\beta})$ in~\cref{eq:faust_moment_chain}: the velocity $v_\alpha$ replaces $j_\alpha/\rho_0$, and $(\fluxs, \fluxd, \fluxsh)$ replace the Poisson stress $\tensor{\Pi}$ and the density $\rho$.
In contrast to~\cite{Faust2024DirichletElastodynamics}, the Cauchy stress is recovered exactly from the numerical solution by the linear map~\cref{eq:boolakee_stress_recovery} (eq.~(43) of~\cite{Boolakee2025LatticeConditions}, there for the density-scaled stress), rather than via the Poisson stress~\cref{eq:faust_poisson_stress} and a \gls{fd} correction.
The displacement $\vect{d}$ is obtained in the collision step by trapezoidal time integration of $\vect{v}$, which preserves second-order accuracy.

For the analysis and the numerical examples, \cite{Boolakee2025LatticeConditions} nondimensionalise~\cref{eq:boolakee_system} with a reference length $L_{\mathrm{ref}}$, time $T_{\mathrm{ref}}$ and speed $V_{\mathrm{ref}}$.
Since the problem is linear, $V_{\mathrm{ref}}$ only scales the solution amplitude and can be chosen arbitrarily.
Because the scheme is dimensionally consistent, it is presented here in physical units, and a tilde denotes a dimensionless value only where parameters are reported, e.g.\ $\tilde c_K = c_K\, T_{\mathrm{ref}}/L_{\mathrm{ref}}$ and $\tilde c_\mu = c_\mu\, T_{\mathrm{ref}}/L_{\mathrm{ref}}$.
The lattice speed $c = \dx/\dt$ is kept constant under refinement (acoustic scaling).
Unlike in~\cite{Faust2024DirichletElastodynamics}, $c$ is not tied to any physical wave speed by a lattice isotropy condition.
The material speeds are free parameters, subject only to the stability condition below.
In the numerical examples of \cite{Boolakee2025LatticeConditions}, the domain is $(0,L_{\mathrm{ref}})^2$, $t_f$ is a multiple of $T_{\mathrm{ref}}$, and material combinations are given directly as pairs $(\tilde c_K^2, \tilde c_\mu^2)$.

In the multi-population \gls{lbm}, the populations $\vect{f}_i \in \mathbb{R}^5$ carry one scalar component per equation of~\cref{eq:boolakee_system}.
Each scalar equation is a simple conservation law,
\begin{equation}
  \partial_t U_k + \partial_\alpha \Phi_{\alpha,k} = B_k, \qquad k = 1,\dots,5,
  \label{eq:boolakee_scalar}
\end{equation}
and \cref{eq:boolakee_scalar} involves only three quantities, the conserved variable and its two flux components.
Three independent moments, and hence three velocities, therefore suffice per scalar equation.
The fourth velocity is added only to obtain a regular Cartesian lattice, and its extra moment is constrained to zero.
Let $\vect{e}_i = (e_{ix}, e_{iy}) \in \{(1,0),(0,1),(-1,0),(0,-1)\}$, $i = 1,\dots,4$, denote the discrete velocity directions, so that $\vect{c}_i = c\, \vect{e}_i$.
The equilibrium is the linear expression
\begin{equation}
  \vect{f}^{\mathrm{eq}}_i
  = \frac{1}{4} \left[ \vect{U}^{\mathrm{num}}
  + \frac{2}{c} \left( e_{ix}\, \vect{\Phi}_x(\vect{U}^{\mathrm{num}})
  + e_{iy}\, \vect{\Phi}_y(\vect{U}^{\mathrm{num}}) \right) \right],
  \label{eq:boolakee_feq}
\end{equation}
so that the zeroth moment returns $\vect{U}^{\mathrm{num}}$ and the first moments return the fluxes.
Neither a second-order moment nor higher-order lattice isotropy is needed.
This is because the coupling between velocity and stress does not pass through the moment hierarchy of a single distribution, as in~\cref{eq:faust_moment_chain}, but through the flux matrices $\tensor{A}_\alpha$ acting on the vector-valued populations.
The structural obstacle of the fixed third-order moment $Q_{\alpha\beta\gamma}$, which forces~\cite{Faust2024DirichletElastodynamics} onto D2Q9, therefore does not arise.
The gain lies in flexibility and in the analysis.

The populations are updated by a \gls{bgk} collision followed by streaming along the four lattice directions,
\begin{equation}
  \vect{f}^{*}_i(\vect{x},t)
  = \vect{f}_i(\vect{x},t)
  - \omega \left( \vect{f}_i(\vect{x},t) - \vect{f}^{\mathrm{eq}}_i(\vect{x},t) \right),
  \qquad
  \vect{f}_i(\vect{x} + \vect{c}_i \dt,\, t + \dt) = \vect{f}^{*}_i(\vect{x},t),
  \label{eq:boolakee_collision}
\end{equation}
where the numerical solution is the zeroth moment of the populations,
\begin{equation}
  \vect{U}^{\mathrm{num}} = \sum_{i=1}^4 \vect{f}_i.
  \label{eq:boolakee_zerothmoment}
\end{equation}
Since $\vect{f}^{\mathrm{eq}}_i$ has the same zeroth moment, the collision leaves $\vect{U}^{\mathrm{num}}$ unchanged and only relaxes the first moments towards the fluxes $\vect{\Phi}_\alpha(\vect{U}^{\mathrm{num}})$.

With $\omega = 2$ (i.e.\ $\tau = 0.5$ in~\cite{Boolakee2025LatticeConditions}), the collision~\cref{eq:boolakee_collision} reduces to $\vect{f}^{*}_i = 2\vect{f}^{\mathrm{eq}}_i - \vect{f}_i$, a reflection of the populations about equilibrium, and is therefore dissipation-free.
An asymptotic expansion shows second-order consistency of the interior scheme, provided that the initialisation and the boundary formulation are also second-order consistent, i.e.\ impose zero data at the first correction order.
A matching initialisation is derived, which requires second spatial derivatives of $\vect{d}_0$ and first spatial derivatives of $\vect{v}_0$.
Stability is proven in a weighted $L^2$ grid norm using pre-stability structures.
The symmetry of $\tensor{A}_\alpha$ yields a block-diagonal symmetriser $\tensor{K} = \operatorname{diag}(\tensor{k}_i)$, which is positive definite if and only if
\begin{equation}
  2 \sqrt{c_K^2 + c_\mu^2} < c = \frac{\dx}{\dt}.
  \label{eq:boolakee_cfl}
\end{equation}
Under this \gls{cfl}-like condition, collision and streaming are isometries.
Consequently, the norm of the population vector is exactly conserved on periodic domains and bounded in terms of the data for nonzero body loads.
Long-term tests over $10^6$ time steps confirm both the absence of dissipation and the sharpness of~\cref{eq:boolakee_cfl}.
Since \cref{eq:boolakee_cfl} involves only the sum $c_K^2 + c_\mu^2$, any ratio of bulk to shear modulus is admissible, including the incompressible limit that is out of reach for the moment-chain formulation.

The paper treats two cases: periodic boundaries, which are handled by wrapping the streaming step, and Dirichlet boundaries on rectangular, grid-aligned domains.
Neumann boundaries are proposed in~\cite{BoolakeeDiss2025}.
In both rules below, $\vect{x}_{\mathrm b}$ denotes a boundary node whose link $\vect{c}_i$ crosses the wall at $\vect{x}_{\mathrm w} = \vect{x}_{\mathrm b} + q_i \vect{c}_i \dt$, and $\bar\imath$ denotes the opposite direction, $\vect{e}_{\bar\imath} = -\vect{e}_i$.

For the hyperbolic system~\cref{eq:boolakee_system}, the Dirichlet condition translates into a mixed-type condition involving both the solution components and the normal fluxes,
\begin{equation}
  \vect{\Psi}(\vect{U})
  := \tensor{I}_u \vect{U} + n_\alpha\, \tensor{I}_\Phi \vect{\Phi}_\alpha(\vect{U})
  = \tensor{S}_{bc}\, \vect{v}^D
  \quad\text{on } \Gamma_0^D \times (0,t_f),
  \label{eq:boolakee_bc_cont}
\end{equation}
with $\tensor{I}_u = \operatorname{diag}(1,1,0,0,0)$, $\tensor{I}_\Phi = \operatorname{diag}(0,0,1,1,1)$, the outward unit normal $\vect{n}$ and a $5 \times 2$ matrix $\tensor{S}_{bc}$ built from $c_K$, $c_\mu$ and $\vect{n}$.
As in~\cite{Faust2024DirichletElastodynamics}, the boundary data enter only through the velocity, because the scheme does not carry the displacement.

The discrete rule mirrors this structure.
With the wall located exactly half a link from the boundary node ($q_i = 0.5$), the missing populations are set to
\begin{equation}
  \vect{f}_{\bar\imath}(\vect{x}_{\mathrm b}, t + \dt)
  = \tensor{D}\, \vect{f}^{*}_i(\vect{x}_{\mathrm b}, t)
  + \tensor{S}^D_{\bar\imath}\, \vect{v}^D(\vect{x}_{\mathrm w}, t + \tfrac{\dt}{2}),
  \qquad \tensor{D} = \operatorname{diag}(-1,-1,1,1,1),
  \label{eq:boolakee_bc_disc}
\end{equation}
where $\tensor{S}^D_i = \begin{bmatrix} \frac{1}{2} \tensor{I}_2 \\ \tensor{S}'_i \end{bmatrix}$ is the discrete counterpart of $\tensor{S}_{bc}$, evaluated for the direction of the missing population.
The sign matrix $\tensor{D}$ applies anti-bounce-back to the two velocity components, which prescribes the zeroth moment, i.e.\ $\vect{v} = \vect{v}^D$.
It applies bounce-back to the three flux components, which prescribes their normal fluxes.
By~\cref{eq:boolakee_system}, these are linear combinations of the velocity components and are therefore also determined by $\vect{v}^D$.
Because the populations are vector-valued, the two classical fluid-\gls{lbm} rules can be combined component-wise in a single expression, which a scalar \gls{lbm} cannot achieve with one bounce-back rule.

The asymptotic analysis (Proposition~2 of~\cite{Boolakee2025LatticeConditions}) shows that~\cref{eq:boolakee_bc_disc} reproduces~\cref{eq:boolakee_bc_cont} at leading order and imposes a homogeneous condition at the next order.
The boundary formulation is thus second-order consistent, but only because $q_i = 0.5$ makes the first-order error terms vanish identically.
These are proportional to $(q_i - \frac{1}{2})\, \partial_\alpha \vect{U}^{(0)}$.
The restriction to $q_i = 0.5$ is therefore the price of second order, and it is the reason why only grid-aligned rectangular boundaries are covered.
Stability in the presence of the Dirichlet rule is proven as well (Proposition~4 of~\cite{Boolakee2025LatticeConditions}).
The boundary map is a bijection between outgoing and incoming populations, and the symmetriser satisfies $\tensor{k}_{\bar\imath} = \tensor{D}^T \tensor{k}_i \tensor{D}$, so streaming with boundary handling remains an isometry for homogeneous data.
No such result exists for the boundary rules of~\cite{Faust2024DirichletElastodynamics}.

On axis-aligned boundaries, $\vect{n} \in \{\pm\vect{e}_x, \pm\vect{e}_y\}$, the Neumann condition~\cref{eq:bc_neumann} reduces component-wise to $\pm\sigma_{xx} = T^N_x$ and $\pm\sigma_{xy} = T^N_y$ for $\vect{n} = \pm\vect{e}_x$, and to $\pm\sigma_{xy} = T^N_x$ and $\pm\sigma_{yy} = T^N_y$ for $\vect{n} = \pm\vect{e}_y$~\cite{BoolakeeDiss2025}.
By~\cref{eq:boolakee_stress_recovery}, the Cauchy stress is a linear function of the strain fluxes $(\fluxs, \fluxd, \fluxsh)$ of $\vect{U}$ alone.
A traction condition is therefore a condition on two linear combinations of $(\fluxs, \fluxd, \fluxsh)$, while the velocity components remain unconstrained.
The proposed rule again has bounce-back structure,
\begin{equation}
  \vect{f}_{\bar\imath}(\vect{x}_{\mathrm b}, t + \dt)
  = \tensor{N}_i\, \vect{f}^{*}_i(\vect{x}_{\mathrm b}, t)
  + \frac{1}{\rho_0}\, \tensor{S}^N_{\bar\imath}\, \vect{T}^N(\vect{x}_{\mathrm w}, t + \tfrac{\dt}{2}),
  \qquad q_i = \tfrac{1}{2},
  \label{eq:boolakee_neumann_disc}
\end{equation}
but in~\cref{eq:boolakee_neumann_disc} the constant sign matrix $\tensor{D}$ of the Dirichlet rule is replaced by the material-dependent reflection matrix
\begin{equation}
  \tensor{N}_i =
  \begin{bmatrix}
    1 & 0 & 0 & 0 & 0 \\
    0 & 1 & 0 & 0 & 0 \\
    0 & 0 & -a_1 & (e_{iy}^2 - e_{ix}^2)\, a_2 & 0 \\
    0 & 0 & (e_{iy}^2 - e_{ix}^2)\, a_2 & a_1 & 0 \\
    0 & 0 & 0 & 0 & -1
  \end{bmatrix},
  \qquad
  a_1 = \frac{c_K^2 - c_\mu^2}{c_K^2 + c_\mu^2},
  \quad
  a_2 = \frac{2 c_K c_\mu}{c_K^2 + c_\mu^2},
  \label{eq:boolakee_N}
\end{equation}
which is the same for $i$ and $\bar\imath$, and the source matrix reads
\begin{equation}
  \tensor{S}^N_i =
  \begin{bmatrix}
    1/c & 0 \\
    0 & 1/c \\
    e_{ix}\, \kappa_1 & e_{iy}\, \kappa_1 \\
    e_{ix}\, \kappa_2 & -e_{iy}\, \kappa_2 \\
    e_{iy}\, \kappa_3 & e_{ix}\, \kappa_3
  \end{bmatrix},
  \qquad
  \kappa_1 = \frac{c_K}{2(c_K^2 + c_\mu^2)},
  \quad
  \kappa_2 = \frac{c_\mu}{2(c_K^2 + c_\mu^2)},
  \quad
  \kappa_3 = \frac{1}{2 c_\mu}.
  \label{eq:boolakee_S_neumann}
\end{equation}

In~\cref{eq:boolakee_N}, the velocity components are treated by plain bounce-back ($+1$), i.e.\ with the opposite sign of the Dirichlet case, and the shear strain flux $\fluxsh$ by anti-bounce-back ($-1$).
The $(\fluxs, \fluxd)$ block is a symmetric $2 \times 2$ matrix with $a_1^2 + a_2^2 = 1$, i.e.\ an orthogonal reflection in the plane of the volumetric and deviatoric strain fluxes.
Its axis depends on the ratio $c_\mu / c_K$, and its sign pattern switches between vertical ($e_{ix}^2 = 1$) and horizontal ($e_{iy}^2 = 1$) walls.
The outgoing volumetric and deviatoric information is mirrored back in exactly the combination that annihilates the normal stress $\sigma_{nn}$, while the tangential normal stress $\sigma_{ss}$ is left free.
This is the multi-population counterpart of what~\cite{Faust2024DirichletElastodynamics} achieve by rotation, extrapolation of $\sigma^N_{ss}$ and conversion to the Poisson stress $\tensor{\Pi}$.
Here, the undetermined component is handled implicitly by the reflection, and no neighbour information is needed.
Moreover, $\tensor{N}_i$ is orthogonal, so the stability proof of the Dirichlet case carries over verbatim by replacing $\tensor{k}_{\bar\imath} = \tensor{D}^T \tensor{k}_i \tensor{D}$ with
\begin{equation}
  \tensor{k}_{\bar\imath} = \tensor{N}_i^T\, \tensor{k}_i\, \tensor{N}_i
  \qquad \text{for } i = 1,\dots,4.
  \label{eq:boolakee_neumann_stab}
\end{equation}
With~\cref{eq:boolakee_neumann_stab}, streaming with the Neumann rule is again an isometry in the weighted $L^2$ grid norm for homogeneous tractions.

Consistency follows from the same asymptotic expansion around $(\vect{x}_{\mathrm w}, t + \dt/2)$ as for the Dirichlet rule.
For a vertical wall with outward normal $\vect{n} = -\vect{e}_x$, i.e.\ outgoing links with $e_{ix} = -1$, the leading order yields, up to a constant $5 \times 2$ matrix, the relations $-\sigma^{(0)}_{xx} = T^N_x$ and $-\sigma^{(0)}_{xy} = T^N_y$.
The opposite wall yields the mirrored relations, so the Neumann condition~\cref{eq:bc_neumann} is enforced exactly at leading order.
At the next order, the boundary residual consists of $\sigma^{(1)}_{xx}$, $\sigma^{(1)}_{xy}$ and a term proportional to $(q_i - \frac{1}{2})\, \partial_x (\sigma^{(0)}_{xx}, \sigma^{(0)}_{xy})$.
With $q_i = 0.5$, the latter vanishes and $\sigma^{(1)}_{xx} = \sigma^{(1)}_{xy} = 0$, which gives second-order consistency.
The analysis for horizontal walls is identical.

Manufactured solution studies on the unit square~\cite{Boolakee2025LatticeConditions,BoolakeeDiss2025} show second-order convergence of the displacement in the $L^2$ and $L^\infty$ norm with Dirichlet and Neumann boundaries, whereas the Cauchy stress converges with second order in $L^2$ but only with first order in $L^\infty$, which indicates a first-order stress error localised at the boundary, as for the elastostatic scheme~\cite{Boolakee2023AProblems,Boolakee2023DirichletDomains}.
With Neumann boundaries, $\kappa_3 \propto 1/c_\mu$ in~\cref{eq:boolakee_S_neumann} excludes the pure-bulk case $c_\mu = 0$, and for $(\tilde c_K^2, \tilde c_\mu^2) = (1.4, 0.1)$ the $L^\infty$ stress error levels off at a constant value confined to the corner nodes~\cite{BoolakeeDiss2025}.
In contrast to the corner instabilities observed in~\cite{Faust2024DirichletElastodynamics}, this corner error of the \BO~Neumann rule remains bounded and does not compromise its stability.

\section{Lattice Boltzmann Methods for Nonlinear Elastodynamics}
\label{sec:LBM_nonlinear}

The two formulations of this section extend the linear schemes of \cref{sec:LBM_linear} to finite deformations of hyperelastic solids.
Both are formulated in the reference configuration, i.e.\ in a total Lagrangian setting, in which the balance of linear momentum is expressed in terms of the \gls{s1pk} $\tensor{P}$, and the material behaviour enters through a hyperelastic constitutive law $\tensor{P}(\tensor{F})$ in terms of the deformation gradient $\tensor{F}$.
As in the linear case, they approach this problem from opposite ends of the lattice Boltzmann design space.
The scheme of~\cite{Mueller2025ExtendingElastodynamics} extends the moment-chain approach to nonlinear elastodynamics, whereas the scheme of~\cite{feng2026totallagrangian} follows the multi-population approach.
\Cref{tab:nonlinear_overview} summarises their key properties as originally published.
In the following, the scheme of~\cite{Mueller2025ExtendingElastodynamics} is referred to as \MU~and that of~\cite{feng2026totallagrangian} as \FE.

\begin{table}[htbp]
  \centering
  \small
  \caption{Properties of the moment-chain scheme \MU~\cite{Mueller2025ExtendingElastodynamics} and the multi-population scheme \FE~\cite{feng2026totallagrangian} for nonlinear elastodynamics, as originally published.}
  \label{tab:nonlinear_overview}
  \renewcommand{\arraystretch}{1.4}
  \begin{tabular}{@{}p{0.19\textwidth} p{0.37\textwidth} p{0.37\textwidth}@{}}
    \toprule
       & \textbf{\MU} & \textbf{\FE} \\
    \midrule
    \textbf{Predecessor} & \FA~(moment-chain \gls{lbm}) & \BO~(multi-population \gls{lbm}) \\
    \textbf{Target equation} & momentum balance in reference config.\ with $\tensor{P}(\tensor{H})$ & first-order hyperbolic system in $(\vect{v}, \tensor{F})$ \\
    \textbf{Kinematics} & finite strain, $\tensor{H}$ from \gls{fd} of $\vect{d}$ & finite strain, $\tensor{F}$ transported as state variable \\
    \textbf{Material law} & hyperelastic (\gls{svk}, \gls{nh}) & hyperelastic, arbitrary $\tensor{P}(\tensor{F})$ \\
    \textbf{Stress measure} & \gls{s1pk} $\tensor{P}$ & \gls{s1pk} $\tensor{P}$ \\
    \textbf{Lattice Boltzmann form} & moment chain in $(r, \vect{j}, \tensor{\Pi})$ & conservative form $\partial_t\vect{U} + \partial_\alpha \vect{\Phi}_\alpha = \vect{B}$, $\vect{U}\in\mathbb R^6$ \\
    \textbf{Nonlinearity enters via} & \gls{fd} source $\partial_\beta(P_{\alpha\beta}+\Pi_{\alpha\beta})$ & flux vectors $\vect{\Phi}_x, \vect{\Phi}_y$ \\
    \textbf{Populations} & scalar $f_q$ & vector-valued $\vect{f}_{i}\in\mathbb R^6$ \\
    \textbf{\glspl{fd}} & gradient, divergence, extrapolation & reconstruction of tangential components of $\tensor{F}$ at Neumann boundaries \\
    \textbf{Displacement} & trapezoidal integration of $\vect{j}$ & not required ($\tensor{F}$ is a state variable) \\
    \textbf{Material parameters} & $\nu \le 0.25$ by \gls{cfl} & arbitrary, \gls{cfl}-type condition \\
    \textbf{Dirichlet BC} & identical, 1st order & mixed (anti-)bounce-back,~\cref{eq:feng_dirichlet} \\
    \textbf{Neumann BC} & same rule, $\tensor{\Pi}^*$ via $\tensor{P}$ &  mixed (anti-)bounce-back, tangential $\boldsymbol{F}$ from interior, normal $\tensor{F}$ from traction (Newton), \cref{eq:feng_neumann} \\
    \textbf{Geometry} & straight, grid-aligned & straight, grid-aligned \\
    \bottomrule
  \end{tabular}
\end{table}

\subsection{Moment-Chain LBM by M\"uller et al.~(2025)}
\label{sec:Mueller2025}

The formulation of~\cite{Mueller2025ExtendingElastodynamics} is a direct descendant of the linear elastodynamic development of~\cite{Faust2024DirichletElastodynamics}:
the same scalar distribution function on a D2Q9 lattice, the same \gls{bgk} collision with $\tau = 0.55$, the same moment chain of zeroth, first and second order, and the same bounce-back-type boundary rules.
What changes is the physics that the moment chain is asked to reproduce.
Instead of the Navier--Cauchy equation, the target is the balance of linear momentum in the reference configuration with a hyperelastic material law $\tensor{P}(\tensor{H})$ for the \gls{s1pk}, so that both geometric nonlinearity (finite displacement gradients) and constitutive nonlinearity (\gls{svk} and \gls{nh} models) are admitted.
The lattice kinetics are left untouched.
They still reproduce only the part of the material law that is linear in the displacement gradient and corresponds to a Poisson solid.
Everything beyond that, i.e.\ the entire nonlinear remainder of $\tensor{P}$, is moved into the \gls{fd} source term of the momentum balance, which now reads $\nabla_{\vect{X}} \cdot (\tensor{P} + \tensor{\Pi})$ instead of $\frac{\mu-\lambda}{\rho_0}\, \nabla_{\vect{X}} \rho$.
This has two structural consequences that distinguish the nonlinear scheme from its linear predecessor.
First, the displacement field $\vect{d}$ must be carried explicitly, by time integration of the momentum density, because $\tensor{P}(\tensor{H})$ cannot be evaluated from the lattice moments alone.
Second, the admissible range of Poisson's ratio is now derived from a \gls{cfl} argument involving the boundary \gls{fd} stencils, rather than from the empirical growth of the source term.

With the displacement $\vect{d}$, the displacement gradient $\tensor{H}$ and the deformation gradient $\tensor{F}$ of~\cref{eq:def_F}, the balance of linear momentum~\cref{eq:momentum_balance} reads in index notation
\begin{equation}
  \partial_t j_\alpha = \partial_\beta P_{\alpha\beta} + \rho_0 b_\alpha,
  \qquad j_\alpha = \rho_0\, \partial_t d_\alpha,
  \label{eq:mueller_momentum}
\end{equation}
where all spatial derivatives are taken with respect to the material coordinates $\vect{X}$.
Since the mass balance in the reference configuration is trivial, $\partial_t \rho_0 = 0$, the authors additionally keep the linearised mass balance of the current configuration, $\partial_t \rho + \partial_\alpha j_\alpha = 0$, in mind as a template for the zeroth moment.
The material is hyperelastic, $\tensor{P} = \tensor{P}(\tensor{H})$, and both the \gls{svk} and the \gls{nh} model, \cref{eq:P_SVK,eq:P_NH}, are considered.
Both laws are nonlinear in $\tensor{H}$: geometrically through $\tensor{F}$ and the quadratic term of $\tensor{E}$, and, for the \gls{nh} model, constitutively through $\tensor{F}^{-T}$ and $J$.
The Lam\'e parameters $\lambda$ and $\mu$ retain their small-strain meaning, so that Poisson's ratio $\nu = \lambda / (2(\lambda + \mu))$ characterises the material as before.

Because all balance laws are written in material coordinates, the lattice represents the undeformed body~$\Omega_0$, the lattice nodes are material points, and no re-meshing, moving boundaries or convective terms arise, even for large displacements.

The moments are those of the linear scheme.
The first and second moments are again the momentum density $\vect{j}$ and the Poisson stress $\tensor{\Pi}$ of~\cref{eq:faust_poisson_stress}, which here carries the part of the stress that is linear in $\tensor{H}$ and is reproducible by the lattice, and the chain is closed by the equilibrium value $Q^{\mathrm{eq}}_{\alpha\beta\gamma}$ of the third-order moment of~\cref{eq:faust_moment_chain}.
The zeroth moment is
\begin{equation}
  r = -\rho_0\, \partial_\alpha d_\alpha,
  \label{eq:mueller_r}
\end{equation}
which carries the dilatational part of the displacement gradient and coincides with the density deviation $\delta\rho$ of~\cite{Faust2024DirichletElastodynamics}.\footnote{Eqs.~(11) and~(16) of~\cite{Mueller2025ExtendingElastodynamics} contain sign inconsistencies: the moment chain~(7) together with the source~(19) implies $\partial_t \vect{j} = \nabla_{\vect{X}} \cdot \tensor{P} + \rho_0 \vect{b}$, and the zeroth-order equation of~(7) with $S^{(0)} = 0$ requires $r = -\rho_0\, \partial_\alpha d_\alpha$. The consistent forms are used here.}
The resulting moment chain is
\begin{equation}
  \begin{aligned}
    \partial_t r + \partial_\alpha j_\alpha &= 0, \\
    \partial_t j_\alpha + \partial_\beta \Pi_{\alpha\beta}
      &= \rho_0 b_\alpha + \partial_\beta \left( P_{\alpha\beta}(\tensor{H})
         + \Pi_{\alpha\beta}(\tensor{H}) \right), \\
    \partial_t \Pi_{\alpha\beta} + \partial_\gamma Q^{\mathrm{eq}}_{\alpha\beta\gamma} &= 0.
  \end{aligned}
  \label{eq:mueller_moment_chain}
\end{equation}
The second line is the nonlinear momentum balance~\cref{eq:mueller_momentum} after adding $\partial_\beta \Pi_{\alpha\beta}$ on both sides: the lattice transports $\tensor{\Pi}$, and the discrepancy between the true stress $\tensor{P}$ and the lattice stress $-\tensor{\Pi}$ is compensated by the source term.

The essential difference to the linear scheme is the content of the source term,
\begin{equation}
  S_\alpha = \rho_0 b_\alpha
  + \partial_\beta \left( P_{\alpha\beta}(\tensor{H}) + \Pi_{\alpha\beta}(\tensor{H}) \right),
  \label{eq:mueller_source}
\end{equation}
which enters the collision step through the standard forcing $\psi_i = w_i\, c_{i\alpha} S_\alpha / c_s^2$ and the momentum density as $j_\alpha = \sum_i c_{i\alpha} \bar f_i + \frac{\dt}{2} S_\alpha$.
For a linear elastic material, $P_{\alpha\beta} + \Pi_{\alpha\beta} = (\lambda - \mu)\,\partial_\gamma d_\gamma\, \delta_{\alpha\beta} = -\frac{\lambda-\mu}{\rho_0}\, r\, \delta_{\alpha\beta}$, and~\cref{eq:mueller_source} reduces to $\rho_0 b_\alpha + \frac{\mu-\lambda}{\rho_0}\,\partial_\alpha r$, i.e.\ precisely the source~\cref{eq:faust_source} of~\cite{Faust2024DirichletElastodynamics}.
The nonlinear scheme is thus a strict generalisation: the linear scheme is recovered by inserting Hooke's law for $\tensor{P}$.
For a hyperelastic law, however, the source can no longer be expressed through the lattice moments.
Its evaluation requires the full displacement gradient $\tensor{H}$, which in turn requires the displacement field $\vect{d}$, a quantity that the linear scheme never had to compute.
Both the gradient $\tensor{H}$ and the divergence in~\cref{eq:mueller_source} are evaluated by \glspl{fd}, using second-order central stencils in the interior and first-order one-sided stencils at boundary nodes.
The source term therefore remains a non-local \gls{fd} correction outside the \gls{lbm} stability mechanism, as in the linear case, but its magnitude is now governed by the full deviation of $\tensor{P}(\tensor{H})$ from the Poisson-solid response rather than by $\lambda - \mu$ alone.

Since $\vect{d}$ is not a moment, it is obtained by trapezoidal integration of the velocity $\vect{v} = \vect{j}/\rho_0$,
\begin{equation}
  d_\alpha^{n+1} = d_\alpha^{n} + \frac{\dt}{2} \left( v_\alpha^{n+1} + v_\alpha^{n} \right).
  \label{eq:mueller_trapezoidal}
\end{equation}
This introduces a departure from the Crank--Nicolson structure of the \gls{lbm}.
Strictly, the source should enter the collision at time $t$ and the moment reconstruction at time $t + \dt$.
However, $\tensor{P}(\tensor{H}^{n+1})$ is not available before $\vect{d}^{n+1}$ is known, which itself requires $\vect{j}^{n+1}$.
The authors therefore evaluate $\vect{S}$ at time $t$ in both places.
The linear part contained in $\tensor{\Pi}$ is unaffected and still follows the second-order scheme, whereas the nonlinear part is lagged by one time step.
Formally, this lag introduces a local error of $\mathcal O(\dt^2)$ per step and hence a first-order global error in time.
It is the fifth error source removed in the extension (\cref{sec:Mueller2025_extension}).

The lattice speed is tied to the shear wave speed by $c = \sqrt{3}\, c_s$, identical to~\cref{eq:faust_lattice_speed}, and the \gls{bgk} relaxation time is adopted from~\cite{Escande2020,Faust2024DirichletElastodynamics}.
The restriction on the admissible material parameters is, however, derived differently.
The fastest physical signal, the dilatational wave with speed $c_d = \sqrt{(\lambda + 2\mu)/\rho_0}$, must not outrun the fastest numerical signal $c_{\max}$.
With second-order central \glspl{fd} in the interior, $c_{\max} = 2c$, and the condition $c_d \leq 2\sqrt3\, c_s$ would admit $\nu \leq 5/11$.
The first-order stencils at the boundary, however, reduce $c_{\max}$ to $c$, so that
\begin{equation}
  c_d \leq \sqrt{3}\, c_s \quad\Longleftrightarrow\quad \lambda + 2\mu \leq 3\mu \quad\Longleftrightarrow\quad \lambda \leq \mu \quad\Longleftrightarrow\quad \nu \leq \frac{1}{4}.
  \label{eq:mueller_cfl}
\end{equation}
The limiting case $\lambda = \mu$ is the Poisson solid of the linear scheme.
Where~\cite{Faust2024DirichletElastodynamics} observe empirically that instabilities grow with the distance of $\lambda$ from $\mu$, \cite{Mueller2025ExtendingElastodynamics} obtain $\lambda \leq \mu$ as a \gls{cfl} bound that originates in the low accuracy of the boundary treatment.
This interpretation identifies the boundary conditions, not the bulk kinetics, as the bottleneck for nearly incompressible materials.
The bound is one-sided: materials with $\lambda < \mu$, including $\nu = 0$ and auxetic behaviour ($\nu = -0.1$), are covered, whereas the incompressible limit $\nu \to 0.5$ remains out of reach.
In the benchmarks of~\cite{Mueller2025ExtendingElastodynamics}, $\nu = 0.3$ was run successfully despite slightly violating~\cref{eq:mueller_cfl}, which indicates that the bound is not sharp.

The boundary rules are taken over from~\cite{Faust2024DirichletElastodynamics} without change of structure, now applied in the reference configuration with straight, lattice-aligned boundaries at the half-way position.
The Dirichlet rule is identical to~\cref{eq:FAU_dirichlet}, and the Neumann rule is the counterpart of~\cref{eq:FAU_neumann} with the zeroth moment $r$ of~\cref{eq:mueller_r}, i.e.\ the density deviation $\delta\rho^N$, in place of $\rho^N$.
What changes is the conversion of the traction into boundary values of the lattice stress.
It follows from the same split as the source term,
\begin{equation}
  \Pi^N_{\alpha\beta}\, n_\beta = -T^N_\alpha
  + \left(P_{\alpha\beta} + \Pi_{\alpha\beta}\right) n_\beta,
  \label{eq:MUE_traction}
\end{equation}
where the correction $(\tensor{P} + \tensor{\Pi})\vect{n}$ replaces the linear term $(\lambda - \mu)\, \partial_\gamma d_\gamma\, \vect{n}$ of the linear scheme and is evaluated by extrapolating $\tensor{P}$ and $\tensor{\Pi}$ from the interior.
As in~\cite{Faust2024DirichletElastodynamics}, the equations are rotated into a boundary-aligned frame $(\vect{n}, \vect{s})$, the components $\Pi^N_{nn}$ and $\Pi^N_{ns}$ are set from~\cref{eq:MUE_traction}, and the remaining component $\Pi^N_{ss}$ together with $r^N$ is extrapolated to the boundary.
Both rules are first-order accurate.
The authors consequently also use first-order \gls{fd} stencils at boundary nodes, which is the origin of the \gls{cfl} restriction~\cref{eq:mueller_cfl}.
The second-order extension of the present work is derived in \cref{sec:Mueller2025_extension}.

In~\cite{Mueller2025ExtendingElastodynamics}, the scheme is compared with \texttt{FEniCSx}~\cite{Fenicsx2023} reference solutions for uniaxial tension, simple shear and a bending wave in a cantilever, for $-0.1 \le \nu \le 0.3$ and $\tau = 0.55$.
Refinement studies at $\nu = 0.2$ show second-order convergence of the mean and first-order convergence of the maximum displacement error, which the authors attribute to the second-order bulk scheme and the first-order boundary rules, respectively.
A variation of $\tau$ shows that $\tau \approx 0.55$ minimises the error growth, mirroring the damping dilemma of the linear scheme.

\subsection{Multi-Population LBM by Feng et al.~(2027)}
\label{sec:Feng}

The scheme of~\cite{feng2026totallagrangian} takes the opposite route to~\cite{Mueller2025ExtendingElastodynamics}.
It does not extend the scalar moment-chain formulation into the nonlinear regime by enlarging the \gls{fd} source term.
Instead, it builds on the multi-population formulation of~\cite{Boolakee2025LatticeConditions}: the governing equations are cast as a first-order hyperbolic system, each population is a vector with one scalar component per equation, and the material law enters the flux directly rather than through a correction term.

In the reference configuration, the balance of linear momentum and the compatibility condition~\cref{eq:def_v} between velocity and deformation gradient form a closed first-order system,
\begin{equation}
  \partial_t v_\alpha - \frac{1}{\rho_0}\, \partial_\beta P_{\alpha\beta}(\tensor{F}) = b_\alpha,
  \qquad
  \partial_t F_{\alpha\beta} - \partial_\beta v_\alpha = 0
  \quad\text{in } \Omega_0 \times (0,t_f).
  \label{eq:feng_system}
\end{equation}
The \gls{s1pk} $\tensor{P}(\tensor{F})$ is given by a hyperelastic law (see~\cref{sec:structural_mechanics}).
The second equation of~\cref{eq:feng_system} replaces the linearised strain evolution of~\cite{Boolakee2025LatticeConditions}.
Since $\tensor{F}$ is not symmetric, all four of its components have to be carried, so the state vector grows to $\vect{U} \in \mathbb{R}^6$.
In conservative form, $\partial_t \vect{U} + \partial_\beta \vect{\Phi}_\beta(\vect{U}) = \vect{B}$, the state, flux and source vectors read
\begin{equation}
  \vect{U} = \begin{bmatrix}
    v_x \\ v_y \\ F_{xx} \\ F_{xy} \\ F_{yx} \\ F_{yy}
  \end{bmatrix}, \quad
  \vect{\Phi}_x = \begin{bmatrix}
    -P_{xx}/\rho_0 \\ -P_{yx}/\rho_0 \\ -v_x \\ 0 \\ -v_y \\ 0
  \end{bmatrix}, \quad
  \vect{\Phi}_y = \begin{bmatrix}
    -P_{xy}/\rho_0 \\ -P_{yy}/\rho_0 \\ 0 \\ -v_x \\ 0 \\ -v_y
  \end{bmatrix}, \quad
  \vect{B} = \begin{bmatrix}
    b_x \\ b_y \\ 0 \\ 0 \\ 0 \\ 0
  \end{bmatrix}.
  \label{eq:local_nonlinear}
\end{equation}
The nonlinearity of the material law is confined to the flux vectors: $\tensor{P}$ is evaluated pointwise from the locally available $\tensor{F}$.
In contrast to the moment-chain scheme of~\cite{Mueller2025ExtendingElastodynamics}, no \gls{fd} gradient, no divergence of a stress field and no time integration of the displacement are therefore required.
The displacement is needed only for evaluation and, in the present work, is obtained as for \BO~by trapezoidal time integration of $\vect{v}$ in the collision step, which is also applied at $t = 0$ with the previous velocity $\vect{v}_0$, so that the stored displacement is initialised with $\vect{d}_0 - \dt\,\vect{v}_0$.

Following the multi-population construction of~\cite{Boolakee2025LatticeConditions}, the populations $\vect{f}_i \in \mathbb{R}^6$ are vector-valued and live on the same D2Q4 lattice with $\vect{c}_i = c\, \vect{e}_i$, with the equilibrium~\cref{eq:boolakee_feq}.
The collision is identical to~\cref{eq:boolakee_collision}, and the numerical solution is the zeroth moment of the populations, as in~\cref{eq:boolakee_zerothmoment}.
Since the deformation gradient fluctuates around $\tensor{I}$ rather than $\tensor{0}$, small deformations appear only as small perturbations of order-one values.
In practice, and in particular in single precision, the scheme should therefore be combined with the equilibrium shift of~\cite{Lehmann2022EquilibriumShift}, whose specific form for the present nonlinear multi-population formulation is given in~\cite{Kummerlaender2026automatedderivationlatticeboltzmann}.
Alternatively, the scheme can be formulated in terms of the displacement gradient $\tensor{H} = \tensor{F} - \tensor{I}$ instead of the deformation gradient $\tensor{F}$.
Since $\tensor{H}$ vanishes in the undeformed state, no shift is required, even in single precision.

The boundary notation of~\cref{sec:Boolakee2025} is used unchanged, with the wall at the half-way position $q_i = 1/2$.
Dirichlet conditions are imposed by a modified bounce-back rule of the same type as~\cref{eq:boolakee_bc_disc}, extended to the six-component state.
Each missing population is reconstructed from the post-collision population of the opposite direction by a component-wise reflection and a boundary source that injects $\vect{v}^D$ at the wall point,
\begin{equation}
  \vect{f}_{\bar\imath}(\vect{x}_{\mathrm b}, t + \dt)
  = \tensor{D}\, \vect{f}^{*}_i(\vect{x}_{\mathrm b}, t)
  + \vect{S}^D_{\bar\imath}(\vect{x}_{\mathrm w}, t + \tfrac{\dt}{2}),
  \label{eq:feng_dirichlet}
\end{equation}
with the reflection matrix and the boundary source
\begin{equation}
  \tensor{D} = \operatorname{diag}(-1,-1,1,1,1,1), \qquad
  \vect{S}^D_i = \begin{bmatrix}
    \frac{1}{2}\, v^D_x \\
    \frac{1}{2}\, v^D_y \\
    -e_{ix}\, v^D_x / c \\
    -e_{iy}\, v^D_x / c \\
    -e_{ix}\, v^D_y / c \\
    -e_{iy}\, v^D_y / c
  \end{bmatrix},
  \label{eq:feng_dirichlet_terms}
\end{equation}
where, as in~\cref{eq:boolakee_bc_disc}, the source is evaluated for the direction of the missing population.
The velocity components are treated by anti-bounce-back and the gradient components by bounce-back, and the velocity entries coincide with the $\frac{1}{2}\tensor{I}_2$ block of that rule.
The gradient entries of $\vect{S}^D_i$ are the directional projections $-e_{i\gamma}\, v^D_\alpha / c$ of the compatibility flux in~\cref{eq:local_nonlinear}.
They ensure that the velocity prescribed at the wall is consistent with the transported $\tensor{F}$.

Neumann conditions are imposed by the complementary rule, which carries the Neumann rule of~\cite{BoolakeeDiss2025} over to the nonlinear setting,
\begin{equation}
  \vect{f}_{\bar\imath}(\vect{x}_{\mathrm b}, t + \dt)
  = \tensor{N}\, \vect{f}^{*}_i(\vect{x}_{\mathrm b}, t)
  + \vect{S}^N(\vect{x}_{\mathrm w}, t + \tfrac{\dt}{2}),
  \label{eq:feng_neumann}
\end{equation}
with
\begin{equation}
  \tensor{N} = \operatorname{diag}(1,1,-1,-1,-1,-1), \qquad
  \vect{S}^N = \begin{bmatrix}
    T^N_x / (\rho_0 c) \\
    T^N_y / (\rho_0 c) \\
    \frac{1}{2}\, F^N_{xx} \\
    \frac{1}{2}\, F^N_{xy} \\
    \frac{1}{2}\, F^N_{yx} \\
    \frac{1}{2}\, F^N_{yy}
  \end{bmatrix}.
  \label{eq:feng_neumann_terms}
\end{equation}
In~\cref{eq:feng_neumann_terms}, the roles of the two blocks are exchanged with respect to \cref{eq:feng_dirichlet_terms}.
The velocity components are now reflected by plain bounce-back and receive the traction.
The gradient components are reflected by anti-bounce-back and supplemented by the wall value $\boldsymbol{F}^N$ of the deformation gradient, which is reconstructed in two steps.
First, the tangential components $\boldsymbol{F}^N\boldsymbol{s}$, i.e.\ the derivatives of the deformation along the wall, are reconstructed from the interior.
In all validation runs of this work, they are taken from the boundary node $\vect{x}_{\mathrm b}$ of~\cref{eq:feng_neumann}, i.e.\ the lattice node adjacent to the wall whose outgoing link $\vect{c}_i$ crosses it, as $\tensor{F}^N\vect{s} = \tensor{F}(\vect{x}_{\mathrm b})\vect{s}$, where $\tensor{F}(\vect{x}) = \tensor{I} + \tensor{H}(\vect{x})$ is the deformation gradient computed from the populations at node $\vect{x}$.
This is a constant extrapolation (variant A in \cref{sec:results_neumann_stability}).
A linear extrapolation from the first two interior nodes to the wall point,
\begin{equation}
  \tensor{F}^N\vect{s}
  = \tfrac{3}{2} \tensor{F}(\vect{x}_{\mathrm b}) \vect{s} - \tfrac{1}{2} \tensor{F}(\vect{x}_{\mathrm b} - \vect{c}_i \dt) \vect{s},
  \label{eq:FEN_extrap}
\end{equation}
where $\vect{x}_{\mathrm b} - \vect{c}_i \dt$ is the next fluid node along the same link, one lattice spacing further from the wall,
is formally more accurate but less stable (variant B in \cref{sec:results_neumann_stability,sec:results_neumann_sources}).
Second, the normal components $\boldsymbol{F}^N\boldsymbol{n}$ are determined such that the reconstructed tensor satisfies the traction condition,
\begin{equation}
  \boldsymbol{P}(\boldsymbol{F}^N)\,\boldsymbol{n} = \boldsymbol{T}^N,
  \label{eq:FEN_newton}
\end{equation}
which are two nonlinear equations for the two unknown components.
Following \cite{feng2026totallagrangian}, they are solved by Newton's method with the Jacobian $\rho_0 \mathcal{A}_{ik} = (\partial P_{iJ}/\partial F_{kL})\, n_J n_L$, where $\mathcal{A}$ denotes the acoustic tensor, while the tangential components remain fixed at their reconstructed values.
The iteration starts from the reconstructed tensor, i.e.\ the normal components are initialised by the same reconstruction as the tangential ones.
If this initial state is not finite or inverted ($\det \tensor{F} \le 0$), the iteration starts from $\tensor{F} = \tensor{I}$ instead.
Each Newton step is combined with a backtracking line search that halves the step length until $J^N = \det \tensor{F}^N > 0$ and the residual of~\cref{eq:FEN_newton} decreases.
The iteration terminates once both components of the residual of~\cref{eq:FEN_newton} are below $10^{-11}\max(|\vect{T}^N|, \lambda + 2\mu)$ in absolute value (double precision) or after at most $30$ iterations.
Whereas the traction $\vect{T}^N$ is evaluated at $t + \dt/2$, the reconstructed tangential components are taken at time level $t$ without a half-step shift.
On an axis-aligned wall, the outgoing link is parallel to the outward normal, $\vect{e}_i = \vect{n}$, so the projection of the momentum flux equals the scaled nominal traction, $e_{i\beta} P_{\alpha\beta}/\rho_0 = T^N_\alpha/\rho_0$.

\section{Numerical Results}
\label{sec:results}

All four schemes are implemented in the \texttt{OpenLB} framework~\cite{OpenLBPaper2021} and share the domain decomposition, the \gls{gpu} parallelisation and the driver for the \glspl{ms}, which ensures the same geometry, unit conversion, manufactured-solution data and error evaluation.
Initialisation and boundary treatment are scheme-specific and are part of each scheme as described below.
All simulations were run in double precision.
The schemes are compared in terms of the velocity $\vect{v}$, the displacement $\vect{d}$ and the Cauchy stress $\tensor{\sigma}$.
In simulations for validation the reference density $\rho_0 = 1\,\mathrm{kg} / \mathrm{m}^3$, Young's modulus $E = 2.4~\text{Pa}$ and Poisson's ratio $\nu = 0.20$  are used.
Under the plane strain this gives the Lam\'e parameters $\lambda = 2/3~\text{Pa}$ and $\mu = 1~\text{Pa}$.
The value $\nu = 0.2$ is chosen instead of $\nu = 0.25$ because $\lambda = \mu$ at $\nu = 0.25$, so that the \gls{fd} source terms~\cref{eq:faust_source,eq:mueller_source} would vanish identically for a linear elastic material.
The Poisson's ratio sweep in~\cref{sec:results_nu_sweep} and the Neumann boundary study in~\cref{sec:results_homogeneous} use a different set of Poisson's ratios, with Young's modulus and reference density unchanged.
All schemes are executed in lattice units, and the results are converted to physical units for evaluation.
All simulations use acoustic scaling, $\dt \propto \dx$.
For \FA~and \MU, the lattice speed is tied to the shear wave speed, $c = \dx/\dt = \sqrt{3}\,c_\mu$ (\cref{eq:faust_lattice_speed}).
For \BO~and \FE, $c$ is a free parameter subject to the \gls{cfl}-like condition~\cref{eq:boolakee_cfl}, and it is set through the \gls{cfl} number $C_{\mathrm{CFL}}$,
\begin{equation}
  c = \frac{\dx}{\dt} = \frac{2\,c_d}{C_{\mathrm{CFL}}}, \qquad
  c_d = \sqrt{c_K^2 + c_\mu^2} = \sqrt{\frac{\lambda + 2\mu}{\rho_0}}, \qquad
  C_{\mathrm{CFL}} = 0.4,
  \label{eq:c_MP}
\end{equation}
with the plane-strain wave speeds of \cref{app:material_conversion}.
The margin $C_{\mathrm{CFL}} < 1$ accounts for the increase of the tangent wave speeds under finite deformation (\cref{sec:results_mms}).
The schemes therefore use different time steps, and \cref{tab:time_steps} lists the resulting numbers of time steps.
All results are reported in physical time.
Where an instability grows by a fixed factor per time step, however, its onset is determined by the number of time steps, which is then stated as well.

All schemes are initialised from the manufactured initial fields $\vect{d}_0$ and $\vect{v}_0$ with a second-order initialisation.
For \FA~and \MU, the populations are set to the equilibrium plus its first-order non-equilibrium part,~\cref{eq:MUE2_init}.
For \BO~and \FE, they are set, following~\cite{Boolakee2025LatticeConditions}, to the equilibrium of the initial state minus half of its discrete material derivative along each lattice velocity, where the time derivatives are replaced by means of the governing equations.
The initial strain fluxes of \BO~and the initial deformation gradient of \FE~are computed from $\vect{d}_0$, and the spatial derivatives in both steps are evaluated with second-order central differences, which are replaced by second-order one-sided differences next to the walls.
\FE~is run with the equilibrium shift of~\cite{Lehmann2022EquilibriumShift}, i.e.\ its populations carry $\vect{v}$ and $\tensor{H} = \tensor{F} - \tensor{I}$ instead of $\vect{v}$ and $\tensor{F}$.

\begin{table}[htbp]
  \centering
  \caption{Number of time steps to reach $t = 0.4\,\mathrm{s}$ for $N$ lattice nodes per direction at $E = 2.4\,\mathrm{Pa}$, $\rho_0 = 1\,\mathrm{kg/m^3}$ and $\nu = 0.2$. The moment-chain schemes use $c = \sqrt{3}\,c_\mu$ and the multi-population schemes $c = 2c_d/C_{\mathrm{CFL}}$ with $C_{\mathrm{CFL}} = 0.4$.}
  \label{tab:time_steps}
  \begin{tabular}{lccccc}
    \toprule
             & \multicolumn{5}{c}{$N$} \\
    \cmidrule(lr){2-6}
    Schemes  & $32$  & $64$  & $128$ & $512$  & $1024$ \\
    \midrule
    \FA, \MU & $22$  & $44$  & $89$  & $355$  & $710$  \\
    \BO, \FE & $105$ & $209$ & $418$ & $1672$ & $3344$ \\
    \bottomrule
  \end{tabular}
\end{table}

The relaxation times of the individual studies are listed in \cref{tab:tau}.
All moment-chain results were obtained with the second-order extensions of \cref{sec:Faust2024_extension,sec:Mueller2025_extension}.
The convergence studies in \cref{sec:results_bulk,sec:results_boundary} validate second-order convergence and therefore use the dissipation-free limit $\tau = 0.5$ for all schemes and boundary configurations, since for $\tau > 0.5$ the numerical dissipation is a first-order error.
Instabilities are then not damped, and resolutions at which they become visible within $t = 0.4\,\mathrm{s}$ are excluded from the averaged orders of convergence by the criterion stated below~\cref{eq:errors_spatial}.
On the periodic domains of \cref{fig:stability-FA,fig:stability-MU} at $\nu = 0.2$, the error of the moment-chain schemes first exceeded ten times the maximum error of the corresponding run at $\nu = 0.25$ after $1.5$--$1.7 \cdot 10^3$ time steps for \FA~and $1.2$--$1.4 \cdot 10^3$ for \MU, for each $N = 128, \dots, 1024$.
The Poisson's ratio sweep in \cref{sec:results_nu_sweep} assesses whether the runs remain bounded rather than the order of convergence and therefore uses $\tau = 0.52$ for \MU~and \FE~with Neumann and mixed boundaries.

\begin{table}[htbp]
  \centering
  \caption{Relaxation times $\tau$ of the four schemes in the individual studies. The value $\tau = 0.5$ is the dissipation-free limit of all schemes.}
  \label{tab:tau}
  \begin{tabular}{lcccc}
    \toprule
    Study & \FA & \BO & \MU & \FE \\
    \midrule
    Convergence, all boundary types (\cref{sec:results_bulk,sec:results_boundary})
      & $0.5$ & $0.5$ & $0.5$ & $0.5$ \\
    Poisson's ratio, periodic, Dirichlet (\cref{sec:results_nu_sweep})
      & $0.5$ & $0.5$ & $0.5$ & $0.5$ \\
    Poisson's ratio, Neumann, mixed (\cref{sec:results_nu_sweep})
      & $0.5$ & $0.5$ & $0.52$ & $0.52$ \\
    Homogeneous test (\cref{sec:results_neumann_stability})
      & -- & -- & $0.5$-$1.25$ & $0.5$-$1.25$ \\
    Ablation (\cref{sec:results_neumann_sources})
      & -- & -- & $0.5$-$0.52$ & $0.5$-$0.52$ \\
    \bottomrule
  \end{tabular}
\end{table}

Following \cite{Boolakee2025LatticeConditions}, the relative space-time errors
\begin{equation}
  \mathcal{E}_2(\phi) =
  \frac{\Bigl(\dx^2 \dt \sum\limits_{(\boldsymbol{X},t)\in\mathbb{G}\times\mathbb{T}}
        \bigl|\phi^{\mathrm{LB}} - \phi^{\mathrm{ref}}\bigr|^2\Bigr)^{1/2}}
       {\Bigl(\dx^2 \dt \sum\limits_{(\boldsymbol{X},t)\in\mathbb{G}\times\mathbb{T}}
        \bigl|\phi^{\mathrm{ref}}\bigr|^2\Bigr)^{1/2}},
  \qquad
  \mathcal{E}_\infty(\phi) =
  \frac{\max\limits_{(\boldsymbol{X},t)\in\mathbb{G}\times\mathbb{T}}
        \bigl|\phi^{\mathrm{LB}} - \phi^{\mathrm{ref}}\bigr|_\infty}
       {\Bigl(\dx^2 \dt \sum\limits_{(\boldsymbol{X},t)\in\mathbb{G}\times\mathbb{T}}
        \bigl|\phi^{\mathrm{ref}}\bigr|^2\Bigr)^{1/2}},
  \label{eq:errors}
\end{equation}
are used for $\phi \in \{\boldsymbol{d}, \boldsymbol{v}, \boldsymbol{\sigma}\}$, where $\mathbb{G}$ is the set of lattice nodes, $\mathbb{T}$ the set of time levels in $(0, t_f]$ with $t_f = 0.4\,\mathrm{s}$, $|\cdot|$ the Euclidean norm and $|\cdot|_\infty$ the maximum norm.
For the stress, $|\cdot|$ is the Frobenius norm of the full $2\times 2$ tensor and $|\cdot|_\infty$ the maximum over all four tensor components.
In contrast to the three-component vectorisation $(\sigma_{xx}, \sigma_{xy}, \sigma_{yy})$ of~\cite{Boolakee2025LatticeConditions}, the off-diagonal component thus enters twice.
As in~\cite{Boolakee2025LatticeConditions}, the denominator of $\mathcal{E}_\infty$ is the space-time $L^2$ norm of the reference solution rather than its maximum, so that the values are comparable with those reported there.
The space-time errors~\cref{eq:errors} are used only for the convergence studies in \cref{sec:results_bulk,sec:results_boundary}.
The long-time simulations, the Poisson's ratio sweep and the Neumann studies in \cref{sec:results_nu_sweep,sec:results_neumann_stability,sec:results_neumann_sources} focus on error growth in time and are therefore evaluated with the relative spatial errors at a single time $t_n$,
\begin{equation}
  \mathcal{E}_2^{\Omega}(\phi, t_n) =
  \frac{\Bigl(\dx^2 \sum\limits_{\vect{X}\in\mathbb{G}}
        \bigl|\phi^{\mathrm{LB}}(\vect{X},t_n) - \phi^{\mathrm{ref}}(\vect{X},t_n)\bigr|^2\Bigr)^{1/2}}
       {\Bigl(\dx^2 \sum\limits_{\vect{X}\in\mathbb{G}}
        \bigl|\phi^{\mathrm{ref}}(\vect{X},t_n)\bigr|^2\Bigr)^{1/2}} ,
  \qquad
  \mathcal{E}_\infty^{\Omega}(\phi, t_n) =
  \frac{\max\limits_{\vect{X}\in\mathbb{G}}
        \bigl|\phi^{\mathrm{LB}}(\vect{X},t_n) - \phi^{\mathrm{ref}}(\vect{X},t_n)\bigr|_\infty}
       {\Bigl(\dx^2 \sum\limits_{\vect{X}\in\mathbb{G}}
        \bigl|\phi^{\mathrm{ref}}(\vect{X},t_n)\bigr|^2\Bigr)^{1/2}} .
  \label{eq:errors_spatial}
\end{equation}
Observed orders of convergence are computed pairwise between successive refinements with the grid spacing $h = \dx$.
The averaged \glspl{eoc} in \cref{tab:res_periodic_orders,tab:res_boundary_orders} are the mean of the pairwise \glspl{eoc} over the range of $N$ before the onset of an instability, since they measure the convergence order of the discretisation, whereas the error growth at higher resolutions is a separate stability issue.
The range ends at the last $N$ before the first refinement step at which a pairwise order of the velocity or displacement error drops below $1.8$, or a pairwise order of the stress error drops below one, in either norm.
These thresholds are supposed to distinguish the onset of an instability from the pre-asymptotic behaviour and the boundary-localised first-order stress error observed in bounded runs.
Averages over two refinement steps ($N \le 128$) are less certain than those over five.
The reference norm $\lVert \phi^{\mathrm{ref}}(t) \rVert_{L^2(\Omega_0)}$ of the \gls{ms} oscillates in time and drops to about a third of its maximum for the stress.
Failure is therefore judged with the error normalised by the peak reference norm,
\begin{equation}
  \hat{\mathcal{E}}_2^{\Omega}(\phi, t_n) =
  \mathcal{E}_2^{\Omega}(\phi, t_n)\,
  \frac{\lVert \phi^{\mathrm{ref}}(t_n) \rVert_{L^2(\Omega_0)}}
       {\max\limits_{t \in (0, 5\,\mathrm{s}]} \lVert \phi^{\mathrm{ref}}(t) \rVert_{L^2(\Omega_0)}} ,
  \label{eq:error_peak}
\end{equation}
with the reference norms evaluated from the closed-form solution.
A run is counted as failed once $\hat{\mathcal{E}}_2^{\Omega}$ of $\vect{d}$ or of the Cauchy stress $\tensor{\sigma}$ exceeds one or a value is not finite, and as bounded otherwise.
Bounded thus refers to the simulated time span of at most $5\,\mathrm{s}$ and does not imply stability.
Only the wall-variant study of \cref{sec:results_neumann_sources} instead counts a run as failed once the plain relative error $\mathcal{E}_2^{\Omega}$~\cref{eq:errors_spatial} of the velocity $\vect{v}$, without peak normalisation, exceeds one or a value is not finite.
The Poisson's ratio sweep uses its own criterion, given in \cref{sec:results_nu_sweep}.

\subsection{Manufactured solutions}
\label{sec:results_mms}
A single manufactured displacement field, adapted from~\cite{feng2026totallagrangian}, verifies both the linear and the hyperelastic schemes,
\begin{equation}
  \vect{d}(\vect{X}, t) = A
  \begin{bmatrix}
    \sin(k(X - 0.23t)) \, \cos(k(Y - 0.17t)) \, \sin(k(t - 0.11)) \\[4pt]
    \cos(k(X + 0.19t)) \, \sin(k(Y - 0.29t)) \, \sin(k(t + 0.07))
  \end{bmatrix},
  \qquad A = 10^{-3}, \quad k = 2\pi.
  \label{eq:ms_disp}
\end{equation}
The wave number $k = 2\pi$ permits both a fully periodic setting and a setting with prescribed boundaries on the same domain, which separates the bulk and boundary contributions to the error in~\cref{sec:results_bulk,sec:results_boundary}.

All remaining fields follow analytically from~\cref{eq:ms_disp} (\cref{app:mms}).
For the linear schemes, the Cauchy stress $\tensor{\sigma}_{\mathrm{lin}}$ follows from Hooke's law~\cref{eq:P_LE}, and the manufactured problem is closed by the body force
\begin{equation}
  \vect{b}_{\mathrm{lin}} = \partial_t \vect{v}
  - \frac{1}{\rho_0}\operatorname{Div}\tensor{\sigma}_{\mathrm{lin}}.
  \label{eq:ms_linear_force}
\end{equation}
For the hyperelastic schemes, $\tensor{F} = \tensor{I} + \tensor{H}$ enters the \gls{lnh} law~\cref{eq:P_LNH}.
For~\MU, which was originally formulated for the \gls{svk} and \gls{nh} models~\cite{Mueller2025ExtendingElastodynamics}, the \gls{lnh} law enters only through the nonlinear remainder $\tensor{P}^{\mathrm{nl}}$ of~\cref{eq:ext_nl_source}, so that the scheme itself is unchanged.
Since the hyperelastic balance of linear momentum is formulated in the reference configuration, the Lagrangian body force follows from the material divergence of the \gls{s1pk},
\begin{equation}
  \vect{b}_{\mathrm{hyp}} = \partial_t \vect{v}
  - \frac{1}{\rho_0}\operatorname{Div}\tensor{P}(\tensor{F}),
  \label{eq:ms_hyper_force}
\end{equation}
where $\operatorname{Div}$ denotes the divergence with respect to $\vect{X}$.
Both body forces are evaluated in closed form (\cref{app:mms}).
For the hyperelastic schemes, the reference Cauchy stress $\tensor{\sigma}_{\mathrm{hyp}} = J^{-1}\tensor{P}\tensor{F}^{\mathrm T}$ follows from the Piola transformation~\cref{eq:piola}.

In $\Omega_0 \times (0, 0.4\,\mathrm{s}]$, the \gls{ms} attains $\max \lVert \tensor{H} \rVert_F \approx 7.1 \cdot 10^{-3}$ and $0.990 \le J \le 1.010$, and in $\Omega_0 \times (0, 5\,\mathrm{s}]$ it attains $\max \lVert \tensor{H} \rVert_F \approx 7.5 \cdot 10^{-3}$.
The amplitude is limited by~\MU.
Its lattice speed is tied to the shear wave speed, $c = \sqrt{3}\,c_\mu$ (\cref{eq:faust_lattice_speed}), so that at $\nu = 0.2$ the dilatational wave speed already amounts to $0.94\,c$ and leaves almost no margin for the increase of the tangent wave speeds under finite strain (\cref{eq:mueller_cfl}).
The largest tangent wave speed of the \gls{ms}, obtained from the acoustic tensor $\mathcal{A}_{ik} = \rho_0^{-1} (\partial P_{iJ}/\partial F_{kL})\, n_J n_L$ of the \gls{lnh} law for unit propagation directions $\vect{n}$, is $1.005\,c_d$ for $A = 10^{-3}$ but $2.1\,c_d$ for $A = 0.085$.
The common amplitude $A = 10^{-3}$ thus allows a unified comparison of all four schemes across all boundary conditions, but the contribution of the nonlinear terms relative to the linear part of the stress is only of the order of $\lVert \tensor{H} \rVert$.
The nonlinear schemes \MU~and \FE~are therefore tested effectively in the linear, small-strain regime.
All statements on \MU~and \FE~in this work refer to this regime.

\subsection{Bulk verification on periodic domains}
\label{sec:results_bulk}

\begin{figure}[tbp]
  \centering
    {\small \( E = 2.4\,\mathrm{Pa},\ \rho_0 = 1,\ \nu = 0.2 \)}\par\medskip
  \subfloat[\FA]{
    \includegraphics{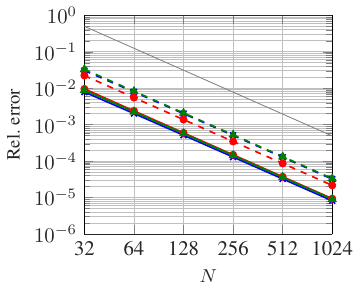}
  }
  \subfloat[\BO]{
    \includegraphics{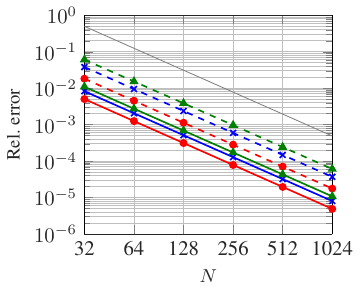}
  }
  \qquad
  \subfloat[\MU]{
    \includegraphics{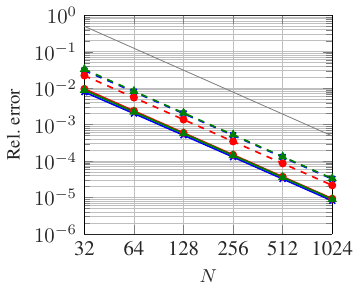}
  }
  \subfloat[\FE]{
    \includegraphics{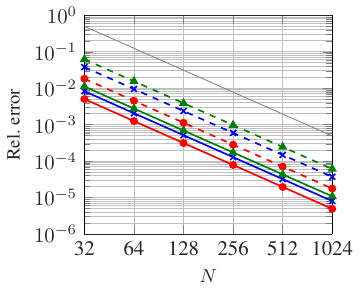}
  }
  \qquad
  \medskip
  \includegraphics{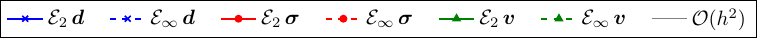}
  \caption{Convergence of the space-time errors over $(0, 0.4\,\mathrm{s}]$ on periodic domains for the linear (\FA, \BO) and nonlinear (\MU, \FE) manufactured solution, with second-order reference slopes.}
  \label{fig:res_bulk_mms}
\end{figure}

Periodic domains remove all boundary effects and isolate the bulk operator of each scheme.
\Cref{fig:res_bulk_mms} shows the convergence on periodic domains, and \cref{tab:res_periodic_orders} lists the averaged orders.
All four schemes converged with second order in all fields and in both norms for $N \le 1024$ and $t \le 0.4\,\mathrm{s}$, and no instability became visible within this range.
For \FA~and \MU, this confirms the second-order consistency of the modified bulk schemes at $\tau = 0.5$, and their second-order convergence was observed before the bulk instability discussed below set in.
Slightly lower pairwise orders occurred only on the coarsest refinement step.
For all schemes, the $\mathcal E_2$ and $\mathcal E_\infty$ curves ran parallel, so that no localised error component converged at a lower rate.

Second-order consistency of the extended moment-chain schemes does not, however, imply their stability.
When the periodic simulations of \FA~were continued up to $t = 1.2\,\mathrm{s}$, the velocity error still converged with second order up to $N = 512$ but diverged at $N = 1024$, whereas it converged over the entire range of resolutions for $\nu = 0.25$.
At $\nu = 0.25$, the Lam\'e parameters coincide and the source term $(\mu - \lambda)/\rho_0 \, \nabla \rho$ vanishes.
The divergence is therefore attributed to the explicit coupling of the \gls{fd} gradient in this source term to the collision step, which provides no numerical dissipation at $\tau = 0.5$.
The von Neumann analysis of the linearised bulk scheme in \cref{app:vonNeumann} supports this mechanism.
According to the amplification factors in \cref{tab:vonNeumann}, the scheme is linearly stable at $\tau = 0.5$ only for $\nu = 0.25$.

\Cref{fig:stability-FA,fig:stability-MU} show long-time simulations of both moment-chain schemes over up to $4000$ time steps, which confirmed this behaviour.
For $\nu = 0.25$, the error did not diverge, and its slow drift on the coarser grids decreased under refinement.
For $\nu = 0.20$, both schemes diverged at every resolution after an almost resolution-independent number of time steps.
\Cref{tab:time_steps} lists the number of time steps needed to reach $t = 0.4\,\mathrm{s}$.
This onset is consistent with growth of the unstable mode from round-off, since the amplification factor of \cref{tab:vonNeumann} raises a perturbation by about $15$ orders of magnitude within $1.5 \cdot 10^3$ time steps.
Since the time step scales with the grid spacing, the onset moves to earlier physical times under refinement, which explains why only the run with $N = 1024$ diverged before $t = 1.2\,\mathrm{s}$.
All results in \cref{tab:res_periodic_orders} were obtained well before this onset.
A likely cause is a larger perturbation seed from the nonlinear terms, which was not analysed further.
Within the considered time span, no comparable behaviour was observed for \BO~and \FE.
Increasing the relaxation time is no remedy, since it stabilises the bulk only in a narrow range of Poisson's ratios (\cref{app:vonNeumann}).
Apart from the instability, any order reduction in the following sections is attributed to the treatment of the boundaries.

\begin{table}[btp]
  \centering
  \caption{Observed orders of convergence of $\mathcal{E}_2$ and $\mathcal{E}_\infty$ on periodic domains over $(0, 0.4\,\mathrm{s}]$ at $\tau = 0.5$ and $\nu = 0.2$, averaged over $N = 32, \dots, 1024$.}
  \label{tab:res_periodic_orders}
  \begin{tabular}{@{}ll cccccc@{}}
    \toprule
    \multirow{2}{*}{Regime} & \multirow{2}{*}{Scheme} & \multicolumn{2}{c}{Velocity} & \multicolumn{2}{c}{Displacement} & \multicolumn{2}{c}{Stress} \\
    \cmidrule(lr){3-4} \cmidrule(lr){5-6} \cmidrule(l){7-8}
    & & $\mathcal E_2$ & $\mathcal E_\infty$ & $\mathcal E_2$ & $\mathcal E_\infty$ & $\mathcal E_2$ & $\mathcal E_\infty$ \\
    \midrule
    \multirow{2}{*}{Linear elastic}
      & \FA & 1.99 & 1.99 & 1.98 & 1.98 & 2.00 & 2.00 \\
      & \BO & 2.00 & 1.99 & 2.00 & 2.00 & 2.00 & 2.00 \\
    \midrule
    \multirow{2}{*}{Hyperelastic}
      & \MU & 1.99 & 1.99 & 1.98 & 1.98 & 2.00 & 2.00 \\
      & \FE & 2.00 & 2.00 & 2.00 & 2.00 & 2.00 & 2.00 \\
    \bottomrule
  \end{tabular}
\end{table}

\subsection{Isolation of the boundary error}
\label{sec:results_boundary}

Apart from the bulk instability of the moment-chain schemes, the difference between the orders in~\cref{tab:res_boundary_orders} and the periodic orders in~\cref{tab:res_periodic_orders} is, by construction, the boundary error.
This partly answers the question left open in~\cite{Faust2024DirichletElastodynamics}, where instabilities at Neumann corners could not be separated from the bulk scheme.
Boundaries excited the bulk instability of the moment-chain schemes earlier than periodic domains, depending on the type of boundary condition.
With Dirichlet boundaries, it became visible for \FA~within $t = 0.4\,\mathrm{s}$ at $N = 1024$, mainly in the maximum velocity error, whereas the displacement still converged with second order and the stress errors showed no comparable jump.
For \MU, the mode was also visible at $N = 1024$ and reduced the order of the maximum velocity error less strongly.
Under Neumann and mixed conditions, \FA~was affected from $N = 512$ on and dominated by the instability at $N = 1024$, whereas the maximum velocity and stress errors of \MU~increased again from $N = 256$ on and its simulations diverged before $t = 0.4\,\mathrm{s}$ from $N = 512$ on.
The instabilities set in at the same resolutions in both, the first- and second-order variants and are thus not introduced by the extension.
\FE~exhibited no bulk instability, but under Neumann and mixed conditions the order of the maximum velocity error was reduced from $N = 256$ on and became visible in the global errors from $N = 512$ on.
The boundary treatment therefore determines how strongly an unstable mode is excited and hence when it becomes visible.
The averaged \glspl{eoc} in \cref{tab:res_boundary_orders} are restricted accordingly by the criterion of \cref{sec:results}, and the resulting ranges are stated in the table.
Up to the end of each range, the errors decreased at the reported rates.

\begin{figure}[tbp]
  \centering
    {\small \( E = 2.4\,\mathrm{Pa},\ \rho_0 = 1 \,\mathrm{kg / m^3},\ \nu = 0.2 \)}\par\medskip
  \subfloat[\FA]{
    \includegraphics{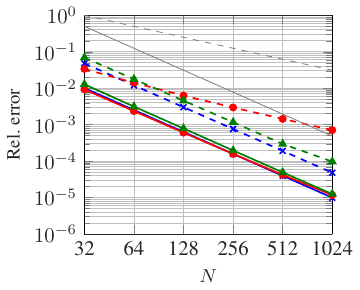}
  }
  \subfloat[\BO]{
    \includegraphics{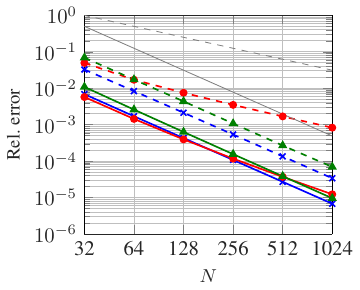}
  }
  \qquad
  \subfloat[\MU]{
    \includegraphics{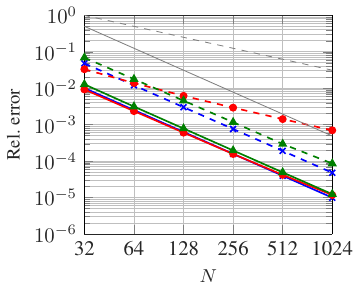}
  }
  \subfloat[\FE]{
    \includegraphics{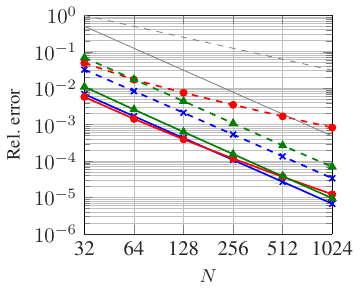}
  }
  \qquad
  \medskip
  \includegraphics{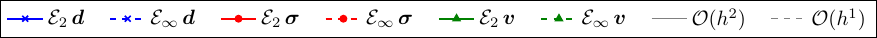}
  \caption{Convergence of the space-time errors over $(0, 0.4\,\mathrm{s}]$ with Dirichlet conditions on the whole boundary for the linear (\FA, \BO) and nonlinear (\MU, \FE) manufactured solution at $\nu = 0.2$, $E = 2.4\,\mathrm{Pa}$ and $\tau = 0.5$, with first- and second-order reference slopes.}
  \label{fig:res_dirichlet_boundary}
\end{figure}

\Cref{fig:res_dirichlet_boundary} shows the convergence with Dirichlet conditions on the whole boundary.
For \FA~and \BO, displacement and velocity converged with second order in both norms.
The $\mathcal E_2$ stress error converged more slowly, in particular for \BO, with pairwise \glspl{eoc} that decreased under refinement, and the maximum stress error converged with an order that approached one, already reduced on the coarsest refinement step.
A first-order error confined to a boundary layer whose width scales with $h$ contributes only $\mathcal O(h^{3/2})$ to the $L^2$ norm and therefore lowers the $\mathcal E_2$ order only gradually.
Both observations point to a stress error localised near the boundary, as also reported in~\cite{Boolakee2025LatticeConditions}.
At equal resolution, \BO~attained smaller errors than \FA~in the displacement and in the $\mathcal E_2$ velocity error, whereas the maximum stress error of \FA~was smaller at all resolutions.
From $N = 128$ on, the maximum stress error was the largest error of both schemes.

\MU~and \FE~behaved similarly.
Displacement and velocity converged with approximately second order in both norms, and the maximum stress error approached first order on the finest grids.
The pairwise $\mathcal E_2$ stress \glspl{eoc} of \MU~remained close to two, almost exactly as those of \FA, whereas those of \FE~decreased under refinement as those of \BO.
For \FE, the boundary-layer contribution thus dominated the $L^2$ stress error on the finer grids, whereas for \FA~and \MU~the bulk error dominated over most of the range.
From $N = 128$ on, the maximum stress error was again the largest error and exceeded the $\mathcal E_2$ displacement error by about two orders of magnitude at $N = 1024$.
Since its averaged \glspl{eoc} lie in the same range for all four schemes, the boundary-localised first-order stress error is a property of the boundary treatment of both types of schemes.

\begin{figure}[tbp]
  \centering
    {\small \( E = 2.4\,\mathrm{Pa},\ \rho_0 = 1,\ \nu = 0.2 \)}\par\medskip
  \subfloat[\FA]{
    \includegraphics{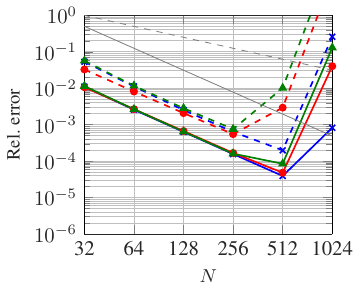}
  }
  \subfloat[\BO]{
    \includegraphics{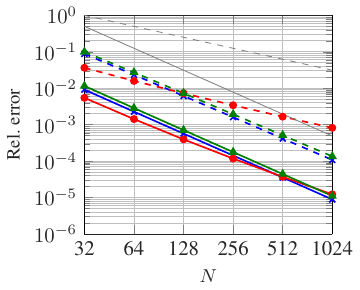}
  }
  \qquad
  \subfloat[\MU]{
    \includegraphics{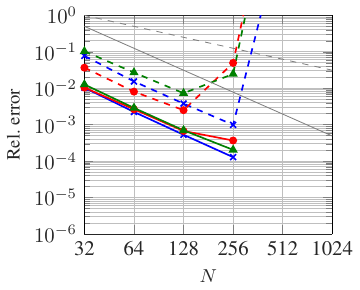}
  }
  \subfloat[\FE]{
    \includegraphics{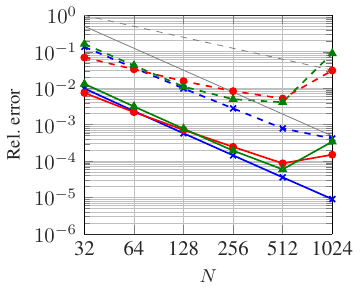}
  }  
  \qquad
  \medskip
  \includegraphics{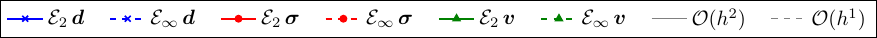}
  \caption{Convergence of the space-time errors over $(0, 0.4\,\mathrm{s}]$ with Neumann conditions on the whole boundary, with first- and second-order reference slopes. The instability dominated the errors of \FA~at $N = 1024$, and \MU~diverged from $N = 512$ on, so that their maximum errors there lie outside the axis range and non-finite errors are omitted. For \FE, the instability of the Neumann wall reduces the order of the maximum velocity error from $N = 256$ on and becomes visible in the global errors from $N = 512$ on.}
  \label{fig:res_neumann_boundary}
\end{figure}

\Cref{fig:res_neumann_boundary} shows the convergence with Neumann conditions on the whole boundary.
Relative to the Dirichlet case, prescribing tractions changed the $\mathcal E_2$ errors of \FA~and \BO~only moderately, but increased the maximum velocity and displacement errors of \BO~by factors of up to about two and three, respectively.
In the $\mathcal E_2$ norm, both schemes converged with second order in velocity and displacement, \FA~also in the stress, whereas the pairwise stress \glspl{eoc} of \BO~again decreased slowly.
The maximum stress error of \FA~converged with nearly second order, so that the reduction observed under Dirichlet conditions does not occur when the stress is prescribed at the boundary instead of reconstructed from one-sided gradients.
For \BO, the reduction persisted with a similar averaged order and can therefore not be attributed to the stress reconstruction at Dirichlet boundaries alone.
In \cite{BoolakeeDiss2025}, it is attributed to the corner nodes.
Prescribing tractions thus did not degrade the discretisation accuracy of \FA, but its bulk instability became visible from $N = 512$ instead of $N = 1024$ on.

In contrast to the original study~\cite{feng2026totallagrangian}, which considered a final time of $0.05\,\mathrm{s}$, all cases here run up to $0.4\,\mathrm{s}$.
Over this longer time span, an instability originating at the Neumann boundary has enough time to grow until the scheme diverges.
It affects both nonlinear schemes and is analysed in~\cref{sec:results_neumann_stability,sec:results_neumann_sources}.
As for the linear schemes, \MU~and \FE~were run at $\tau = 0.5$, so that this instability is not damped and limits the range of resolutions over which the orders are averaged.

For \FE, velocity and displacement converged with approximately second order in both norms up to $N = 128$.
The stress showed the boundary-layer signature of the Dirichlet case, with decreasing pairwise $\mathcal E_2$ orders and a first-order maximum error.
\FE~thus behaved like \BO, with slightly lower averaged orders of the stress and of the maximum displacement error.
Relative to the Dirichlet case, its $\mathcal E_2$ stress error increased by up to a factor of about two and its maximum displacement and velocity errors by factors of up to about five.
Between $N = 128$ and $256$, the pairwise order of the maximum velocity error dropped to about one, which marks a local onset of the instability and ends the averaging range.
At $N = 512$, the instability became visible in the global velocity and stress errors, and at $N = 1024$ these errors increased again, whereas the $\mathcal E_2$ displacement error still decreased with nearly second order.
As for \FA~under Dirichlet conditions, this indicates an unstable mode that oscillates rapidly in time.

For \MU, all fields except the maximum stress converged with approximately second order in both norms up to $N = 128$.
At $N = 256$, the maximum velocity and stress errors increased again, and from $N = 512$ on, the simulations diverged before $t = 0.4\,\mathrm{s}$.
The pairwise order of the maximum stress error decreased between the two refinement steps of the averaging range, so that its averaged order in \cref{tab:res_boundary_orders} includes this reduction.
Whether it is an early, local effect of the instability or a boundary-localised stress error as under Dirichlet conditions cannot be decided from these results.
Likewise, the boundary instability of \MU~is superimposed on its bulk instability, and the two contributions cannot be separated here.
However, the instability became visible one refinement step earlier than for \FA~under Neumann conditions and two refinement steps earlier than for \MU~under Dirichlet conditions, so that the Neumann boundary treatment of \MU~is a likely contributor (\cref{sec:results_neumann_sources}).

The nonlinear schemes used different reconstructions of the Neumann wall data in the validation runs.
\FE~used a constant extrapolation of the tangential components of $\tensor{F}$, and \MU~used a linear extrapolation of its wall quantities.
This difference likely contributes to the lower Neumann orders of \FE~compared with \MU.

\begin{figure}[btp]
  \centering
    {\small \( E = 2.4\,\mathrm{Pa},\ \rho_0 = 1,\ \nu = 0.2 \)}\par\medskip
  \subfloat[\FA]{
    \includegraphics{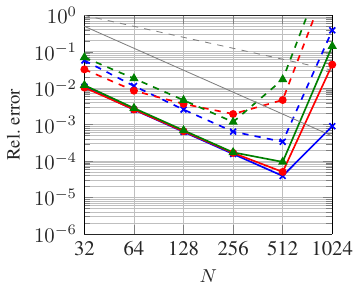}
  }
  \subfloat[\BO]{
    \includegraphics{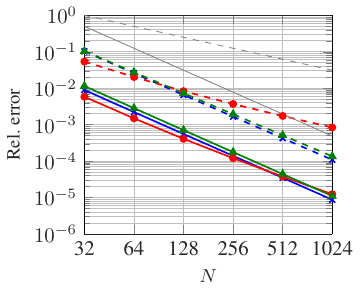}
  }
  \qquad
  \subfloat[\MU]{
    \includegraphics{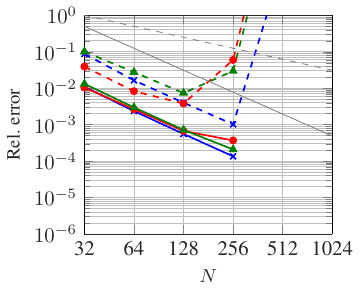}
  }
  \subfloat[\FE]{
    \includegraphics{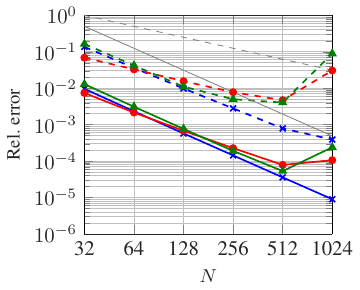}
  }  
  \qquad
  \medskip
  \includegraphics{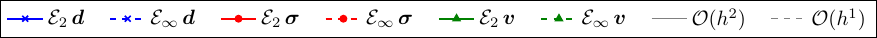}
  \caption{Convergence of the space-time errors over $(0, 0.4\,\mathrm{s}]$ with a Dirichlet condition on the bottom edge and Neumann conditions on the other edges, with first- and second-order reference slopes. The instability dominated the errors of \FA~at $N = 1024$, and \MU~diverged from $N = 512$ on, so that their maximum errors there lie outside the axis range and non-finite errors are omitted. For \FE, the instability of the Neumann wall reduces the order of the maximum velocity error from $N = 256$ on and becomes visible in the global errors from $N = 512$ on.}
  \label{fig:res_mixed_boundary}
\end{figure}

\Cref{fig:res_mixed_boundary} shows the convergence with a Dirichlet condition on the bottom edge and Neumann conditions on the remaining three edges of the unit square.
\FA~combined features of both pure configurations.
All fields converged with second order except the maximum stress error, whose pairwise order dropped towards one from $N = 64$ on and below one between $N = 128$ and $256$, whereas it converged with nearly second order under pure Neumann conditions.
The averaging range therefore ends at $N = 128$, one refinement step earlier than under Neumann conditions, and from $N = 512$ on the instability became visible as under Neumann conditions.
The Dirichlet part of the boundary thus suffices to reintroduce the boundary-localised reduction of the maximum stress order, and the averaged order of the mixed case lies between those of the pure cases.
\BO~behaved as under Neumann conditions, so that its convergence orders and its stability did not depend on the type and combination of the tested boundary conditions.

\MU~and \FE~behaved as in the pure Neumann case, including the onset of the instability at the same resolutions.
For \MU, the averaged maximum stress order was lower than in the pure Neumann case.
The Dirichlet edge contributes to this reduction, since \MU~shows a comparable reduction under pure Dirichlet conditions.

With respect to stability, the mixed configuration thus behaved like the more restrictive of the two pure cases, i.e.\ like the Neumann case for \FA, \MU~and \FE, whereas neither boundary type affected the stability of \BO.
In the tested mixed layout, with Neumann conditions on three of the four edges, the instability of \FA, \MU~and \FE~set in at the same resolution as on the pure Neumann domain.

\begin{table}[htbp]
  \centering
  \caption{Observed orders of convergence of $\mathcal E_2$ and $\mathcal E_\infty$ for Dirichlet, Neumann and mixed boundary conditions over $(0, 0.4\,\mathrm{s}]$ at $\tau = 0.5$ and $\nu = 0.2$.
    The convergence order is measured before the onset of the instability, which is a separate stability issue.
    Each entry is averaged up to the last $N$ before a pairwise order of the velocity or displacement error drops below $1.8$, or that of the stress error below one (\cref{sec:results}).
    Italic entries are averaged over $N = 32,\dots,512$ (Dirichlet rows of \FA~and \MU), $N = 32,\dots,256$ (rows marked with $\dagger$) and $N = 32,\dots,128$ (rows marked with $\ddagger$), all other entries over $N = 32,\dots,1024$.
    Averages over two refinement steps ($\ddagger$) are less certain.}
  \label{tab:res_boundary_orders}
  \begin{tabular}{@{}lll cccccc@{}}
    \toprule
    \multirow{2}{*}{Regime} & \multirow{2}{*}{Scheme} & \multirow{2}{*}{BC} & \multicolumn{2}{c}{Velocity} & \multicolumn{2}{c}{Displacement} & \multicolumn{2}{c}{Stress} \\
    \cmidrule(lr){4-5} \cmidrule(lr){6-7} \cmidrule(l){8-9}
    & & & $\mathcal E_2$ & $\mathcal E_\infty$ & $\mathcal E_2$ & $\mathcal E_\infty$ & $\mathcal E_2$ & $\mathcal E_\infty$ \\
    \midrule
    \multirow{6}{*}{Linear elastic}
      & \multirow{3}{*}{\FA}
        & Dirichlet          & \textit{2.01} & \textit{1.97} & \textit{2.00} & \textit{1.99} & \textit{1.95} & \textit{1.14} \\
      & & Neumann$^\dagger$  & \textit{2.05} & \textit{2.08} & \textit{2.05} & \textit{2.13} & \textit{2.00} & \textit{1.97} \\
      & & mixed$^\ddagger$   & \textit{2.06} & \textit{1.95} & \textit{2.06} & \textit{2.24} & \textit{1.99} & \textit{1.57} \\
      \cmidrule(l){2-9}
      & \multirow{3}{*}{\BO}
        & Dirichlet & 2.03 & 1.99 & 2.00 & 1.98 & 1.77 & 1.18 \\
      & & Neumann   & 2.01 & 1.91 & 2.00 & 1.93 & 1.76 & 1.09 \\
      & & mixed     & 2.01 & 1.92 & 2.00 & 1.98 & 1.78 & 1.20 \\
    \midrule
    \multirow{6}{*}{Hyperelastic}
      & \multirow{3}{*}{\MU}
        & Dirichlet & \textit{2.01} & \textit{1.97} & \textit{2.00} & \textit{1.99} & \textit{1.95} & \textit{1.14} \\
      & & Neumann$^\ddagger$ & \textit{2.09} & \textit{1.91} & \textit{2.14} & \textit{2.17} & \textit{1.98} & \textit{1.94} \\
      & & mixed$^\ddagger$   & \textit{2.10} & \textit{1.89} & \textit{2.15} & \textit{2.22} & \textit{1.98} & \textit{1.68} \\
      \cmidrule(l){2-9}
      & \multirow{3}{*}{\FE}
        & Dirichlet & 2.03 & 1.99 & 2.00 & 1.98 & 1.78 & 1.18 \\
      & & Neumann$^\ddagger$ & \textit{2.04} & \textit{1.94} & \textit{2.04} & \textit{1.89} & \textit{1.69} & \textit{1.08} \\
      & & mixed$^\ddagger$   & \textit{2.04} & \textit{1.95} & \textit{2.03} & \textit{1.89} & \textit{1.72} & \textit{1.07} \\
    \bottomrule
  \end{tabular}
\end{table}

\subsection{Dependence on Poisson's ratio}
\label{sec:results_nu_sweep}

Under the plane strain assumption, Young's modulus and the density only set the magnitude of the wave speeds and hence, for a given lattice spacing, the time step.
Poisson's ratio alone fixes the ratio
\begin{equation}
    \frac{c_\mu}{c_d} = \sqrt{\frac{1-2\nu}{2(1-\nu)}}
    \label{eq:wave_ratio}
\end{equation}
that the lattice has to resolve, and \cref{eq:wave_ratio} tends to zero as $\nu$ approaches the incompressible limit, where $\lambda/\mu = 2\nu/(1-2\nu)$ grows without bound.
The range of $\nu$ over which a scheme remains bounded is therefore a relevant measure of its applicability.

\begin{figure}[htbp]
  \centering
  \includegraphics{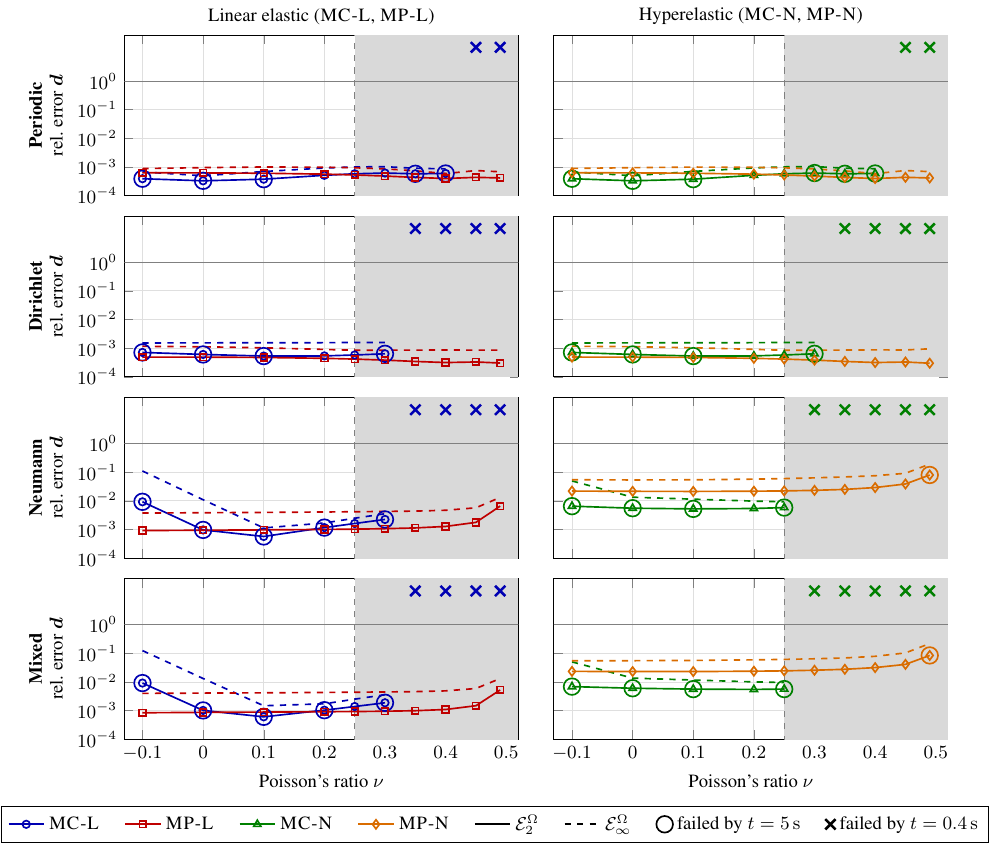}

  \caption{Relative displacement errors $\mathcal E_2^{\Omega}$ (solid) and $\mathcal E_\infty^{\Omega}$ (dashed) at $t = 0.4\,\mathrm{s}$ over Poisson's ratio at $\dx = 1/128$ for periodic, Dirichlet, Neumann and mixed boundaries (top to bottom), with the linear (left) and nonlinear (right) schemes. Circles mark runs that failed by $t = 5\,\mathrm{s}$ and crosses runs that failed by $t = 0.4\,\mathrm{s}$, i.e.\ whose $\mathcal E_2^{\Omega}$ of $\vect{d}$ or $\tensor{\sigma}$ exceeded one or was not finite. The dashed vertical line marks $\nu = 0.25$, where the source term of the moment-chain schemes vanishes, and the shaded region violates the bound~\cref{eq:mueller_cfl}.}
  \label{fig:res_nu_sweep_u}
\end{figure}
\begin{figure}[htbp]
  \centering
  \includegraphics{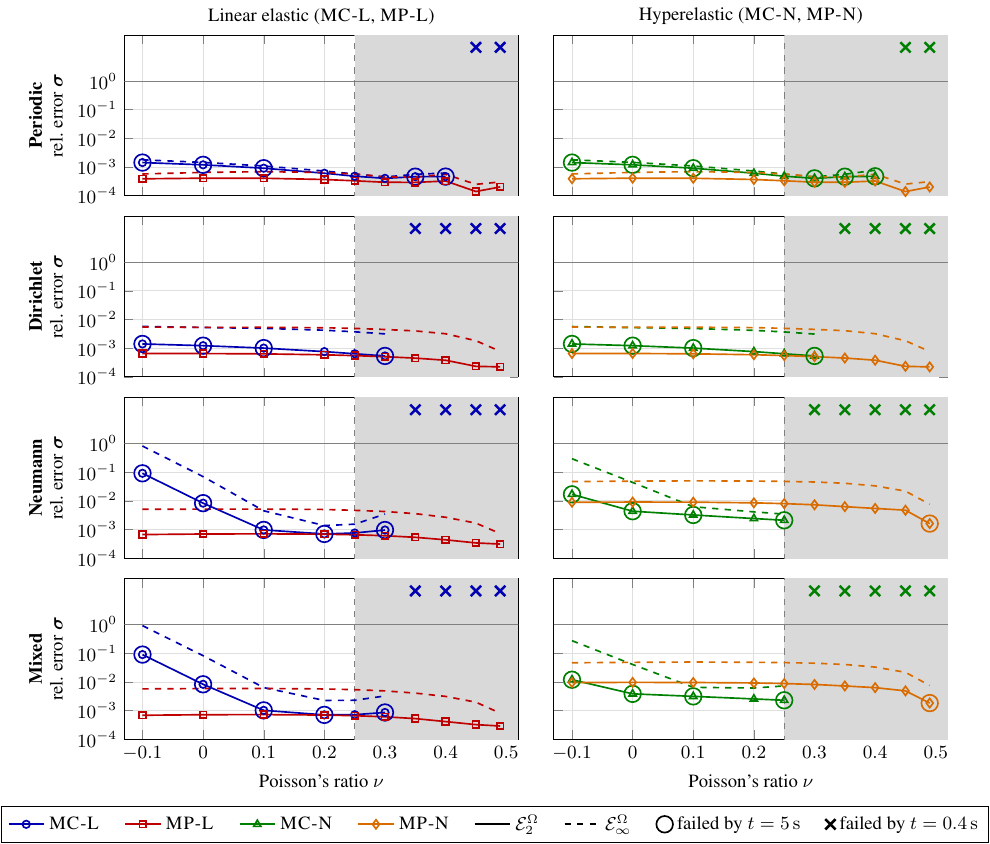}

  \caption{Relative Cauchy stress errors $\mathcal E_2^{\Omega}$ (solid) and $\mathcal E_\infty^{\Omega}$ (dashed) at $t = 0.4\,\mathrm{s}$ over Poisson's ratio at $\dx = 1/128$ for periodic, Dirichlet, Neumann and mixed boundaries (top to bottom), with the linear (left) and nonlinear (right) schemes. Circles mark runs that failed by $t = 5\,\mathrm{s}$ and crosses runs that failed by $t = 0.4\,\mathrm{s}$, i.e.\ whose $\mathcal E_2^{\Omega}$ of $\vect{d}$ or $\tensor{\sigma}$ exceeded one or was not finite. The dashed vertical line marks $\nu = 0.25$, where the source term of the moment-chain schemes vanishes, and the shaded region violates the bound~\cref{eq:mueller_cfl}}
  \label{fig:res_nu_sweep_s}
\end{figure}
\Cref{fig:res_nu_sweep_u,fig:res_nu_sweep_s} show the relative spatial errors~\cref{eq:errors_spatial} of $\vect{d}$ and $\tensor{\sigma}$ at $t = 0.4\,\mathrm{s}$ over Poisson's ratio at fixed lattice spacing for all four boundary configurations, and \cref{tab:res_nu_errors} lists them for $\nu = 0.25$ and $0.49$.
To assess long-term behaviour, every run that had not failed by $t = 0.4\,\mathrm{s}$ was repeated up to $t = 5\,\mathrm{s}$ at $N = 128$, and the Poisson's ratios for which it remained bounded are summarised in \cref{tab:res_nu_stability}.
A run failed by $t = 0.4\,\mathrm{s}$ (crosses) or by $t = 5\,\mathrm{s}$ (circles) if it terminated abnormally or if $\mathcal{E}_2^{\Omega}$ or $\mathcal{E}_\infty^{\Omega}$ of $\vect{d}$ or $\tensor{\sigma}$ at that time exceeded one or was not finite.
In contrast to the criterion of \cref{sec:results_mms}, the sweep thus uses the instantaneous relative errors at these two times only.
For each scheme and boundary configuration, the sweep uses the relaxation time listed in \cref{tab:tau}, at which the runs remained bounded.
The errors of \MU~and \FE~with Neumann and mixed boundaries, obtained at $\tau = 0.52$, therefore include a first-order dissipation error and are not directly comparable with those at $\tau = 0.5$.
Since the sweep uses the small-amplitude \gls{ms}, its results for \MU~and \FE~characterise these schemes in the small-strain regime only.
The four schemes showed three distinct types of behaviour.

\begin{table}[tbp]
  \centering
  \caption{Poisson's ratios for which the simulations remained bounded up to $t = 5\,\mathrm{s}$ at $N = 128$, out of $\nu \in \{-0.1, 0, 0.1, 0.2, 0.25, 0.3, 0.35, 0.4, 0.45, 0.49\}$. In this case, bounded does not imply stable, since the time-step dependent instability of~\FA~and~\MU at $N = 128$ does not outgrow the numerical discretisation error. All runs use $\tau = 0.5$, except those of \MU~and \FE~with Neumann and mixed boundaries ($\tau = 0.52$).}
  \label{tab:res_nu_stability}
  \begin{tabular}{lllll}
    \toprule
    Scheme & Periodic & Dirichlet & Neumann & Mixed \\
    \midrule
    \FA~ & $0.2$-$0.3$ & $0.2$-$0.25$ & $0.25$ & $0.25$ \\
    \BO & all          & all           & all           & all           \\
    \MU & $0.2$-$0.25$ & $0.2$-$0.25$ & $0.2$         & $0.2$         \\
    \FE & all          & all           & $\leq 0.45$ & $\leq 0.45$ \\
    \bottomrule
  \end{tabular}
\end{table}

\FA~and~\MU~yielded accurate results at $t = 0.4\,\mathrm{s}$ over a range of Poisson's ratios but remained bounded up to $t = 5\,\mathrm{s}$ only in a narrow window.
Below this window, both schemes failed for every boundary condition, including the periodic case, which identified a property of the bulk scheme, in agreement with the von Neumann analysis of \cref{app:vonNeumann}.
This window does not mark a stable parameter range.
At $N = 128$, the runs up to $t = 5\,\mathrm{s}$ comprise fewer time steps than the onset of the bulk instability observed at $\nu = 0.2$, since the unstable mode grows from round-off and needs about $1.5 \cdot 10^3$ time steps to become visible.
The window therefore reflects the run length, and the earlier failure towards both ends of the range follows from the larger amplification factors there.
The upper edge of the window depended strongly on the boundary conditions.
With periodic boundaries, both schemes remained accurate up to a markedly higher Poisson's ratio than with boundaries, and \FA~remained bounded over a slightly wider range than \MU.
With Neumann or mixed boundaries, a single Poisson's ratio remained bounded up to $t = 5\,\mathrm{s}$, $\nu = 0.25$ for \FA~at $\tau = 0.5$ and $\nu = 0.2$ for \MU~at $\tau = 0.52$.

For \MU~with Neumann and mixed boundaries at $\tau = 0.52$, these runs remained bounded, consistent with \cref{tab:vonNeumann}, which gives a bulk amplification factor close to one at $\nu = 0.2$.
At $\nu = 0.25$, where the bulk is stable for every relaxation time $\tau \ge 0.505$ (\cref{sec:results_homogeneous}), the same configurations failed, which points to the Neumann boundary treatment.
The \gls{cfl} bound reported for the original scheme in \cite{Mueller2025ExtendingElastodynamics} results from its first-order boundary stencils and applies neither to periodic domains nor, strictly, to the second-order stencils of \cref{sec:Mueller2025_extension}.
Even with these stencils, \MU~with Neumann or mixed boundaries remained bounded for a single Poisson's ratio only, and only at $\tau = 0.52$.

\BO~was the only scheme that remained bounded for all Poisson's ratios and all boundary conditions considered.
Its displacement error was largest with Neumann and smallest with Dirichlet boundaries, with a spread that grew with $\nu$.
With periodic and Dirichlet boundaries it differed by less than $2\,\%$ from that of \FE.
With boundaries, the maximum stress error exceeded the $\mathcal E_2^{\Omega}$ stress error by nearly an order of magnitude, which located the largest errors at the boundaries.
Over most of the range, the errors were nearly independent of $\nu$.
Towards the incompressible limit, the displacement error decreased with periodic and Dirichlet boundaries but increased markedly with Neumann and mixed boundaries, mostly between $\nu = 0.45$ and $0.49$, whereas the stress error at $\nu = 0.49$ was smaller than at $\nu = 0.25$ for every boundary condition.
\BO~thus remained bounded and accurate up to the nearly incompressible limit.

With periodic and Dirichlet boundaries, \FE~remained bounded for all Poisson's ratios, with displacement errors that varied only little with $\nu$.
With Neumann and mixed boundaries at $\tau = 0.52$, its displacement error was about $40$ to $60$ times larger than with Dirichlet boundaries for $\nu \le 0.3$, which includes the dissipation error at $\tau = 0.52$, and grew further towards the incompressible limit, whereas its stress error decreased with $\nu$ and remained concentrated at the boundaries.
Among the Poisson's ratios considered, only $\nu = 0.49$ caused the Neumann and mixed configurations to fail between $t = 0.4\,\mathrm{s}$ and $5\,\mathrm{s}$, i.e.\ even at $\tau = 0.52$.
Further analysis is performed in~\cref{sec:results_neumann_sources}.

Common solid materials such as steel and aluminium have Poisson's ratios of about $0.3$~\cite{callister2018materials}, at the upper edge of the window of \FA~with periodic boundaries and outside the windows of both moment-chain schemes once boundaries are present.
Rubber-like materials approach the incompressible limit~\cite{Greaves2011}.
Only \BO~covered the full range regardless of the boundary conditions, but is restricted to linear elasticity and thus small deformations.
Among the nonlinear schemes, only \FE~remained bounded in the small-strain regime for all Poisson's ratios with periodic or Dirichlet boundaries and for all but $\nu = 0.49$ with Neumann or mixed boundaries.
Since the runs ended at $t = 5\,\mathrm{s}$, a slow growth in runs classified as bounded cannot be ruled out.

\subsection{Stability of the Neumann boundary conditions for the hyperelastic schemes}
\label{sec:results_neumann_stability}

The convergence study of \cref{sec:results_boundary} lost the finest resolutions of \MU~and \FE~with Neumann and mixed boundaries to an instability, and the Poisson's ratio sweep of \cref{sec:results_nu_sweep} required $\tau = 0.52$ for these boundary conditions.
This section separates the contribution of the Neumann boundary from that of the bulk scheme.
All runs use the time steps of the validation runs, the second-order variant of~\MU and, for~\FE, the traction at $t + \dt/2$ together with wall values of $\tensor{F}$ at time level $t$ without temporal extrapolation.

\subsubsection{Wall variants}
\label{sec:results_wall_variants}
Both Neumann boundary treatments require wall values of quantities that the traction does not prescribe, namely the tangential components $\tensor{F}^N\vect{s}$ for \FE~and $\delta\rho^N_{\mathrm w}$, $\Pi^N_{ss}$ and $\tensor{H}^N_{\mathrm w}$ for \MU.
Variants A--C reconstruct them from the interior along the link $-\vect{c}_i$ by constant extrapolation (A, $\phi_1$), linear extrapolation to the link midpoint (B, $\frac{3}{2}\phi_1 - \frac{1}{2}\phi_2$, \cref{eq:FEN_extrap,eq:ext_nl_Hwall}) or quadratic extrapolation (C, $\frac{15}{8}\phi_1 - \frac{5}{4}\phi_2 + \frac{3}{8}\phi_3$), where $\phi_k$ denotes the value at the $k$-th node from the physical boundary.
All validation runs in \cref{sec:results_bulk,sec:results_boundary,sec:results_nu_sweep} used variant B for \MU~and variant A for \FE.
The diagnostic variants D--H take wall data from the exact \gls{ms}.
D and E replace all wall data by their exact values, at time level $t_n$ (D) or at $t + \dt/2$ (E).
Variant F additionally replaces the local reconstruction of the boundary state from the wall data by its exact result, i.e.\ the Newton iteration~\cref{eq:FEN_newton} of \FE~and the computation of $\delta\rho^N_{\mathrm w}$ and $\Pi^N_{ss}$ from the wall stress for \MU.
F differs from E only in the local reconstruction.
Histories of E and F of \FE~were identical, the histories of \MU~differed by at most $1.1 \cdot 10^{-5}$ relative, and the \MU~failure times coincided.
The partially exact variants G and H take only part of the wall quantities from the exact solution and reconstruct the remainder by constant (G) or linear (H) extrapolation.
For \FE, G and H set the normal column $\tensor{F}^N\vect{n}$ to its exact value at $t + \dt/2$ without Newton iteration and reconstruct the tangential components as in A and B, respectively.
For \MU, G1 and H1 take $\Pi^N_{ss}$ and $\tensor{H}^N_{\mathrm w}$ from the exact solution and extrapolate $\delta\rho^N_{\mathrm w}$, whereas G2 and H2 take $\delta\rho^N_{\mathrm w}$ from the exact solution and extrapolate $\Pi^N_{ss}$ and $\tensor{H}^N_{\mathrm w}$.

\subsubsection{Homogeneous test}
\label{sec:results_homogeneous}
To isolate the boundary, a test problem on the unit square with an identically vanishing exact solution is considered, periodic in $x$, with a Dirichlet boundary ($\vect{d} = \vect{0}$) at the bottom, a traction-free Neumann boundary at the top and no body force.
The fully periodic square serves as the bulk reference.
The initial velocity is a random perturbation of amplitude $10^{-8}$ with zero mean, without which both schemes preserve the zero solution to machine precision.
Since every non-zero field value is an error, any growth of the perturbation indicates an instability, and the small amplitude restricts the test to the linear regime of the material model.
The growth rate $\Lambda$ is obtained by fitting
\begin{equation}
  \|\vect{v}\|_{\Omega}(t) \propto \exp(\Lambda t), \qquad
  \|\vect{v}\|_{\Omega}(t) = \Bigl(\dx^2 \sum\limits_{\vect{X}\in\mathbb{G}} |\vect{v}(\vect{X},t)|^2\Bigr)^{1/2},
  \label{eq:growth_fit}
\end{equation}
over the time interval in which $\|\vect{v}\|_{\Omega}(t)/\|\vect{v}\|_{\Omega}(0)$ lies between $10$ and $10^5$, or over the second half of the run if the perturbation never grows by a factor of ten.
The study covers $\nu \in \{0.2, 0.25, 0.3, 0.45\}$, $N \in \{32, 64, 128, 256\}$ and $\tau \in \{0.5, 0.505, 0.51, 0.5128, 0.52, 0.53, 0.55, 0.6, 0.7, 0.8, 1, 1.25\}$ for the wall variants A--C up to $t = 5\,\mathrm{s}$.
A run was stopped earlier once the velocity perturbation norm, checked every $10$ time steps, exceeded $10^6$ times its initial value or a cell value became non-finite.
By then, the perturbation had grown by a factor between $5 \cdot 10^5$ and $2.6 \cdot 10^{12}$.
A configuration is classified as stable if $\Lambda \le 0$ in~\cref{eq:growth_fit}, the run reaches $t = 5\,\mathrm{s}$, and the perturbation shows no net growth, $\|\vect{v}\|_{\Omega}(5\,\mathrm{s}) \le \|\vect{v}\|_{\Omega}(0)$.

\begin{table}[b]
  \centering
  \caption{Growth rate $\Lambda$ in $\mathrm{s}^{-1}$ of the perturbation in the homogeneous test at $\tau = 0.5$ and $\nu = 0.2$, fully periodic (bulk) and with one Neumann boundary for the wall variants A--C.}
  \label{tab:neumann_stability}
  \begin{tabular}{lcccccccc}
    \toprule
    & \multicolumn{4}{c}{\FE} & \multicolumn{4}{c}{\MU} \\
    \cmidrule(lr){2-5} \cmidrule(lr){6-9}
    $N$ & bulk & A & B & C & bulk & A & B & C \\
    \midrule
    32  & $< 10^{-2}$ & $0.71$  & $2.0$  & $7.3$  & $< 10^{-2}$ & $0.28$ & $3.8$  & $7.6$  \\
    64  & $< 10^{-2}$ & $1.2$   & $4.1$  & $14.9$ & $< 10^{-2}$ & $1.5$  & $7.5$  & $15.3$ \\
    128 & $< 10^{-2}$ & $2.6$   & $8.1$  & $29.3$ & $5.2$       & $4.0$  & $15.1$ & $30.5$ \\
    256 & $< 10^{-2}$ & $5.1$   & $16.2$ & $58.7$ & $10.3$      & $9.4$  & $30.2$ & $61.3$ \\
    \bottomrule
  \end{tabular}
\end{table}

\Cref{tab:neumann_stability} lists the growth rates at $\tau = 0.5$ and $\nu = 0.2$ for the different variants.
It shows that \FE~was neutral at $\tau = 0.5$ in the fully periodic reference configuration, with $|\Lambda| < 10^{-2}\,\mathrm{s}^{-1}$.
\MU, in contrast, was unstable in the bulk wherever the von Neumann analysis of~\cref{app:vonNeumann} predicts an amplification factor above one at a wave number that the grid can represent.
Wherever the bulk of \MU~was unstable, the growth rate doubled with each refinement, since the amplification per time step does not depend on the resolution.

\begin{figure}[tbp]
  \centering
  \includegraphics{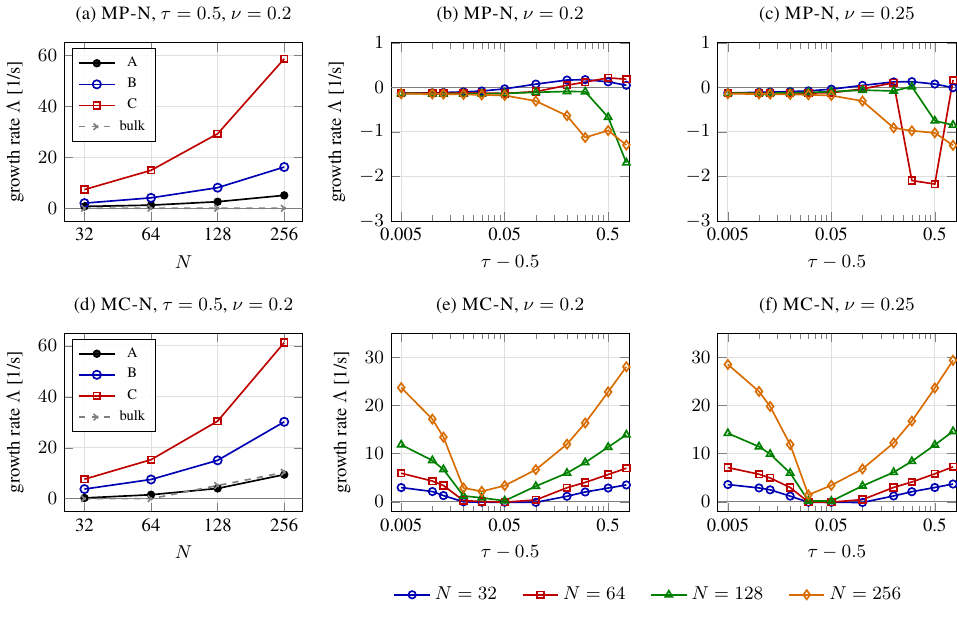}

  \caption{Growth rate $\Lambda$ of a random perturbation of amplitude $10^{-8}$ in the homogeneous test with one Neumann boundary for \FE~(top) and~\MU~(bottom). (a, d) $\Lambda$ over $N$ at $\tau = 0.5$ and $\nu = 0.2$ for the wall variants A--C and the fully periodic bulk. (b, c, e, f) $\Lambda$ over $\tau - 0.5$ for $\nu = 0.2$ and $0.25$ with the validation variants, A for \FE~and B for \MU, on different vertical scales.}
  \label{fig:neumann_growth}
\end{figure}

\Cref{fig:neumann_growth}a and d show that, with one Neumann boundary and $\tau = 0.5$, the perturbation grew for both schemes, all three reconstructions A--C and all resolutions.
The growth rate doubled with each refinement, i.e.\ the amplification per time step was roughly independent of the resolution, which identifies a grid-scale instability of the boundary treatment.
It increased with the order of the extrapolation from A to C.
This ordering is consistent with the wall-amplitude gains of the stencils, since A, B and C map a grid-scale mode that alternates in sign normal to the wall to a wall value of $1$, $2$ and $3.5$ times its nodal amplitude.
The growth rates, however, did not scale proportionally with these gains.
For \MU~with variant A, the growth rates on the two finest grids remained below those of the bulk instability, so that the wall contributes little there.

\Cref{fig:neumann_growth}b, c, e and f show that the two schemes responded fundamentally differently to additional relaxation.
For \FE~with the validation variant A, $\tau = 0.505$ suppressed the instability for all tested Poisson's ratios and resolutions, whereas variant B requires an increase of the relaxation time.
On the three coarser grids, some larger relaxation times showed a weakly positive fitted growth rate, $\Lambda < 0.22\,\mathrm{s}^{-1}$, but no net growth up to $t = 5\,\mathrm{s}$.
For \MU~with the validation variant B, the Neumann boundary was stable only within a narrow window of relaxation times for the tested Poisson's ratios, which narrowed under refinement and was closed from $N = 128$ on. 
For $\nu \geq 0.3$ no tested relaxation time was stable at any resolution.
Constant extrapolation (A) widened the stable window of \MU~on the two finest grids, where variant B had none, but for $\nu = 0.3$ no relaxation time was stable from $N = 128$ on.
Quadratic extrapolation (C) was unstable in every tested configuration of \MU, and for \FE~it was stable in $12$ of the $16$ combinations of $\nu$ and $N$.

\subsection{Origin of the Neumann boundary instability}
\label{sec:results_neumann_sources}

\begin{figure}[btp]
  \centering
  \includegraphics{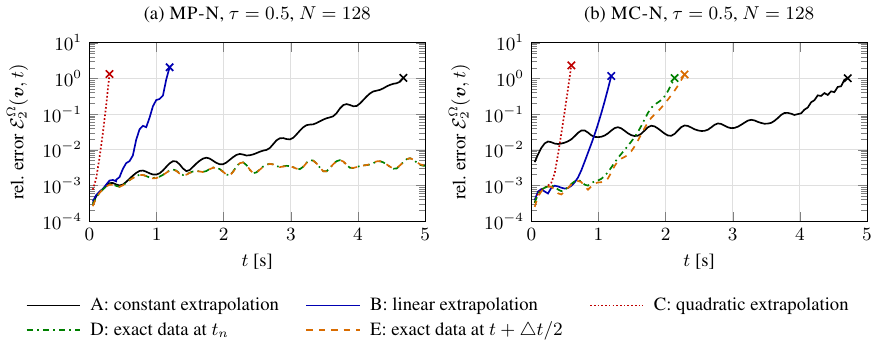}
  \caption{Stability of the wall variants of the Neumann boundary treatment for (a) \FE~and (b) \MU~with the nonlinear manufactured solution, Neumann boundaries on all walls and $\nu = 0.2$: velocity error $\mathcal{E}_2^{\Omega}(\vect v, t)$ over time for $\tau = 0.5$ and $N = 128$. Each curve is shown up to the failure of the run according to the criterion of \cref{tab:neumann_variants} or up to $t = 5\,\mathrm{s}$; a cross marks the failure.}
  \label{fig:neumann_variants}
\end{figure}

To identify the origin of the instability, the wall variants were compared for the \gls{ms} with Neumann boundaries on all walls, $\nu = 0.2$, $N = 32, \dots, 256$ and $\tau \in \{0.5, 0.505, 0.51, 0.52\}$, up to $t = 5\,\mathrm{s}$.
The variants were compared by stability only, i.e.\ by the first error check at which the run failed.
\Cref{tab:neumann_variants} lists these failure times, and \cref{fig:neumann_variants}a and b show the velocity error of \FE~and \MU~over time at $\tau = 0.5$ and $N = 128$.

For \FE, the runs with exact wall data (D--F) did not fail up to $t = 5\,\mathrm{s}$ at all resolutions and all tested relaxation times.
In contrast, B and C, failed at $\tau = 0.5$ on every grid, increasingly early under refinement.
With only the normal column of $\tensor{F}^N$ exact, G and H failed on every grid at $\tau = 0.5$.
Since the bulk of \FE~was neutral at $\tau = 0.5$, the reconstruction of the tangential components $\tensor{F}^N\vect{s}$ from the interior triggered the instability, for each tested extrapolation order.

For \MU, exact wall data (D--F) prevented the failure only at $N = 32$ and on the two finest grids delayed it.
Since the bulk of \MU~was neutral at $\tau = 0.5$ for $N \le 64$, the failure of D--F at $N = 64$ showed that the closure was unstable even with exact wall data.
At $\tau = 0.52$, where the bulk of \MU~was stable, B did not fail on any grid, whereas D--F failed from $N = 128$ on, so that the closure of \MU~was sensitive to wall data that are not consistent with the discrete state in the interior.
Exact $\delta\rho^N_{\mathrm w}$ alone (G2) prevented the failure only on the coarsest grid at $\tau = 0.5$ and on $N = 32$ and $64$ at $\tau = 0.52$, whereas G1 (exact $\Pi^N_{ss}$ and $\tensor{H}^N_{\mathrm w}$), H1 and H2 failed on every grid at both $\tau = 0.5$ and $0.52$.
Of the reconstructions from the interior, only A did not fail at $\tau = 0.5$, and only on the grids up to $N = 64$.
From $\tau = 0.51$ on, it did not fail on any grid, whereas C failed in every configuration.

The Neumann boundary treatments of both nonlinear schemes were therefore unstable without numerical dissipation for every tested reconstruction of the wall data.
For \FE, the reconstruction of the tangential deformation gradient triggered the instability, and a minimal increase of the relaxation time suppressed it in the tested configurations.
For \MU, exact wall data did not prevent the failure on the finer grids, and with the validation variant B its Neumann boundary was stable only within a narrow window of relaxation times for $\nu = 0.2$ and $0.25$ that closed from $N = 128$ on.
With Neumann boundaries, \MU~therefore remained bounded in none of the tested configurations of \cref{tab:res_nu_stability} with $\nu \ge 0.3$, whereas \FE~remained bounded up to $\nu = 0.45$ at $\tau = 0.52$ and failed at $\nu = 0.49$.

\newif\ifnvfailed
\newif\ifnvvnonfinite

\section{Conclusion}
\label{sec:conclusion}

We implemented four recent \glspl{lbm} for elastodynamics in \texttt{OpenLB}, the moment-chain schemes \FA~and \MU~and the multi-population schemes \BO~and \FE.
We expressed all four in a common notation in terms of Young's modulus and Poisson's ratio under the plane strain assumption, and compared them with linear and nonlinear \glspl{ms} of small amplitude.
Because the schemes share the geometry, unit conversion, manufactured-solution data and error evaluation, the observed differences can be attributed to the schemes, including their initialisation and boundary treatment.
Whenever they remained bounded, the schemes reached comparable accuracy, so that their applicability is decided by their stability with respect to Poisson's ratio and to the boundary conditions.
The nonlinear schemes were tested effectively in the linear, small-strain regime.
All conclusions on \MU~and \FE~are restricted to this regime.

On periodic domains, all four schemes converged with second order in velocity, displacement and stress for $N \le 1024$ and $t \le 0.4\,\mathrm{s}$.
For the moment-chain schemes, this confirms that the proposed modifications restore second-order consistency at $\tau = 0.5$, and the second-order convergence was observed before the bulk instability set in.
Displacement and velocity kept second order in the $\mathcal{E}_2$ norm with boundaries up to the onset of the instability.
The maximum stress error dropped towards first order wherever the stress is reconstructed at a Dirichlet boundary, and for \BO~and \FE~under all non-periodic boundary conditions, which points to a stress error confined to a boundary layer.
For \FA, these results confirm in the $\mathcal{E}_2$ norm the second-order convergence with non-periodic boundaries indicated in~\cite{Faust2024DirichletElastodynamics}.
For the nonlinear schemes, the instability of the Neumann treatment at $\tau = 0.5$ limited the range of resolutions, and in the tested mixed layout with Neumann conditions on three edges it set in at the same resolution as on the pure Neumann domain.

The sweep over Poisson's ratio in revealed larger differences between the schemes.
At $\tau = 0.5$, the moment-chain bulk scheme is linearly stable only for $\nu = 0.25$.
For other Poisson's ratios, the moment-chain schemes remained bounded only in runs shorter than the onset of this instability, i.e.\ in a narrow window around $\nu = 0.25$ for a range of $1.0$--$1.3 \cdot 10^3$ time steps.
In the presence of Neumann boundaries $\nu = 0.25$ is the only applicable Poisson's ratio.
Since the published relaxation time does not remove this restriction without first-order dissipation, validations at $\nu = 0.25$ test these schemes in their single most favourable configuration.
\BO~was the only scheme that remained bounded for all Poisson's ratios and boundary conditions, but is restricted to small deformations.
\FE~remained bounded for all Poisson's ratios with periodic and Dirichlet boundaries and up to $\nu = 0.45$ with Neumann and mixed boundaries at $\tau = 0.52$.

The homogeneous test showed that the Neumann treatments of both nonlinear schemes are unstable without numerical dissipation and that the two schemes differ in how this instability can be controlled.
For \FE~at $\tau = 0.5$, the instability disappeared with exact wall data and persisted when only the normal column was exact, so that the reconstruction of the tangential deformation gradient triggers it.
With constant extrapolation, $\tau = 0.505$ suppressed it for $\nu \in \{0.2, 0.25, 0.3, 0.45\}$ and $N \le 256$, whereas linear extrapolation required $\tau \ge 0.51$ for $\nu \le 0.25$ from $N = 64$ on and for $\nu = 0.3$ from $N = 128$ on.
For \MU, exact wall data did not prevent the failure on the finer grids, and with the validation variant B the stable window of relaxation times for $\nu = 0.2$ and $0.25$ closed from $N = 128$ on.

We conclude that the bulk discretisations are second-order consistent, whereas the boundary treatment, and for the moment-chain schemes the \gls{fd} source term, currently limit the applicability of \glspl{lbm} to engineering elastodynamics.
For linear elastodynamics,~\BO~remained bounded for all tested boundary conditions and materials up to the nearly incompressible limit, although its displacement error with Neumann and mixed boundaries grows towards this limit.
Among the nonlinear schemes,~\FE~remained bounded over the widest range of Poisson's ratios and boundary conditions, whereas~\MU~cannot yet be applied reliably on fine grids.

With all four schemes implemented in a common, publicly available framework with identical benchmarks and error measures, this study provides a basis for targeted improvements of the boundary closures.
For~\FE, exact tangential wall data remove the instability, so a stable wall reconstruction of the tangential deformation gradient is the most direct remedy. 
Alternatively, the damping can be restricted to the vicinity of the boundary, since a globally increased relaxation time introduces a first-order error in the entire domain.
For~\MU, a boundary closure is needed that tolerates wall data inconsistent with the interior state, and a stabilised source term could widen the admissible range of Poisson's ratios for both moment-chain schemes.
Beyond the boundary closures, the present empirical stability assessment up to $t = 5\,\mathrm{s}$ should be complemented by a linear stability analysis, and the nonlinear schemes need to be validated at amplitudes large enough for nonlinear effects to become significant.
Stable boundary closures are also a prerequisite for coupling the nonlinear schemes with the lattice Boltzmann flow solvers in \texttt{OpenLB}, paving the way towards monolithic simulations of \gls{fsi}.

\clearpage

\section*{Funding}
This work has received funding from the European Union’s Horizon Europe research and innovation program under grant agreement No 101138305.

\section*{Author contribution statement}
\textbf{F.K.}:
    Conceptualisation,
    Methodology,
    Software,
    Validation,
    Formal Analysis,
    Investigation,
    Data Curation,
    Writing - Original Draft,
    Writing - Review {\&} Editing,
    Visualisation.
\textbf{O.B.}:
    Conceptualisation,
    Methodology,
    Software,
    Formal Analysis,
    Writing - Review {\&} Editing.
\textbf{H.M.}:
    Conceptualisation,
    Methodology,
    Software,
    Formal Analysis,
    Writing - Review {\&} Editing.
\textbf{R.M.}:
    Writing - Review {\&} Editing.
\textbf{M.J.K.}:
    Software,
    Writing - Review {\&} Editing,
    Supervision,
    Resources,
    Project administration,
    Funding Acquisition.
\textbf{F.B.}:
    Methodology,
    Software,
    Validation,
    Formal Analysis,
    Investigation,
    Writing - Review {\&} Editing,
    Supervision,
    Funding Acquisition. 
All authors read and approved the final version of this paper.

\section*{Data availability statement}
The results within this work were produced with \texttt{OpenLB}~\cite{OpenLBPaper2021}, which is released open source under the GNU General Public License, version 2. The computational data, together with the scripts that reproduce the tables of the Neumann study, are available upon reasonable request. The code used within this work can be found under commit \href{https://gitlab.com/openlb/olb/-/tree/be9a0c7be7}{be9a0c7be7} (unreleased).

\section*{Declaration of generative AI in the manuscript preparation process}
During the preparation of this work, the authors used Anthropic Claude and Google Gemini to assist with code development, data analysis, and text formatting.
After using these tools, the authors reviewed and edited the content as needed and take full responsibility for the content of the publication.

\section*{Competing interests statement}
The authors declare that they have no known competing interests that could have appeared to influence the work
reported in this paper

\newpage

\printbibliography

\newpage

\appendix
\counterwithin{figure}{section}
\counterwithin{table}{section}

\section{Conversion between 3D and 2D material parameters}
\label{app:material_conversion}

In two dimensions, the constitutive law of a linear isotropic solid can be written in terms of the shear modulus $\mu$ and the 2D bulk modulus $K$, with
\begin{equation}
  \sigma_{\alpha\beta} = K\,\varepsilon_{\gamma\gamma}\,\delta_{\alpha\beta}
  + 2\mu\left(\varepsilon_{\alpha\beta} - \tfrac{1}{2}\varepsilon_{\gamma\gamma}\,\delta_{\alpha\beta}\right),
  \qquad \alpha,\beta,\gamma \in \{1,2\}.
  \label{eq:law_2d}
\end{equation}
\Cref{eq:law_2d} is equivalent to $\sigma_{\alpha\beta} = \lambda\,\varepsilon_{\gamma\gamma}\,\delta_{\alpha\beta} + 2\mu\,\varepsilon_{\alpha\beta}$ with $K = \lambda + \mu$.
\Cref{tab:conversion_moduli} lists how $\lambda$, $\mu$ and $K$ follow from the Young's modulus $E$ and Poisson's ratio $\nu$ of the 3D material for the two standard 2D reductions (plane stress and plane strain).

In the plane stress column, $\lambda$ denotes the effective Lam\'e parameter $\lambda^\ast = 2\lambda\mu/(\lambda+2\mu)$, whereas in plane strain $\lambda$ and $\mu$ coincide with their 3D values.
Both reductions can be written in terms of effective 2D parameters $(E_2,\nu_2)$, with $(E_2,\nu_2) = (E,\nu)$ for plane stress and $(E_2,\nu_2) = \big(E/(1-\nu^2),\,\nu/(1-\nu)\big)$ for plane strain.
In both cases, the moduli are given by
\begin{equation}
  \mu = \frac{E_2}{2(1+\nu_2)}, \qquad
  K = \frac{E_2}{2(1-\nu_2)}, \qquad
  \lambda + 2\mu = \frac{E_2}{1-\nu_2^2},
  \label{eq:moduli_2d}
\end{equation}
and \cref{eq:moduli_2d} reproduces the plane stress and plane strain columns of \cref{tab:conversion_moduli}.
\begin{table}[htbp]
  \centering
  \caption{Conversion of elastic moduli between 3D and the 2D reductions plane stress and plane strain, where $E$ and $\nu$ are the 3D Young's modulus and Poisson's ratio. In the plane stress column, $\lambda$ stands for the effective parameter $\lambda^\ast$.}
  \label{tab:conversion_moduli}
  \renewcommand{\arraystretch}{2.0}
  \begin{tabular}{@{}l c c c c@{}}
    \toprule
    \textbf{Parameter} & \textbf{Symbol} & \textbf{3D} & \textbf{Plane stress} & \textbf{Plane strain} \\
    \midrule
    First Lam\'e parameter  & $\lambda$
      & $\dfrac{E\nu}{(1+\nu)(1-2\nu)}$
      & $\dfrac{E\nu}{1-\nu^2}$
      & $\dfrac{E\nu}{(1+\nu)(1-2\nu)}$ \\
    Second Lam\'e parameter & $\mu$
      & $\dfrac{E}{2(1+\nu)}$
      & $\dfrac{E}{2(1+\nu)}$
      & $\dfrac{E}{2(1+\nu)}$ \\
    Bulk modulus            & $K$
      & $\dfrac{E}{3(1-2\nu)}$
      & $\dfrac{E}{2(1-\nu)}$
      & $\dfrac{E}{2(1+\nu)(1-2\nu)}$ \\
    \bottomrule
  \end{tabular}
\end{table}

\Cref{tab:conversion_waves} gives the corresponding wave speeds: $c_K$ (bulk), $c_\mu$ (shear) and $c_d$ (dilatational/pressure wave), which satisfy $c_d^2 = c_K^2 + c_\mu^2$ in 2D and $c_d^2 = c_K^2 + \tfrac{4}{3}c_\mu^2$ in 3D.

\begin{table}[htbp]
  \centering
  \caption{Bulk, shear and dilatational wave speeds in 3D, plane stress and plane strain, where $\rho$ is the 3D mass density.}
  \label{tab:conversion_waves}
  \renewcommand{\arraystretch}{2.2}
  \begin{tabular}{@{}l c c c c@{}}
    \toprule
    \textbf{Wave} & \textbf{Speed} & \textbf{3D} & \textbf{Plane stress} & \textbf{Plane strain} \\
    \midrule
    Bulk & $c_K = \sqrt{\dfrac{K}{\rho}}$
      & $\sqrt{\dfrac{E}{3\rho(1-2\nu)}}$
      & $\sqrt{\dfrac{E}{2\rho(1-\nu)}}$
      & $\sqrt{\dfrac{E}{2\rho(1+\nu)(1-2\nu)}}$ \\
    Shear & $c_\mu = \sqrt{\dfrac{\mu}{\rho}}$
      & $\sqrt{\dfrac{E}{2\rho(1+\nu)}}$
      & $\sqrt{\dfrac{E}{2\rho(1+\nu)}}$
      & $\sqrt{\dfrac{E}{2\rho(1+\nu)}}$ \\
    Dilatational & $c_d = \sqrt{\dfrac{\lambda+2\mu}{\rho}}$
      & $\sqrt{\dfrac{E(1-\nu)}{\rho(1+\nu)(1-2\nu)}}$
      & $\sqrt{\dfrac{E}{\rho(1-\nu^2)}}$
      & $\sqrt{\dfrac{E(1-\nu)}{\rho(1+\nu)(1-2\nu)}}$ \\
    \bottomrule
  \end{tabular}
\end{table}

\section{Extension of moment-chain schemes to second-order grid convergence}
\subsection{Linear elastic LBM by Faust et al.~(2024)}
\label{sec:Faust2024_extension}
The equilibrium~\cref{eq:faust_feq}, the \gls{bgk} collision and the structure of the source term remain unchanged.
In the following, lattice units $\dx=\dt=1$ with $c_s^2=\mu/\rho_0=1/3$ are used.

After streaming, $\delta\rho = \sum_i \bar f_i$ and $\Pi_{\alpha\beta} = \sum_i c_{i\alpha} c_{i\beta} \bar f_i$ are computed on all nodes.
In two dimensions, taking the trace of~\cref{eq:faust_poisson_stress} gives $\operatorname{tr}\tensor{\Pi} = -4\mu\,\partial_\gamma d_\gamma$.
The dilatation is therefore carried by
\begin{equation}
  \rho_\Pi := \frac{\rho_0}{4\mu} \operatorname{tr}\tensor{\Pi}
            = -\rho_0\,\partial_\gamma d_\gamma,
  \label{eq:ext_rhoPi}
\end{equation}
which coincides with $\delta\rho$ in the continuum limit.
The quantity $\rho_\Pi$ is used both in the stress recovery $\sigma_{\alpha\beta} = -\Pi_{\alpha\beta} - (\lambda-\mu)\rho_\Pi\,\delta_{\alpha\beta}/\rho_0$ and in the source term.
Its gradient is evaluated with the isotropic lattice stencil
\begin{equation}
  \partial_\alpha \rho_\Pi \approx \frac{1}{c_s^2 \dt} \sum_i w_i\, c_{i\alpha}\,
  \rho_\Pi(\vect{x} + \vect{c}_i \dt) + \mathcal O(\dx^2),
  \label{eq:ext_grad}
\end{equation}
which is a weighted combination of central differences along the axes and diagonals.
The gradient is computed only after $\tensor{\Pi}$ has been updated on all nodes.
Hence, the source term $S_\alpha = \frac{\mu-\lambda}{\rho_0}\,\partial_\alpha \rho_\Pi + \rho_0 b_\alpha$ is available at the new time level, as required for second-order consistency, and enters the momentum density as $j_\alpha = \sum_i c_{i\alpha} \bar f_i + \frac{\dt}{2} S_\alpha$.
The collision reads
\begin{equation}
  \bar f^{*}_i = \bar f_i - \omega\left(\bar f_i - f_i^{\mathrm{eq}}\right)
  + \left(1 - \frac{\omega}{2}\right)\psi_i,
  \qquad \omega = \frac{1}{\tau},
  \label{eq:FAU2_collision}
\end{equation}
with the forcing term $\psi_i$ from eq.~(16) of~\cite{Faust2024DirichletElastodynamics}.
In addition, the non-equilibrium part
\begin{equation}
  f_i^{\mathrm{neq}} = \left(1 - \frac{\omega}{2}\right)
  \left(\bar f_i - f_i^{\mathrm{eq}} + \frac{1}{2}\psi_i\right)
  \label{eq:FAU2_fneq}
\end{equation}
is stored on every node.
\Cref{eq:FAU2_fneq} is the first-order non-equilibrium part of the
distribution in eq.~(A1) of \cite{Faust2024DirichletElastodynamics}, whose relaxation coefficient, $\bar{\tau} - \dt/2$ in the notation of \cite{Faust2024DirichletElastodynamics}, equals $\tau - 0.5$ in lattice units.
In particular, $f^{\mathrm{neq}}_i$ vanishes identically in the dissipation-free limit $\tau = 0.5$.
The populations are initialised in the same way as for \MU, by~\cref{eq:MUE2_init} in \cref{sec:Mueller2025_extension} with the linear equilibrium moments of~\cref{eq:faust_feq}.

If a stencil neighbour $\vect{x} + \vect{c}_i \dt$ in~\cref{eq:ext_grad} lies outside the solid, its value is replaced by the extrapolation from the interior along $-\vect{c}_i$ given by
\begin{equation}
  \tilde\phi(\vect{x} + \vect{c}_i \dt) =
  \begin{cases}
    3\phi(\vect{x}) - 3\phi(\vect{x} - \vect{c}_i \dt) + \phi(\vect{x} - 2\vect{c}_i \dt) & \text{if both are interior (quadratic)},\\
    2\phi(\vect{x}) - \phi(\vect{x} - \vect{c}_i \dt) & \text{if only } \vect{x} - \vect{c}_i \dt \text{ is interior},\\
    \phi(\vect{x}) & \text{otherwise}.
  \end{cases}
  \label{eq:ext_extrap}
\end{equation}
The quadratic variant of~\cref{eq:ext_extrap} has an $\mathcal O(\dx^3)$ value error, so the gradient remains $\mathcal O(\dx^2)$ at the wall.
For diagonal links at corners, where neither $\vect{x} + \vect{c}_i \dt$ nor $\vect{x} - \vect{c}_i \dt$ is interior, the value is composed from axis-wise extrapolations, $\tilde\phi(\vect{x} + \vect{c}_i \dt) = \phi(\vect{x}) + \sum_\alpha \left[\tilde\phi(\vect{x} + c_{i\alpha} \dt\, \vect{e}_\alpha) - \phi(\vect{x})\right]$.
This composition neglects the mixed derivative and is therefore only first order at such corner nodes.
The same stencil is used for $\nabla \vect{j}$ in the Neumann rule below.

The equilibrium is split into an even part $f_i^{\mathrm{eq},+}$ and an odd part $f_i^{\mathrm{eq},-} = w_i\, c_{i\alpha} j_\alpha / c_s^2$.
The forcing $\psi_i$ is odd.
With eq.~(B12) of~\cite{Faust2024DirichletElastodynamics}, which reads
$f^{\mathrm{neq}}_i = -(\tau - \tfrac12)\left(\partial_t + c_{i\alpha}\partial_\alpha\right) f^{\mathrm{eq}}_i + (\tau - \tfrac12)\,\psi_i + \mathcal{O}(\dt^2)$ in the present notation, this gives
\begin{align}
  f^{\mathrm{neq}}_i - f^{\mathrm{neq}}_{\bar\imath} &= -2\left(\tau - \tfrac12\right)\left(\partial_t f^{\mathrm{eq},-}_i + c_{i\alpha}\partial_\alpha f^{\mathrm{eq},+}_i\right) + 2\left(\tau - \tfrac12\right)\psi_i,
  \label{eq:FAU2_odd}\\
  f^{\mathrm{neq}}_i + f^{\mathrm{neq}}_{\bar\imath} &= -2\left(\tau - \tfrac12\right)\left(\partial_t f^{\mathrm{eq},+}_i + c_{i\alpha}\partial_\alpha f^{\mathrm{eq},-}_i\right).
  \label{eq:FAU2_even}
\end{align}

\Cref{eq:FAU2_odd,eq:FAU2_even} are precisely the relaxation-dependent $\mathcal{O}(\dt)$ terms that limit~\cref{eq:FAU_dirichlet,eq:FAU_neumann} to first order for $\tau > 0.5$ (Eqs.~(C18) and (C21) of \cite{Faust2024DirichletElastodynamics}).
They vanish for $\tau = 0.5$.

The non-equilibrium content of the boundary node itself is therefore added to the missing population.
Let $\vect{x}_{\mathrm b}$ be a boundary node whose link $\vect{c}_i$ crosses the wall at $\vect{x}_{\mathrm w} = \vect{x}_{\mathrm b} + \frac{1}{2}\vect{c}_i \dt$.
For Dirichlet boundaries,
\begin{equation}
  \bar f_{\bar\imath}(\vect{x}_{\mathrm b}, t+\dt)
  = \bar f^{*}_i(\vect{x}_{\mathrm b}, t)
  - \frac{2}{c_s^2}\, w_i\, c_{i\alpha}\, j^D_\alpha(\vect{x}_{\mathrm w}, t + \tfrac{\dt}{2})
  - \left[f^{\mathrm{neq}}_i - f^{\mathrm{neq}}_{\bar\imath}\right](\vect{x}_{\mathrm b}, t),
  \label{eq:FAU2_dirichlet}
\end{equation}
and for Neumann boundaries,
\begin{equation}
  \bar f_{\bar\imath}(\vect{x}_{\mathrm b}, t+\dt)
  = -\bar f^{*}_i(\vect{x}_{\mathrm b}, t)
  + 2 f_i^{\mathrm{eq}}\left(\delta\rho^N_{\mathrm w}, \vect{0}, \tensor{\Pi}^N_{\mathrm w}\right)
  + \left[f^{\mathrm{neq}}_i + f^{\mathrm{neq}}_{\bar\imath}\right](\vect{x}_{\mathrm b}, t).
  \label{eq:FAU2_neumann}
\end{equation}
For $\tau = 0.5$, the correction terms vanish, and~\cref{eq:FAU2_dirichlet,eq:FAU2_neumann} coincide with the rules \cref{eq:FAU_dirichlet,eq:FAU_neumann} of \cite{Faust2024DirichletElastodynamics}, evaluated with boundary data at $(\vect{x}_w, t + \dt/2)$.
In all simulations with $\tau = 0.5$ reported in \cref{sec:results}, the second-order behaviour is therefore enabled by the time level of the boundary data, the second-order extrapolation with half-step shift \cref{eq:FAU2_rhoN}, \cref{eq:FAU2_PiN}, the boundary-adapted gradient stencil and the trapezoidal displacement update, together with the second-order initialisation~\cref{eq:MUE2_init}.
The first-order variants of \cref{app:first_order} also switch off the closure~\cref{eq:FAU2_fneq}, which vanishes at $\tau = 0.5$ through its factor $(1 - \omega/2)$, so that switching off the initialisation alone reduced all cases to first order.
The individual contributions of the other modifications were not tested separately.
The corrections become active only for $\tau > 0.5$, i.e.\ in the Neumann and mixed simulations of \MU~in \cref{sec:results_nu_sweep} and in the studies of \cref{sec:results_neumann_stability,sec:results_neumann_sources}.

After this cancellation, only terms with coefficient $\dt/2$ remain.
They form the Taylor expansion of $\vect{j}$ (Dirichlet) or of the even equilibrium moments (Neumann) to the wall point $\vect{x}_{\mathrm w}$ and the mid-step time $t + \dt/2$.
Both rules are thus consistent with boundary data prescribed at $(\vect{x}_{\mathrm w}, t + \dt/2)$ up to $\mathcal O(\dt^2)$.
\Cref{eq:FAU2_dirichlet} is fully local.
\Cref{eq:FAU2_neumann} requires the interior neighbour $\vect{x}_{\mathrm b} - \vect{c}_i \dt$ and the gradient stencil at $\vect{x}_{\mathrm b}$.

In the local frame $(\vect{n}, \vect{s})$ at the wall, the traction prescribes
\begin{equation}
  \Pi^N_{\alpha\beta}\, n_\beta = -T^N_\alpha
  - \frac{\lambda-\mu}{\rho_0}\, \delta\rho^N_{\mathrm w}\, n_\alpha,
  \label{eq:FAU2_traction}
\end{equation}
so that \cref{eq:FAU2_traction} determines $\Pi^N_{nn}$ and $\Pi^N_{ns}$ once $\delta\rho^N_{\mathrm w}$ is known.
The remaining quantities $\delta\rho^N_{\mathrm w}$ and $\Pi^N_{ss}$ are extrapolated from the interior.
In a first step, a second-order spatial extrapolation to the wall point is applied, $\phi_{\mathrm w} = \frac{3}{2}\phi(\vect{x}_{\mathrm b}) - \frac{1}{2}\phi(\vect{x}_{\mathrm b} - \vect{c}_i \dt)$, using $\rho_\Pi$ from~\cref{eq:ext_rhoPi} for the density.
In a second step, the result is shifted by half a time step using the moment chain~\cref{eq:faust_moment_chain}:
\begin{align}
  \delta\rho^N_{\mathrm w} &= \rho_{\Pi,\mathrm w}
     - \frac{\dt}{2}\, \partial_\gamma j_\gamma, \label{eq:FAU2_rhoN} \\
  \Pi^N_{ss} &= \Pi_{ss,\mathrm w}
     - \frac{\dt}{2}\, \frac{\mu}{\rho_0}
       \left(2\, s_\alpha s_\beta\, \partial_\beta j_\alpha
       + \partial_\gamma j_\gamma\right) \label{eq:FAU2_PiN},
\end{align}
where $\nabla \vect{j}$ is evaluated at $\vect{x}_{\mathrm b}$ with the stencil~\cref{eq:ext_grad}.
The wall tensor is assembled as $\tensor{\Pi}^N_{\mathrm w} = \Pi^N_{nn}\, \vect{n} \otimes \vect{n} + \Pi^N_{ns} \left(\vect{n} \otimes \vect{s} + \vect{s} \otimes \vect{n}\right) + \Pi^N_{ss}\, \vect{s} \otimes \vect{s}$.
For diagnostic purposes, $\delta\rho^N_{\mathrm w}$ and $\Pi^N_{ss}$ can alternatively be computed from a known wall stress, $\delta\rho^N_{\mathrm w} = -\rho_0\operatorname{tr}\tensor{\sigma}^N/(2(\lambda + \mu))$ and $\Pi^N_{ss} = -\sigma^N_{ss} - (\lambda - \mu)\,\delta\rho^N_{\mathrm w}/\rho_0$, which isolates the error of the rule from that of the extrapolation.
This option is used only for the diagnostic wall variants D--F of \MU~in \cref{sec:results_neumann_stability,sec:results_neumann_sources}.
All other results, in particular all results of \FA, use the extrapolation described above.
If $\vect{x}_{\mathrm b} - \vect{c}_i \dt$ is not interior, the extrapolation falls back to zeroth order.

The displacement is integrated with the trapezoidal rule,
\begin{equation}
  d_\alpha^{n+1} = d_\alpha^{n} + \frac{\dt}{2\rho_0}
  \left(j_\alpha^{n+1} + j_\alpha^{n}\right) + \mathcal O(\dt^3),
  \label{eq:FAU2_trapezoidal}
\end{equation}
so that the post-processed displacement of~\cref{eq:FAU2_trapezoidal}, on which the error is measured, is also second order in time.

\subsection{Hyperelastic LBM by M\"uller et al.~(2025)}
\label{sec:Mueller2025_extension}
In \cite{Mueller2025ExtendingElastodynamics}, the nonlinear scheme exhibits a second-order mean error and a first-order maximum error of the displacement, which the authors attribute to the second-order bulk scheme and the first-order boundary rules, respectively.
The authors themselves note that an extension to second order is possible along the lines of~\cite{Faust2024DirichletElastodynamics}.
This extension is carried out here by transferring the second-order linear scheme described above to the nonlinear setting.
Five first-order error sources have to be removed.
Four of them correspond to those argued for the linear case in \cref{sec:Faust2024}, with the extrapolation of the quantities entering the traction conversion \cref{eq:MUE_traction} in place of the post-processing of the displacement.
The fifth is specific to the nonlinear scheme: the source term is evaluated at time $t$ instead of $t+\dt$, because the displacement at the new time level is not yet known.
The equilibrium, the \gls{bgk} collision with the stored non-equilibrium part~\cref{eq:FAU2_fneq}, and the Dirichlet rule~\cref{eq:FAU2_dirichlet} are taken over from the linear extension without modification.

The key step is a split of the source term into a linear part, which is carried entirely by the lattice moments, and a nonlinear remainder.
Inserting the dilatation carrier~\cref{eq:ext_rhoPi} into~\cref{eq:mueller_source} gives
\begin{equation}
  S_\alpha = \rho_0 b_\alpha + \frac{\mu-\lambda}{\rho_0}\,\partial_\alpha \rho_\Pi + \partial_\beta P^{\mathrm{nl}}_{\alpha\beta},
  \qquad
  \tensor{P}^{\mathrm{nl}}(\tensor{H}) = \tensor{P}(\tensor{H}) + \tensor{\Pi}(\tensor{H}) - (\lambda-\mu)\operatorname{tr}(\tensor{H})\,\tensor{I}.
  \label{eq:ext_nl_source}
\end{equation}
For Hooke's law, $\tensor{P}^{\mathrm{nl}}$ vanishes identically, and~\cref{eq:ext_nl_source} reduces exactly to the source of the linear extension.
In general, $\tensor{P}^{\mathrm{nl}}$ contains only the geometric and constitutive nonlinearities and is of order $\mathcal O(|\tensor{H}|^2)$.
The first two terms are treated exactly as in the linear extension.
After streaming, $\rho_\Pi$ and $\tensor{\Pi}$ are computed on all nodes, and the gradient of $\rho_\Pi$ is evaluated at the new time level with the isotropic stencil~\cref{eq:ext_grad}, including the boundary extrapolation.

Only the remainder requires the displacement, which is not available at $t+\dt$ before the momentum is known.
$\tensor{P}^{\mathrm{nl}}$ is therefore evaluated with a predicted displacement gradient,
\begin{equation}
  \tensor{H}^{n+1} \approx \nabla_{\vect{X}} \left(\vect{d}^{\,n} + \dt\,\vect{v}^{\,n}\right),
  \label{eq:ext_nl_Hpred}
\end{equation}
where $\vect{v}^{\,n} = \vect{j}^{\,n}/\rho_0$.
Since $\vect{d}^{\,n+1} - (\vect{d}^{\,n} + \dt\,\vect{v}^{\,n}) = \frac{\dt}{2}(\vect{v}^{\,n+1} - \vect{v}^{\,n}) = \mathcal O(\dt^2)$, the remainder is available at the new time level up to $\mathcal O(\dt^2)$, which suffices for second-order consistency.
The \gls{s1pk} $\tensor{P}(\tensor{H}^{n+1})$ follows from the material law (see~\cref{sec:structural_mechanics}), and $\tensor{P}^{\mathrm{nl}}$ from~\cref{eq:ext_nl_source}.
Once $\tensor{P}^{\mathrm{nl}}$ is available on all nodes, its divergence is evaluated with the same stencil~\cref{eq:ext_grad}.
The source~\cref{eq:ext_nl_source} then enters the momentum density as $j_\alpha = \sum_i c_{i\alpha}\bar f_i + \frac{\dt}{2} S_\alpha$, and the displacement is updated with~\cref{eq:mueller_trapezoidal}.
All spatial derivatives, including those in~\cref{eq:ext_nl_Hpred}, are evaluated with the isotropic stencil.
The \gls{s1pk} output is obtained by adding $\tensor{P}^{\mathrm{nl}}$ to the linear stress recovery of the linear extension.

Dirichlet boundaries use~\cref{eq:FAU2_dirichlet} unchanged, since the lattice kinetics are identical.
Neumann boundaries use the anti-bounce-back rule~\cref{eq:FAU2_neumann} with the wall equilibrium $f_i^{\mathrm{eq}}(\delta\rho^N_{\mathrm w}, \vect{0}, \tensor{\Pi}^N_{\mathrm w})$.
The conversion of the traction into boundary values of the lattice stress follows from the same split as the source term,
\begin{equation}
  \Pi^N_{\alpha\beta}\, n_\beta = -T^N_\alpha
  - \frac{\lambda-\mu}{\rho_0}\,\delta\rho^N_{\mathrm w}\,n_\alpha
  + P^{\mathrm{nl}}_{\alpha\beta}(\tensor{H}^N_{\mathrm w})\,n_\beta,
  \label{eq:ext_nl_traction}
\end{equation}
which again reduces to its linear counterpart for Hooke's law.
The quantities $\delta\rho^N_{\mathrm w}$ and $\Pi^N_{ss}$ are obtained exactly as in the linear extension: second-order extrapolation to the wall point $\vect{x}_{\mathrm w}$, followed by a half-step shift via the moment chain.
For the remainder, the displacement gradient is sampled at the half time level, $\tensor{H}^{n+1/2} = \nabla_{\vect{X}} \left(\vect{d}^{\,n} + \frac{\dt}{2}\vect{v}^{\,n}\right)$, and extrapolated to the wall point,
\begin{equation}
  \tensor{H}^N_{\mathrm w} = \frac{3}{2}\,\tensor{H}^{n+1/2}(\vect{x}_{\mathrm b}) - \frac{1}{2}\,\tensor{H}^{n+1/2}(\vect{x}_{\mathrm b} - \vect{c}_i \dt).
  \label{eq:ext_nl_Hwall}
\end{equation}
The material law is then evaluated at $\tensor{H}^N_{\mathrm w}$.
In this way, the nonlinear correction in~\cref{eq:ext_nl_traction} is consistent with boundary data at $(\vect{x}_{\mathrm w}, t+\dt/2)$, like the remaining terms of the rule.

At corners, where $\vect{x}_{\mathrm b} - \vect{c}_i \dt$ is not a bulk node, diagonal links use the alternative extrapolation
\begin{equation}
  \phi_{\mathrm w} = \frac{3}{2}\,\phi(\vect{x}_{\mathrm b}) + \frac{1}{2}\,\phi(\vect{x}_{\mathrm b} + \vect{c}_k \dt) - \phi\left(\vect{x}_{\mathrm b} + \tfrac{1}{2}(\vect{c}_k - \vect{c}_i)\dt\right),
  \label{eq:ext_corner}
\end{equation}
and \cref{eq:ext_corner} is applied to $\rho_\Pi$, $\Pi_{ss}$ and $\tensor{H}^{n+1/2}$.
Here, $\vect{c}_k$ is one of the two diagonal lattice velocities orthogonal to $\vect{c}_i$, chosen such that $\vect{x}_{\mathrm b} + \vect{c}_k \dt$ is a bulk node.
This combination is exact for linear fields and thus retains a second-order value at the wall.
Axis-aligned links at corners fall back to zeroth-order extrapolation.

Finally, the populations are initialised consistently with the second-order scheme rather than at equilibrium.
From the initial fields, $\tensor{P}^{\mathrm{nl}}$ and the source~\cref{eq:ext_nl_source} are computed, and the populations are set to the equilibrium plus its first-order non-equilibrium part,
\begin{equation}
  \bar f_i = f_i^{\mathrm{eq}}
  - \tau\left(\partial_t f_i^{\mathrm{eq}} + c_{i\alpha}\partial_\alpha f_i^{\mathrm{eq}}\right)
  + \left(\tau - \tfrac12\right)\psi_i .
  \label{eq:MUE2_init}
\end{equation}

The time derivatives of the moments in~\cref{eq:MUE2_init} are taken from the moment chain~\cref{eq:mueller_moment_chain},
\begin{equation}
  \partial_t \delta\rho = -\partial_\gamma j_\gamma, \qquad
  \partial_t j_\alpha = S_\alpha - \partial_\beta \Pi_{\alpha\beta}, \qquad
  \partial_t \Pi_{\alpha\beta} = -\frac{\mu}{\rho_0}\left(\partial_\alpha j_\beta + \partial_\beta j_\alpha + \partial_\gamma j_\gamma\,\delta_{\alpha\beta}\right),
  \label{eq:MUE2_dt}
\end{equation}
where the spatial gradients in~\cref{eq:MUE2_dt} are evaluated with~\cref{eq:ext_grad}.
The directional derivative $c_{i\alpha}\partial_\alpha f_i^{\mathrm{eq}}$ is evaluated as the equilibrium of the central differences $\left[\phi(\vect{x} + \vect{c}_i \dt) - \phi(\vect{x} - \vect{c}_i \dt)\right]/(2\dt)$ of the moments.
Since the equilibrium is linear in its moments, this is equivalent to differentiating $f_i^{\mathrm{eq}}$ directly.
This avoids an initial transient that would otherwise pollute the maximum error at early times.

\section{Body forces of the manufactured solution}
\label{app:mms}
The body forces and reference stresses of the \gls{mms} follow analytically from the displacement field~\cref{eq:ms_disp}.
In both the linear and the hyperelastic case, $\rho_0$ denotes the reference density, and the plane-strain Lam\'e parameters follow from Young's modulus $E$ and Poisson's ratio $\nu$ as
\begin{equation}
  \lambda = \frac{E\nu}{(1+\nu)(1-2\nu)}, \qquad \mu = \frac{E}{2(1+\nu)} ,
  \label{eq:lame_planestrain}
\end{equation}
and \cref{eq:lame_planestrain} enters all expressions below.
While the hyperelastic schemes solve the Lagrangian balance of linear momentum in terms of the \gls{s1pk} $\tensor{P}$ and the Lagrangian body force $\vect{b}_{\mathrm{hyp}}$, the Cauchy stress $\tensor{\sigma}_{\mathrm{hyp}}$ is evaluated by Piola push-forward, so that the stresses of all schemes are compared in the same measure.

With the spatio-temporal phase functions
\begin{equation}
\begin{aligned}
  \alpha_1 &= k(X - 0.23t), & \beta_1 &= k(Y - 0.17t), & \theta_1 &= k(t - 0.11), \\
  \alpha_2 &= k(X + 0.19t), & \beta_2 &= k(Y - 0.29t), & \theta_2 &= k(t + 0.07),
\end{aligned}
  \label{eq:mms_phase}
\end{equation}
the displacement components of~\cref{eq:ms_disp} read
\begin{equation}
  d_1 = A\sin\alpha_1\cos\beta_1\sin\theta_1, \qquad
  d_2 = A\cos\alpha_2\sin\beta_2\sin\theta_2,
  \label{eq:mms_disp}
\end{equation}
where the phases are given by~\cref{eq:mms_phase}.
The displacement gradient of~\cref{eq:mms_disp} is
\begin{equation}
  \tensor{H} = A k
  \begin{bmatrix}
    \cos\alpha_1\cos\beta_1\sin\theta_1 & -\sin\alpha_1\sin\beta_1\sin\theta_1 \\
    -\sin\alpha_2\sin\beta_2\sin\theta_2 & \cos\alpha_2\cos\beta_2\sin\theta_2
  \end{bmatrix},
  \label{eq:mms_H}
\end{equation}
with second spatial derivatives
\begin{equation}
\begin{aligned}
  \partial_X H_{11} &= -k^2 d_1, & \partial_Y H_{11} = \partial_X H_{12} &= -A k^2\cos\alpha_1\sin\beta_1\sin\theta_1, & \partial_Y H_{12} &= -k^2 d_1, \\
  \partial_X H_{21} &= -k^2 d_2, & \partial_Y H_{21} = \partial_X H_{22} &= -A k^2\sin\alpha_2\cos\beta_2\sin\theta_2, & \partial_Y H_{22} &= -k^2 d_2,
\end{aligned}
  \label{eq:mms_dH}
\end{equation}
so that \cref{eq:mms_H,eq:mms_dH} give $\Delta\vect{d} = -2k^2\vect{d}$ and
\begin{equation}
  \operatorname{Grad}(\operatorname{Div}\vect{d})
  = \begin{bmatrix} \partial_X H_{11} + \partial_X H_{22} \\ \partial_Y H_{11} + \partial_Y H_{22} \end{bmatrix}
  = -k^2\vect{d} - A k^2 \begin{bmatrix} \sin\alpha_2\cos\beta_2\sin\theta_2 \\ \cos\alpha_1\sin\beta_1\sin\theta_1 \end{bmatrix}.
  \label{eq:mms_grad_div}
\end{equation}
Differentiating~\cref{eq:mms_disp} twice in time gives the accelerations
\begin{align}
  \partial_t^2 d_1 &= A k^2 \big[ -1.0818\sin\alpha_1\cos\beta_1\sin\theta_1 - 0.0782\cos\alpha_1\sin\beta_1\sin\theta_1 \nonumber\\
  &\qquad\quad - 0.46\cos\alpha_1\cos\beta_1\cos\theta_1 + 0.34\sin\alpha_1\sin\beta_1\cos\theta_1 \big], \label{eq:mms_acc1}\\
  \partial_t^2 d_2 &= A k^2 \big[ -1.1202\cos\alpha_2\sin\beta_2\sin\theta_2 + 0.1102\sin\alpha_2\cos\beta_2\sin\theta_2 \nonumber\\
  &\qquad\quad - 0.38\sin\alpha_2\sin\beta_2\cos\theta_2 - 0.58\cos\alpha_2\cos\beta_2\cos\theta_2 \big]. \label{eq:mms_acc2}
\end{align}
\Cref{eq:mms_acc1,eq:mms_acc2} enter both body forces.
With the infinitesimal strain tensor $\tensor{\varepsilon} = \frac{1}{2}(\tensor{H} + \tensor{H}^{\mathrm T})$ and $\operatorname{tr}\tensor{\varepsilon} = \operatorname{Div}\vect{d} = H_{11} + H_{22}$, Hooke's law yields the linear Cauchy stress
\begin{equation}
  \tensor{\sigma}_{\mathrm{lin}} = 2\mu\,\tensor{\varepsilon} + \lambda(\operatorname{Div}\vect{d})\tensor{I}
  = \begin{bmatrix}
      (2\mu + \lambda)H_{11} + \lambda H_{22} & \mu(H_{12} + H_{21}) \\
      \mu(H_{12} + H_{21}) & \lambda H_{11} + (2\mu + \lambda)H_{22}
    \end{bmatrix}.
  \label{eq:mms_sigma_lin}
\end{equation}
Taking the divergence gives $\operatorname{Div}\tensor{\sigma}_{\mathrm{lin}} = \mu\,\Delta\vect{d} + (\lambda + \mu)\operatorname{Grad}(\operatorname{Div}\vect{d})$. Substituting $\Delta\vect{d} = -2k^2\vect{d}$ and~\cref{eq:mms_grad_div} into the linear momentum balance $\rho_0\partial_t^2\vect{d} = \operatorname{Div}\tensor{\sigma}_{\mathrm{lin}} + \rho_0\vect{b}_{\mathrm{lin}}$ yields
\begin{equation}
  \vect{b}_{\mathrm{lin}} = \partial_t^2\vect{d} + \frac{3\mu + \lambda}{\rho_0}k^2\vect{d}
  + \frac{(\lambda + \mu)A k^2}{\rho_0}
  \begin{bmatrix} \sin\alpha_2\cos\beta_2\sin\theta_2 \\ \cos\alpha_1\sin\beta_1\sin\theta_1 \end{bmatrix}.
  \label{eq:mms_b_lin}
\end{equation}

For the \gls{lnh} strain energy density
\begin{equation}
  \Psi(\tensor{F}) = \frac{\mu}{2}\big(\operatorname{tr}\tensor{C} - 2\big) - \mu\ln J + \frac{\lambda}{2}(\ln J)^2,
  \qquad \tensor{C} = \tensor{F}^{\mathrm T}\tensor{F}, \quad J = \det\tensor{F},
  \label{eq:mms_psi}
\end{equation}
the \gls{s1pk} follows from \cref{eq:mms_psi} as
\begin{equation}
  \tensor{P} = \frac{\partial\Psi}{\partial\tensor{F}} = \mu\big(\tensor{F} - \tensor{F}^{-\mathrm T}\big) + \lambda\ln J\,\tensor{F}^{-\mathrm T},
  \label{eq:mms_P}
\end{equation}
which coincides with~\cref{eq:P_LNH}.
Using $\operatorname{Div}\tensor{F} = \Delta\vect{d}$ and the Piola identity $\operatorname{Div}(J\tensor{F}^{-\mathrm T}) = \vect{0}$, which implies $\operatorname{Div}\tensor{F}^{-\mathrm T} = -\tensor{F}^{-\mathrm T}\operatorname{Grad}\ln J$, the material divergence of~\cref{eq:mms_P} simplifies to
\begin{equation}
  \operatorname{Div}\tensor{P} = \mu\,\Delta\vect{d} + \big(\mu + \lambda - \lambda\ln J\big)\,\tensor{F}^{-\mathrm T}\operatorname{Grad}\ln J.
  \label{eq:divP}
\end{equation}
In two dimensions, with $F_{ij} = \delta_{ij} + H_{ij}$ and $J = F_{11}F_{22} - F_{12}F_{21}$,
\begin{equation}
  \begin{gathered}
  \tensor{F}^{-\mathrm T} = \frac{1}{J}
  \begin{bmatrix} F_{22} & -F_{21} \\ -F_{12} & F_{11} \end{bmatrix},
  \\
  \partial_K \ln J = \frac{1}{J}\Big( F_{22}\,\partial_K H_{11} + F_{11}\,\partial_K H_{22} - F_{21}\,\partial_K H_{12} - F_{12}\,\partial_K H_{21} \Big),
  \quad K \in \{X, Y\}.
  \end{gathered}
  \label{eq:mms_Finv}
\end{equation}
Inserting~\cref{eq:divP}, evaluated with~\cref{eq:mms_Finv}, into the Lagrangian momentum balance $\rho_0\partial_t^2\vect{d} = \operatorname{Div}\tensor{P} + \rho_0\vect{b}_{\mathrm{hyp}}$ yields the Lagrangian body force
\begin{equation}
  \vect{b}_{\mathrm{hyp}} = \partial_t^2\vect{d} + \frac{2\mu k^2}{\rho_0}\,\vect{d}
  - \frac{\mu + \lambda - \lambda\ln J}{\rho_0}\,\tensor{F}^{-\mathrm T}\operatorname{Grad}\ln J,
  \label{eq:mms_b_hyp}
\end{equation}
which is evaluated pointwise from the closed-form expressions above, and \cref{eq:mms_b_hyp} recovers~\cref{eq:mms_b_lin} upon linearisation about $\tensor{F} = \tensor{I}$.

For stress comparison, pushing $\tensor{P}$ forward to the current configuration gives the analytical Cauchy stress in terms of the left Cauchy--Green tensor $\tensor{B} = \tensor{F}\tensor{F}^{\mathrm T}$:
\begin{equation}
  \tensor{\sigma}_{\mathrm{hyp}} = \frac{1}{J}\tensor{P}\tensor{F}^{\mathrm T}
  = \frac{\mu}{J}\big(\tensor{B} - \tensor{I}\big) + \frac{\lambda\ln J}{J}\tensor{I}
  = \frac{\mu}{J}
  \begin{bmatrix}
    F_{11}^2 + F_{12}^2 - 1 & F_{11}F_{21} + F_{12}F_{22} \\
    F_{11}F_{21} + F_{12}F_{22} & F_{21}^2 + F_{22}^2 - 1
  \end{bmatrix}
  + \frac{\lambda\ln J}{J}\tensor{I},
  \label{eq:mms_sigma_hyp}
\end{equation}
and the linearisation of~\cref{eq:mms_sigma_hyp} about $\tensor{F} = \tensor{I}$ ($J \approx 1 + \operatorname{Div}\vect{d}$, $\tensor{B} \approx \tensor{I} + 2\tensor{\varepsilon}$) recovers~\cref{eq:mms_sigma_lin}.

\section{First-order variants and long-time stability of the moment-chain schemes}
\label{app:first_order}
\begin{table}[htbp]
  \centering
  \caption{First-order variants of \FA~and \MU~at $\tau = 0.5$ and $\nu = 0.2$. Averaged orders of convergence of $\mathcal E_2$ over the same ranges of $N$ as in \cref{tab:res_periodic_orders,tab:res_boundary_orders}.}
  \label{tab:first_order}
  \begin{tabular}{llccc}
    \toprule
    Scheme & BC & Velocity & Displacement & Stress \\
    \midrule
    \multirow{4}{*}{\FA}
      & periodic  & 0.99 & 0.97 & 1.01 \\
      & Dirichlet & 0.98 & 0.99 & 1.02 \\
      & Neumann   & 0.97 & 0.98 & 1.01 \\
      & mixed     & 0.96 & 0.97 & 1.03 \\
    \midrule
    \multirow{4}{*}{\MU}
      & periodic  & 0.99 & 0.97 & 1.01 \\
      & Dirichlet & 0.98 & 0.99 & 1.02 \\
      & Neumann   & 0.98 & 0.95 & 0.99 \\
      & mixed     & 0.95 & 0.92 & 0.99 \\
    \bottomrule
  \end{tabular}
\end{table}
\begin{figure}[hbtp]
  \centering
    {\small \( E = 2.4\,\mathrm{Pa},\ \rho_0 = 1,\ \nu = 0.2 \)}\par\medskip
  \subfloat[Periodic Boundaries]{
    \includegraphics{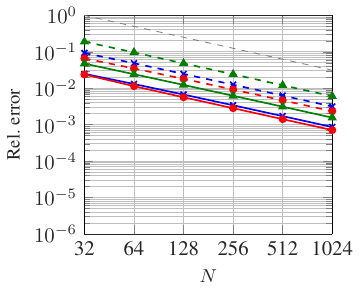}
  }
  \subfloat[Dirichlet Boundaries]{
    \includegraphics{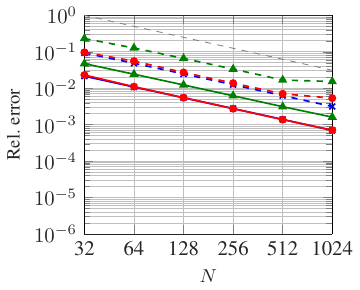}
  }
  \qquad
  \subfloat[Neumann Boundaries]{
    \includegraphics{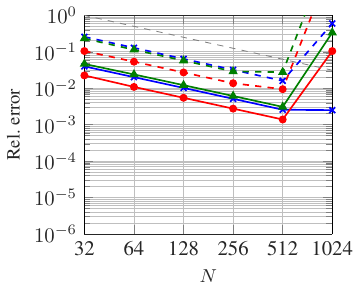}
  }
  \subfloat[Mixed Boundaries]{
    \includegraphics{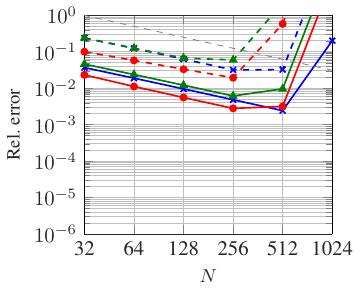}
  }
  \qquad
  \medskip
  \includegraphics{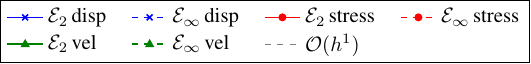}
  \caption{Convergence of the space-time errors over $(0, 0.4\,\mathrm{s}]$ of \FA~with the second-order extension switched off, for periodic, Dirichlet, Neumann and mixed boundary conditions at $\nu = 0.2$, $E = 2.4\,\mathrm{Pa}$ and $\tau = 0.5$, with first-order reference slopes. With Neumann boundaries, the maximum stress and velocity errors lose first-order convergence from $N = 512$ on and blow up at $N = 1024$. With mixed boundaries, they blow up already at $N = 512$.}
  \label{fig:res_faust_first_order}
\end{figure}
\begin{figure}[btp]
  \centering
    {\small \( E = 2.4\,\mathrm{Pa},\ \rho_0 = 1,\ \nu = 0.2 \)}\par\medskip
  \subfloat[Periodic Boundaries]{
    \includegraphics{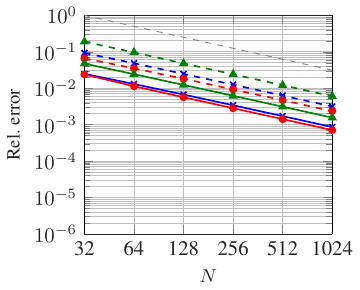}
  }
  \subfloat[Dirichlet Boundaries]{
    \includegraphics{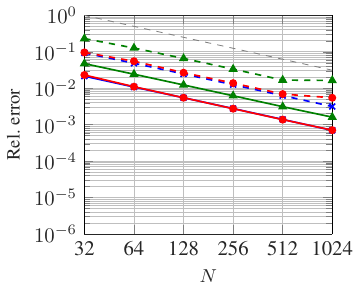}
  }
  \qquad
  \subfloat[Neumann Boundaries]{
    \includegraphics{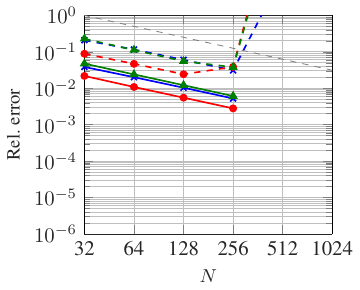}
  }
  \subfloat[Mixed Boundaries]{
    \includegraphics{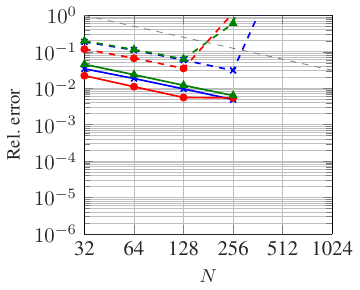}
  }
  \qquad
  \medskip
  \includegraphics{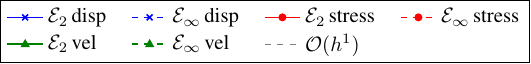}
  \caption{Convergence of the space-time errors over $(0, 0.4\,\mathrm{s}]$ of \MU~with the second-order extension switched off, for periodic, Dirichlet, Neumann and mixed boundary conditions at $\nu = 0.2$, $E = 2.4\,\mathrm{Pa}$ and $\tau = 0.5$, with first-order reference slopes. With Neumann and mixed boundaries, the maximum stress and velocity errors lose their first-order convergence at $N = 256$. With mixed boundaries, they blow up already at $N = 256$. For $N \geq 512$, the runs diverge and their non-finite $\mathcal{E}_2$ errors are not shown.}
  \label{fig:res_mueller_first_order}
\end{figure}

\expandafter\def\csname stabFA128onset\endcsname{1660}
\expandafter\def\csname stabFA128onsetL2\endcsname{1.923415e-01}
\expandafter\def\csname stabFA256onset\endcsname{1540}
\expandafter\def\csname stabFA256onsetL2\endcsname{2.546202e-02}
\expandafter\def\csname stabFA512onset\endcsname{1500}
\expandafter\def\csname stabFA512onsetL2\endcsname{4.436648e-03}
\expandafter\def\csname stabFA1024onset\endcsname{1470}
\expandafter\def\csname stabFA1024onsetL2\endcsname{7.340230e-04}
\expandafter\def\csname stabFAonsetmin\endcsname{1470}
\expandafter\def\csname stabFAonsetmax\endcsname{1660}
\expandafter\def\csname stabFAgrowth\endcsname{1.0}
\expandafter\def\csname stabFAnsteps\endcsname{4000}
\expandafter\def\csname stabMU128onset\endcsname{1370}
\expandafter\def\csname stabMU128onsetL2\endcsname{2.785656e-02}
\expandafter\def\csname stabMU128lastfinite\endcsname{1770}
\expandafter\def\csname stabMU128lastfiniteL2\endcsname{3.917402e+02}
\expandafter\def\csname stabMU256onset\endcsname{1340}
\expandafter\def\csname stabMU256onsetL2\endcsname{4.453839e-03}
\expandafter\def\csname stabMU256lastfinite\endcsname{1810}
\expandafter\def\csname stabMU256lastfiniteL2\endcsname{6.165508e+02}
\expandafter\def\csname stabMU512onset\endcsname{1280}
\expandafter\def\csname stabMU512onsetL2\endcsname{7.583213e-04}
\expandafter\def\csname stabMU512lastfinite\endcsname{1830}
\expandafter\def\csname stabMU512lastfiniteL2\endcsname{3.851812e+02}
\expandafter\def\csname stabMU1024onset\endcsname{1220}
\expandafter\def\csname stabMU1024onsetL2\endcsname{2.083917e-04}
\expandafter\def\csname stabMU1024lastfinite\endcsname{1820}
\expandafter\def\csname stabMU1024lastfiniteL2\endcsname{1.792292e+02}
\expandafter\def\csname stabMUonsetmin\endcsname{1220}
\expandafter\def\csname stabMUonsetmax\endcsname{1370}
\expandafter\def\csname stabMUgrowth\endcsname{1.0}
\expandafter\def\csname stabMUnanmin\endcsname{1770}
\expandafter\def\csname stabMUnanmax\endcsname{1830}
\expandafter\def\csname stabMUnsteps\endcsname{4000}

\newcommand{\stabget}[3]{\csname stab#1#2#3\endcsname}
\long\def\stabgobble#1{}
\long\def\stabfirst#1{#1}
\long\def\stabifdef#1#2{\ifcsname stab#1\endcsname\expandafter\stabfirst\else\expandafter\stabgobble\fi{#2}}

\begin{figure}[htbp]
  \centering
  \includegraphics{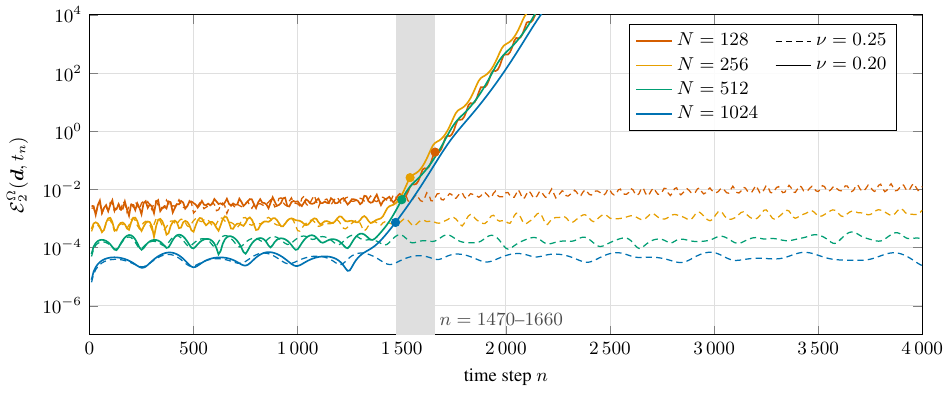}
  \caption{Relative displacement error $\mathcal{E}_2^{\Omega}(\vect{d}, t_n)$ of \FA~over \stabget{FA}{}{nsteps} time steps for $N\in\{128,256,512,1024\}$ at $\nu=0.25$ (dashed) and $\nu=0.20$ (solid). For $\nu = 0.25$, the error stays at the level of the discretisation error. For $\nu=0.20$, it exceeds ten times the error of the stable run between $n=\stabget{FA}{}{onsetmin}$ and $n=\stabget{FA}{}{onsetmax}$ (dots, shaded band), independently of $N$, and then grows by about \stabget{FA}{}{growth} decades per 100 time steps. Values above $10^4$ are clipped.}
  \label{fig:stability-FA}
\end{figure}

\begin{figure}[htbp]
  \centering
  \includegraphics{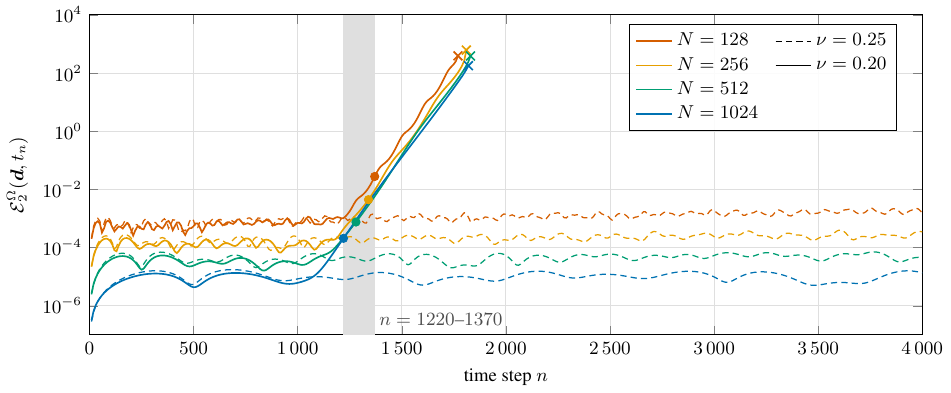}
  \caption{Relative displacement error $\mathcal{E}_2^{\Omega}(\vect{d}, t_n)$ of \MU~over \stabget{MU}{}{nsteps} time steps for $N\in\{128,256,512,1024\}$ at $\nu=0.25$ (dashed) and $\nu=0.20$ (solid). For $\nu = 0.25$, the error stays near the level of the discretisation error. For $\nu=0.20$, it exceeds ten times the error of the stable run between $n=\stabget{MU}{}{onsetmin}$ and $n=\stabget{MU}{}{onsetmax}$ (dots, shaded band), grows by about \stabget{MU}{}{growth} decades per 100 time steps and becomes NaN after $n=\stabget{MU}{}{nanmin}$ to $n=\stabget{MU}{}{nanmax}$ (crosses mark the last finite value).}
  \label{fig:stability-MU}
\end{figure}

\clearpage
\section{Von Neumann analysis of the moment-chain bulk scheme}
\label{app:vonNeumann}
\begin{table}[htbp]
  \centering
  \caption{Largest amplification factor per time step, $\max_{\boldsymbol{k}} \rho(\boldsymbol{M}(\boldsymbol{k}))$, of the linearised moment-chain bulk scheme for $E = 2.4$, $\rho_0 = 1$ under plane strain, maximised over all wave vectors. Values above one indicate instability. Entries $1.0000$ equal one to within $10^{-12}$.}
  \label{tab:vonNeumann}
  \begin{tabular}{ccccc}
    \toprule
    $\nu$ & $\tau = 0.5$ & $\tau = 0.51$ & $\tau = 0.52$ & $\tau = 0.55$ \\
    \midrule
    $-0.1$ & 1.0795 & 1.0662 & 1.0530 & 1.0148 \\
    $0$    & 1.0687 & 1.0556 & 1.0427 & 1.0051 \\
    $0.1$  & 1.0521 & 1.0394 & 1.0269 & 1.0007 \\
    $0.2$  & 1.0236 & 1.0116 & 1.0009 & 1.0000 \\
    $0.25$ & 1.0000 & 1.0000 & 1.0000 & 1.0000 \\
    $0.3$  & 1.0385 & 1.0269 & 1.0155 & 1.0000 \\
    $0.35$ & 1.1156 & 1.1040 & 1.0926 & 1.0593 \\
    $0.4$  & 1.3432 & 1.3321 & 1.3212 & 1.2897 \\
    $0.45$ & 2.6667 & 2.6667 & 2.6667 & 2.6667 \\
    \bottomrule
  \end{tabular}
\end{table}

\section{Dependence on Poisson's ratio}
\label{app:nu_errors}
\begin{table}[htbp]
  \centering
  \caption{Relative spatial errors $\mathcal E_2^{\Omega}$ and $\mathcal E_\infty^{\Omega}$ of the displacement $\vect{d}$ and the Cauchy stress $\tensor{\sigma}$ in percent at $t = 0.4\,\mathrm{s}$ and $\dx = 1/128$, for $\nu = 0.25$ and the nearly incompressible $\nu = 0.49$. A dash marks a run that had failed before $t = 0.4\,\mathrm{s}$. All runs use $\tau = 0.5$, except those of \MU~and \FE~with Neumann and mixed boundaries ($\tau = 0.52$).}
  \label{tab:res_nu_errors}
  \resizebox{\textwidth}{!}{\begin{tabular}{@{}lll cccc cccc@{}}
    \toprule
    \multirow{3}{*}{Regime} & \multirow{3}{*}{Scheme} & \multirow{3}{*}{BC} & \multicolumn{4}{c}{$\nu = 0.25$} & \multicolumn{4}{c}{$\nu = 0.49$} \\
    \cmidrule(lr){4-7} \cmidrule(lr){8-11}
    & & & \multicolumn{2}{c}{$\vect{d}$} & \multicolumn{2}{c}{$\tensor{\sigma}$} & \multicolumn{2}{c}{$\vect{d}$} & \multicolumn{2}{c}{$\tensor{\sigma}$} \\
    \cmidrule(lr){4-5} \cmidrule(lr){6-7} \cmidrule(lr){8-9} \cmidrule(lr){10-11}
    & & & $\mathcal E_2^{\Omega}$ & $\mathcal E_\infty^{\Omega}$ & $\mathcal E_2^{\Omega}$ & $\mathcal E_\infty^{\Omega}$ & $\mathcal E_2^{\Omega}$ & $\mathcal E_\infty^{\Omega}$ & $\mathcal E_2^{\Omega}$ & $\mathcal E_\infty^{\Omega}$ \\
    \midrule
    \multirow{8}{*}{Linear elastic}
      & \multirow{4}{*}{\FA}
        & periodic  & 0.058\% & 0.10\%  & 0.048\% & 0.057\% & -- & -- & -- & -- \\
      & & Dirichlet & 0.058\% & 0.16\%  & 0.064\% & 0.37\%  & -- & -- & -- & -- \\
      & & Neumann   & 0.16\%  & 0.25\%  & 0.075\% & 0.15\%  & -- & -- & -- & -- \\
      & & mixed     & 0.14\%  & 0.25\%  & 0.072\% & 0.23\%  & -- & -- & -- & -- \\
      \cmidrule(l){2-11}
      & \multirow{4}{*}{\BO}
        & periodic  & 0.053\% & 0.094\% & 0.033\% & 0.057\% & 0.042\% & 0.068\% & 0.020\% & 0.030\% \\
      & & Dirichlet & 0.042\% & 0.085\% & 0.055\% & 0.49\%  & 0.030\% & 0.086\% & 0.022\% & 0.078\% \\
      & & Neumann   & 0.10\%  & 0.41\%  & 0.065\% & 0.46\%  & 0.65\%  & 1.3\%   & 0.031\% & 0.072\% \\
      & & mixed     & 0.093\% & 0.44\%  & 0.066\% & 0.54\%  & 0.53\%  & 1.3\%   & 0.029\% & 0.081\% \\
    \midrule
    \multirow{8}{*}{Hyperelastic}
      & \multirow{4}{*}{\MU}
        & periodic  & 0.058\% & 0.10\%  & 0.048\% & 0.057\% & -- & -- & -- & -- \\
      & & Dirichlet & 0.058\% & 0.16\%  & 0.064\% & 0.37\%  & -- & -- & -- & -- \\
      & & Neumann   & 0.58\%  & 0.92\%  & 0.21\%  & 0.34\%  & -- & -- & -- & -- \\
      & & mixed     & 0.56\%  & 0.95\%  & 0.23\%  & 0.73\%  & -- & -- & -- & -- \\
      \cmidrule(l){2-11}
      & \multirow{4}{*}{\FE}
        & periodic  & 0.053\% & 0.094\% & 0.033\% & 0.057\% & 0.041\% & 0.069\% & 0.020\% & 0.031\% \\
      & & Dirichlet & 0.042\% & 0.085\% & 0.055\% & 0.49\%  & 0.030\% & 0.095\% & 0.022\% & 0.077\% \\
      & & Neumann   & 2.2\%   & 5.9\%   & 0.79\%  & 4.7\%   & 7.9\%   & 19\%    & 0.16\%  & 0.75\%  \\
      & & mixed     & 2.4\%   & 6.1\%   & 0.88\%  & 4.7\%   & 8.4\%   & 22\%    & 0.18\%  & 0.75\%  \\
    \bottomrule
  \end{tabular}}
\end{table}

\clearpage
\section{Wall variants of the Neumann boundary treatment}
\label{app:neumann_variants}
\begin{table}[htbp]
  \centering
  \caption{Time of failure in $\mathrm{s}$ of the wall variants of the Neumann boundary treatment for the \gls{ms} with Neumann boundaries on all walls and $\nu = 0.2$, i.e.\ the first error check, at intervals of about $0.05\,\mathrm{s}$, at which the relative velocity error $\mathcal{E}_2^{\Omega}$~\cref{eq:errors_spatial} of $\vect{v}$ exceeds one or a value is not finite. -- marks no failure up to $t = 5\,\mathrm{s}$. The validation variants are B for \MU~and A for \FE. For \MU, E and F failed at identical times. For \FE, E and F coincide.}
  \label{tab:neumann_variants}
  \begin{tabular}{llcccccccc}
    \toprule
    & & \multicolumn{4}{c}{$\tau = 0.5$} & \multicolumn{4}{c}{$\tau = 0.52$} \\
    \cmidrule(lr){3-6} \cmidrule(lr){7-10}
    & & $N = 32$ & $64$ & $128$ & $256$ & $N = 32$ & $64$ & $128$ & $256$ \\
    \midrule
    \multirow{9}{*}{\MU}
      & A        &        -- &        -- &    $4.71$ &    $2.33$ &        -- &        -- &        -- &        -- \\
      & B        &    $3.63$ &    $2.11$ &    $1.19$ &    $0.69$ &        -- &        -- &        -- &        -- \\
      & C        &    $1.68$ &    $1.03$ &    $0.60$ &    $0.35$ &    $2.71$ &    $1.62$ &    $0.94$ &    $0.55$ \\
      & D        &        -- &    $4.17$ &    $2.13$ &    $1.24$ &        -- &        -- &    $3.67$ &    $1.98$ \\
      & E, F     &        -- &    $4.65$ &    $2.28$ &    $1.29$ &        -- &        -- &    $4.12$ &    $2.18$ \\
      & G1       &    $3.14$ &    $1.84$ &    $1.09$ &    $0.60$ &    $4.71$ &    $2.81$ &    $1.64$ &    $0.94$ \\
      & G2       &        -- &    $3.68$ &    $2.08$ &    $1.19$ &        -- &        -- &    $3.57$ &    $2.03$ \\
      & H1       &    $2.17$ &    $1.30$ &    $0.79$ &    $0.50$ &    $3.73$ &    $2.33$ &    $1.39$ &    $0.79$ \\
      & H2       &    $2.17$ &    $1.24$ &    $0.74$ &    $0.45$ &    $3.14$ &    $1.84$ &    $1.14$ &    $0.65$ \\
    \midrule
    \multirow{7}{*}{\FE}
      & A        &    $4.23$ &        -- &    $4.68$ &    $2.56$ &        -- &        -- &        -- &        -- \\
      & B        &    $3.13$ &    $1.99$ &    $1.19$ &    $0.70$ &        -- &        -- &        -- &        -- \\
      & C        &    $0.90$ &    $0.55$ &    $0.30$ &    $0.20$ &    $1.69$ &    $1.04$ &    $0.65$ &    $0.35$ \\
      & D        &        -- &        -- &        -- &        -- &        -- &        -- &        -- &        -- \\
      & E $=$ F  &        -- &        -- &        -- &        -- &        -- &        -- &        -- &        -- \\
      & G        &    $3.78$ &    $4.58$ &    $2.94$ &    $1.71$ &        -- &        -- &        -- &        -- \\
      & H        &    $2.14$ &    $1.29$ &    $0.80$ &    $0.45$ &        -- &        -- &        -- &        -- \\
    \bottomrule
  \end{tabular}
\end{table}

\typeout{get arXiv to do 4 passes: Label(s) may have changed. Rerun}
\end{document}